\documentclass[11pt,letterpaper,reqno]{amsart}
\usepackage[margin=1in]{geometry}
\usepackage{amssymb}
\usepackage[expansion=false]{microtype}
\usepackage[bookmarksnumbered,pdfdisplaydoctitle,hidelinks]{hyperref}
\hypersetup{
  pdftitle={The order-two case of the Bando--Kasue--Nakajima conjecture},
  pdfauthor={Hao Yan}
}
\ifdefined\pdfgentounicode
  \input{glyphtounicode}
\fi

\newtheorem{thm}{Theorem}[section]
\newtheorem{lem}[thm]{Lemma}
\newtheorem{prop}[thm]{Proposition}

\theoremstyle{definition}
\newtheorem{defn}[thm]{Definition}

\newcommand{\R}{\mathbb R}
\newcommand{\tr}{\operatorname{tr}}
\newcommand{\Dd}{\mathcal D}
\newcommand{\Hh}{\mathcal H}
\newcommand{\eps}{\varepsilon}
\allowdisplaybreaks[1]
\title[The order-two case of the Bando--Kasue--Nakajima conjecture]
  {The order-two case of the\\
   Bando--Kasue--Nakajima conjecture}
\author{Hao Yan}
\address{Department of Mathematics, University of California, Irvine}
\email{\href{mailto:hyan27@uci.edu}{hyan27@uci.edu}}
\date{}

\begin{document}

\begin{abstract}
We prove that every Ricci-flat ALE four-manifold whose group at infinity has order two is isometric to the Eguchi--Hanson space up to scaling. For oriented Ricci-flat ALE four-manifolds with an arbitrary group at infinity, we give a lower bound for the energy of the self-dual Weyl curvature in terms of the dimension of the space of self-dual $L^2$ harmonic two-forms. The same bound holds in the anti-self-dual case. We construct a conformally covariant matrix potential and use its asymptotic expansion to evaluate a boundary integral at infinity. We reduce the general estimate to the positivity of four polynomials in one variable, independently of the number of forms. For a single form, completing the square gives a stronger bound.
\end{abstract}
\maketitle

\section{Introduction}

In this paper, we study the Weyl curvature of Ricci-flat asymptotically locally Euclidean (ALE) four-manifolds (see Definition~\ref{def:ALE}). Bando, Kasue, and Nakajima~\cite[Remark~1.8(3)]{BKN} conjectured that every simply connected Ricci-flat ALE four-manifold is hyper-K\"ahler. When the group at infinity is $\{\pm I\}$, it follows from Kronheimer's classification~\cite{Kro89a,Kro89b} that this conjecture is equivalent to the uniqueness of the Eguchi--Hanson metric up to isometry and scaling. For some recent work on this conjecture, see for example~\cite{LV,Li,Law26,LS26,ADN26} and the references therein.

We prove the conjecture for groups at infinity of order two without assuming orientability or simple connectivity. Our proof uses two estimates for the Weyl energy in terms of the number of linearly independent $L^2$ harmonic two-forms. Both estimates hold for an arbitrary group at infinity.

\begin{defn}\label{def:ALE}
Let $\tau_{\mathrm{ALE}}>0$. A connected, complete Riemannian four-manifold $(M,g)$ is called \emph{asymptotically locally Euclidean} (ALE) of order $\tau_{\mathrm{ALE}}$ if there exist a compact subset $K_0\subset M$, a radius $R>0$, a finite subgroup $\Gamma\subset\mathrm{SO}(4)$ acting freely on $S^3$, and a diffeomorphism
\[
 \Phi:(\R^4\setminus\overline{B_R})/\Gamma \longrightarrow M\setminus K_0
\]
such that, after lifting to $\R^4\setminus\overline{B_R}$,
\[
 (\Phi^*g)_{ij}=\delta_{ij}+O_*(r^{-\tau_{\mathrm{ALE}}}),
\]
where $r$ is the Euclidean radius and the subscript $*$ means that each coordinate derivative improves the decay by one power of $r$, i.e.,
\[
 \partial^\alpha\bigl((\Phi^*g)_{ij}-\delta_{ij}\bigr) =O(r^{-\tau_{\mathrm{ALE}}-|\alpha|}) \qquad\text{for every multi-index }\alpha.
\]
For each $\rho>R$, we also require that the truncated domain
\[
 \Omega_\rho:=M\setminus\Phi(\{r>\rho\}/\Gamma)
\]
be compact. We call $\Gamma$ the \emph{group at infinity}.
\end{defn}

For the Weyl energy estimates, let $(M,g)$ be an oriented Ricci-flat ALE four-manifold with group at infinity $\Gamma$. We denote the volume of the link at infinity by
\[
 \omega:=\operatorname{Vol}(S^3/\Gamma)=\frac{2\pi^2}{|\Gamma|}.
\]

In dimension four, the Hodge star operator satisfies $*^2=1$ on two-forms. Thus we have the orthogonal decomposition
\[
 \Lambda^2 T^*M=\Lambda^+\oplus\Lambda^-,
 \qquad
 \Lambda^\pm=\{\alpha\in\Lambda^2 T^*M:*\alpha=\pm\alpha\}.
\]
The two eigenbundles $\Lambda^+$ and $\Lambda^-$ are called the bundles of self-dual and anti-self-dual two-forms, respectively. Both have real rank three.

Let $\mathrm{d}$ denote the exterior derivative and $\mathrm{d}^*$ its formal adjoint with respect to the $L^2$ inner product induced by $g$. In dimension four, $\mathrm{d}^*=-*\mathrm{d}*$. The Hodge Laplacian
\[
 \Delta_H:=\mathrm{d}\mathrm{d}^*+\mathrm{d}^*\mathrm{d}
\]
commutes with the Hodge star operator and hence preserves the above decomposition. For each $\sigma\in\{+,-\}$, we denote by $\Hh^\sigma$ the space of real $L^2$ harmonic two-forms in $\Lambda^\sigma$, i.e.,
\[
 \Hh^\sigma
 :=\left\{
 \alpha\in C^\infty(M,\Lambda^\sigma):
 \Delta_H\alpha=0,\quad
 \int_M|\alpha|^2\,\mathrm{d}V_g<\infty
 \right\}.
\]

Since $(M,g)$ is complete, every $\alpha\in\Hh^\sigma$ is closed and coclosed, i.e.,
\[
 \mathrm{d}\alpha=0,\qquad \mathrm{d}^*\alpha=0.
\]
Indeed, let $\chi_\rho$ be a smooth cutoff function equal to one on $\Omega_\rho$, supported in $\Omega_{2\rho}$ and satisfying $|\mathrm{d}\chi_\rho|\le C/\rho$. The assertion follows by testing $\Delta_H\alpha=0$ against $\chi_\rho^2\alpha$, integrating by parts and letting $\rho\to\infty$, using the square integrability of $\alpha$.

Recall that the Weyl curvature tensor is the totally trace-free part of the Riemann curvature tensor. We identify the Riemann curvature tensor with the curvature operator
\[
 \mathcal R:\Lambda^2 T^*M\longrightarrow\Lambda^2 T^*M, \qquad (\mathcal R\eta)_{ij}=\frac12 R_{ijkl}\eta_{kl},
\]
where the components are taken in a local orthonormal frame and repeated indices are summed. We use the sign convention for which the unit sphere has curvature operator $I$. In dimension four, with respect to the Hodge decomposition $\Lambda^2 T^*M=\Lambda^+\oplus\Lambda^-$, the curvature operator admits the block decomposition
\[
 \mathcal R=
 \begin{pmatrix}
  W^++\dfrac{R_g}{12}I & B_g^* \\[6pt]
  B_g & W^-+\dfrac{R_g}{12}I
 \end{pmatrix},
\]
where $R_g$ is the scalar curvature and $B_g:\Lambda^+\to\Lambda^-$ is the map induced by the trace-free Ricci tensor $\mathring{\mathrm{Ric}}=\mathrm{Ric}-\tfrac14 R_g g$. The operators $W^+$ and $W^-$ are the self-dual and anti-self-dual parts of the Weyl curvature, respectively. Each $W^\sigma$ is a trace-free symmetric endomorphism of $\Lambda^\sigma$. In our setting, Ricci-flatness implies that $R_g=0$ and $B_g=0$. Hence the curvature operator reduces to
\[
 \mathcal R=
 \begin{pmatrix}
  W^+ & 0\\
  0 & W^-
 \end{pmatrix}
 =W^+\oplus W^-.
\]

Let $L:E_1\to E_2$ be a linear map between finite-dimensional real inner product spaces. Its adjoint $L^*:E_2\to E_1$ is characterized by
\[
 \langle Lu,v\rangle_{E_2}=\langle u,L^*v\rangle_{E_1}
 \qquad\text{for all }u\in E_1,\ v\in E_2.
\]
Throughout the paper, we use the Hilbert--Schmidt norm defined by
\[
 |L|^2=\tr(L^*L)=\sum_{i=1}^{\dim E_1}|Le_i|^2,
\]
where $\{e_i\}$ is any orthonormal basis of $E_1$. For maps between Riemannian vector bundles, we use this norm fiberwise. On two-forms we use the inner product for which $\{e^i\wedge e^j:i<j\}$ is orthonormal whenever $\{e^i\}$ is an orthonormal coframe. For tensors, we use the pointwise norm induced by the Riemannian metric $g$. In particular, viewing the Riemann curvature tensor $\mathrm{Rm}$ as a $(0,4)$-tensor, we have, in a local orthonormal frame,
\[
 |\mathrm{Rm}|^2=\sum_{i,j,k,l=1}^4 R_{ijkl}^2.
\]
By the skew-symmetry of $R_{ijkl}$ in each pair of indices and the above normalization of the curvature operator, we have
\[
 |\mathrm{Rm}|^2
 =4\sum_{i<j,\,k<l}R_{ijkl}^2
 =4|\mathcal R|^2
 =4\bigl(|W^+|^2+|W^-|^2\bigr),
\]
where the last equality follows from Ricci flatness.

For $\sigma\in\{+,-\}$, we define the corresponding Weyl energy by
\[
 E^\sigma:=\int_M |W^\sigma|^2\,\mathrm{d}V_g.
\]
The total curvature energy is defined by
\[
 E:=\frac14\int_M |\mathrm{Rm}|^2\,\mathrm{d}V_g=E^++E^-.
\]

We now state our main theorems.

\begin{thm}\label{main}
For each $\sigma\in\{+,-\}$ and every integer $1\le k\le\dim\Hh^\sigma$, we have
\begin{equation}\label{goal}
 E^\sigma>9k\omega .
\end{equation}
\end{thm}

For $k=1$ we obtain the stronger bound $E^\sigma>(32/3)\omega$ in Proposition~\ref{one:gap}. Combining these estimates with the Gauss--Bonnet and signature formulas for ALE four-manifolds, we obtain the following rigidity theorem.

\begin{thm}\label{order}
Let $(M,g)$ be a Ricci-flat ALE four-manifold with $|\Gamma|=2$. Then $(M,g)$ is isometric to the Eguchi--Hanson space up to scaling. In particular, $g$ is hyper-K\"ahler, $b_2(M)=1$ and $E=12\pi^2$.
\end{thm}

Neither orientability nor simple connectivity is assumed in Theorem~\ref{order}. Volume comparison on the universal cover gives simple connectivity and hence orientability (see Section~\ref{sec:end}).

By Definition~\ref{def:ALE}, we have $|\mathrm{Rm}|=O(r^{-2-\tau_{\mathrm{ALE}}})$ at infinity, so $E<\infty$. Moreover, the asymptotic volume ratio of $(M,g)$ is given by
\begin{equation*}\tag{*}\label{volgrowth}
 \lim_{r\to\infty}\frac{\operatorname{Vol}_g B(o,r)}{\pi^2r^4/2}=\frac1{|\Gamma|},
\end{equation*}
where $o\in M$ is any base point and $B(o,r)$ denotes the geodesic ball of radius $r$ centered at $o$.

In particular, $(M,g)$ has Euclidean volume growth. By Bando, Kasue, and Nakajima~\cite[Theorem~1.5 and Remark~1.8(1)]{BKN}, we may therefore choose ALE coordinates of order four, which we shall use throughout the paper. By \eqref{volgrowth}, the order of the group at infinity is independent of this choice.

\subsection{Outline of the proof}
We first prove Theorem~\ref{main} in Sections~\ref{sec:spd}--\ref{sec:estimates}. We fix $\sigma\in\{+,-\}$ and an integer $1\le k\le\dim\Hh^\sigma$.

In Section~\ref{sec:spd}, starting with $k$ linearly independent elements of $\Hh^\sigma$, we construct a smooth positive definite symmetric matrix potential
\[
H:M\longrightarrow \operatorname{Sym}^+_k(\mathbb R),
\qquad
x\longmapsto
\begin{pmatrix}
H_{11}(x)&\cdots&H_{1k}(x)\\
\vdots&\ddots&\vdots\\
H_{k1}(x)&\cdots&H_{kk}(x)
\end{pmatrix}.
\]
Using conformal covariance, we reduce the construction to solving a nonlinear elliptic system on a compact orbifold of positive scalar curvature. Returning to the original metric, we obtain the asymptotic expansion
\[
  H=r^{-4}\bigl(H_\infty+O_*(r^{-1})\bigr),
  \qquad H_\infty>0,
\]
where $H_\infty$ is a constant matrix.

In Section~\ref{sec:identities}, we establish two integral identities
\[
 \int_M\mathcal A\,\mathrm{d}V_g=16k\omega,\qquad
 \int_M\mathcal B\,\mathrm{d}V_g=0,
\]
where $\mathcal A$ and $\mathcal B$ are scalar functions on $M$ whose explicit expressions will be given just before Lemma~\ref{lem:integrals}. The first identity follows from the divergence theorem and the asymptotic expansion of $H$ at infinity. The second follows from the Weitzenb\"ock formula for harmonic two-forms in $\Lambda^\sigma$ and involves $W^\sigma$. Combining these two identities and completing the square, we obtain a preliminary estimate $E^\sigma\ge8\omega$ when $k=1$. However, this estimate is insufficient for the final topological argument, and the same argument does not directly extend to the case $k\ge2$. To improve the estimate, we further derive a Codazzi identity.

In Section~\ref{decomp}, we subtract suitable multiples of $\mathcal A$ and $\mathcal B$ from $|W^\sigma|^2$ and add three weighted divergence terms whose integrals over $M$ vanish. By Lemma~\ref{integration}, the desired lower bound for $E^\sigma$ then reduces to a pointwise algebraic inequality. Through a series of algebraic reductions, we isolate a quadratic form represented by a $4\times4$ symmetric matrix, independently of $k$.

In Section~\ref{sec:estimates}, we first consider a single harmonic two-form. In this case we improve the preliminary bound to $E^\sigma>(32/3)\omega$ by completing the square. For arbitrary $k$, further algebraic reductions show that it suffices to prove the positivity of four polynomials in one variable on $(0,1)$. We divide the interval into three equal subintervals and, after a change of variables on each subinterval, obtain polynomials with strictly positive coefficients. This completes the proof of Theorem~\ref{main}.

Finally, in Section~\ref{sec:end}, we prove Theorem~\ref{order}. We first use volume comparison to show that $M$ is simply connected and hence orientable. Since the link at infinity is $\mathbb{RP}^3$, the correction term in the signature formula vanishes. Using these formulas, our two energy estimates and the integral homology of $\mathbb{RP}^3$, we obtain $b_2(M)=1$ and $W^\sigma\equiv0$ for some $\sigma\in\{+,-\}$. The induced connection on $\Lambda^\sigma$ is then flat, so simple connectivity implies that $g$ is hyper-K\"ahler. We conclude by applying Kronheimer's classification~\cite{Kro89a,Kro89b}.

\subsection*{Acknowledgements}
The author would like to thank Jeff Viaclovsky for suggesting this problem.

\subsection*{Use of AI tools}
The author contributed the initial mathematical ideas for this work. AI tools, including GPT-6.3 Astra, developed these ideas into detailed proofs, selected and applied mathematical techniques, conducted parameter searches, and checked the arguments and calculations.

AI tools wrote the first draft. The author reorganized the manuscript and rewrote parts of it in his own style, clarifying the motivation for the main steps to make the proofs easier to follow. AI tools assisted in revising the text and preparing the \LaTeX{} source.

The author has reviewed the main arguments and understands the mathematical ideas underlying the proofs. The author takes full responsibility for the correctness of the results and arguments in this paper.
\section{A conformally covariant matrix potential}\label{sec:spd}

In the setting of Theorem~\ref{main}, let $\eta_1,\ldots,\eta_k$ be linearly independent elements of $\Hh^\sigma$ and write
\[
  \Hh_V=\operatorname{span}_{\R}\{\eta_1,\ldots,\eta_k\}
  \subset\Hh^\sigma.
\]
The chosen basis of $\Hh_V$ induces the bundle isomorphism
\[
  \begin{aligned}
    M\times\R^k &\longrightarrow M\times\Hh_V,\\
    (x,v)&\longmapsto
    \left(x,\sum_{\alpha=1}^k v_\alpha\eta_\alpha\right).
  \end{aligned}
\]
Throughout the paper, we identify these two bundles via this isomorphism and refer to the resulting bundle as the \emph{column bundle}.

Under this identification, the evaluation map
\[
  \begin{aligned}
    M\times\Hh_V &\longrightarrow\Lambda^\sigma,\\
    (x,\eta)&\longmapsto\eta(x)
  \end{aligned}
\]
is represented by the bundle map $V:M\times\R^k\to\Lambda^\sigma$ given by
\[
 V(x,v)=\sum_{\alpha=1}^k v_\alpha\eta_\alpha(x)
 \in\Lambda^\sigma_x,
 \qquad x\in M,\quad v=(v_1,\ldots,v_k)^t\in\R^k.
\]
We write $G=V^*V$, where
\[
  V^*=
  \begin{pmatrix}
    \langle\eta_1,\cdot\rangle_g\\
    \vdots\\
    \langle\eta_k,\cdot\rangle_g
  \end{pmatrix}
  \colon\Lambda^\sigma\longrightarrow M\times\R^k
\]
denotes the fiberwise adjoint of $V$ with respect to the Euclidean metric on $\R^k$ and the metric induced by $g$ on $\Lambda^\sigma$. Thus $G_{\alpha\beta}=\langle\eta_\alpha,\eta_\beta\rangle_g$, and with respect to the standard basis of $\R^k$ and a local orthonormal frame of $\Lambda^\sigma$, we have $G=V^tV$. We use the standard global frame of the trivial bundle $M\times\R^k$ and apply the scalar Laplacian $\Delta=\operatorname{div}\nabla=-\mathrm{d}^*\mathrm{d}$ to each matrix entry in this frame.

Let $\{\mathbf{e}_i\}_{i=1}^4$ be a local orthonormal frame of $TM$. For the matrix potential $H$ to be constructed below, we write $H_i=\partial_i H$, i.e.,
\[
  (H_i)_{\alpha\beta}=\mathbf{e}_i(H_{\alpha\beta}).
\]
We sum over repeated tangent indices from $1$ to $4$ ($1$ to $n$ in Lemma~\ref{compact:lemma} and its proof).

To obtain a lower bound for $E^\sigma$, we would like to complete the square in $W^\sigma$. The choice of the cross term is suggested by the Weitzenb\"ock formula, which by Ricci flatness gives
\[
  \nabla^*\nabla\eta_\alpha=2W^\sigma\eta_\alpha,
  \qquad \alpha=1,\ldots,k.
\]
Pairing this equation with $\eta_\beta$ gives the curvature term $2\langle W^\sigma\eta_\alpha,\eta_\beta\rangle_g$. To combine these terms, we put
\[
  S=VH^{-1}V^*
   =\sum_{\alpha,\beta=1}^k (H^{-1})_{\alpha\beta}\,\eta_\alpha\otimes\eta_\beta,
  \qquad s=\tr S=\tr(H^{-1}G).
\]
Let $\mathring{S}=S-\tfrac{s}{3}I$ denote the trace-free part of $S$. Since $W^\sigma$ is trace-free, for any $\gamma>0$ we have
\[
  |W^\sigma-\gamma\mathring{S}|^2
  =|W^\sigma|^2-2\gamma\langle W^\sigma,S\rangle
   +\gamma^2|\mathring{S}|^2.
\]

The cross term also appears in the Laplacian of $s$. Using $\partial_i H^{-1}=-H^{-1}H_iH^{-1}$ and the Weitzenb\"ock formula, we obtain
\[
  \Delta s=-4\langle W^\sigma,S\rangle-\tr(H^{-1}GH^{-1}\Delta H)
  +2\big|(\nabla V-VH^{-1}\mathrm{d}H)H^{-1/2}\big|^2.
\]
Since
\[
  |S|^2=\tr(H^{-1}GH^{-1}G)
  =|\mathring{S}|^2+\frac{s^2}{3}\ge|\mathring{S}|^2,
\]
it is natural to prescribe $-G$ as the source term in the equation for $H$. With this choice, we use the formula for $\Delta s$ to eliminate the cross term $\langle W^\sigma,S\rangle$ and obtain, schematically,
\[
  \begin{aligned}
  |W^\sigma|^2+\frac{\gamma}{2}\Delta s
  ={}&|W^\sigma-\gamma\mathring{S}|^2\\
     &+\frac{\gamma}{2}|S|^2-\gamma^2|\mathring{S}|^2\\
     &+\text{first-order terms}.
  \end{aligned}
\]
Thus the positive term $\frac{\gamma}{2}|S|^2$ helps compensate for the negative term arising from completing the square. We shall handle the first-order terms by adding suitable divergences with zero integral over $M$ in Sections~\ref{sec:identities} and~\ref{decomp}.

We next ask how $H$ should decay at infinity so that the boundary term in the divergence theorem is proportional to $k\omega$.

To determine a natural decay rate for $H$, we return to the square in $W^\sigma$. Since the Weyl energy is conformally invariant in dimension four, it is natural to require that the same property hold for
\[
  \int_M |W^\sigma-\gamma\mathring{S}|^2\,\mathrm{d}V_g.
\]
Under a conformal change $\widehat g=w^2g$, the inner product on two-forms scales by $w^{-4}$ and the Weyl curvature operator by $w^{-2}$. We would therefore like $H$ to transform according to $\widehat H=w^{-2}H$, so that $S$ and $W^\sigma$ have the same conformal weight.

Recall the ALE coordinates $\Phi$ in Definition~\ref{def:ALE}. Let
\[
  p_\Gamma:\R^4\setminus\overline{B_R}
  \longrightarrow(\R^4\setminus\overline{B_R})/\Gamma
\]
be the quotient map. In what follows, we identify $H$ on the ALE end with its pullback
\[
  (\Phi\circ p_\Gamma)^*H=H\circ\Phi\circ p_\Gamma
\]
to $\R^4\setminus\overline{B_R}$, and use the same convention for other tensor fields.

In the conformal compactification used below, we have $r^2w\to1$ as $r\to\infty$. Since
\[
  r^4H=(r^2w)^2\widehat H,
\]
a positive definite limit $H_\infty$ of $\widehat H$ at the point added at infinity gives
\[
  H=r^{-4}(H_\infty+o(1)).
\]
Writing $H_0=r^{-4}H_\infty$, we observe that
\[
  H_0^{-1}\partial_r H_0=-\frac4r I_k,
\]
which is independent of $H_\infty$. Taking the trace gives the factor $k$ in the boundary term $16k\omega$ in Lemma~\ref{lem:integrals}.

As we shall see in the proof of Theorem~\ref{thm:spd}, $G=O_*(r^{-8})$. We therefore need to cancel the term of order $r^{-6}$ in $\Delta H_0$. Computing the leading terms in the Euclidean metric, we find
\[
  \Delta_{\R^4}H_0=8r^{-6}H_\infty,\qquad
  (\partial_i H_0)H_0^{-1}(\partial_i H_0)
  =16r^{-6}H_\infty.
\]
This explains the coefficient $\tfrac12$ in the following equation.

\begin{thm}\label{thm:spd}
There is a unique smooth symmetric positive definite matrix field $H$ satisfying
\begin{equation}\label{eq:spd}
 \Delta H-\tfrac12 H_i H^{-1}H_i=-G,\qquad
 H=r^{-4}\big(H_\infty+O_*(r^{-1})\big),\quad H_\infty>0 .
\end{equation}
The constant matrix $H_\infty$ is determined by $V$.
\end{thm}

We first explain how $H$ defines a metric on the column bundle and describe the connection used in Section~\ref{sec:identities}. We then use conformal covariance to reduce Theorem~\ref{thm:spd} to an existence and uniqueness result on a compact orbifold.

For arbitrary $k$, let $H[V]$ denote the matrix potential associated with $V$ by Theorem~\ref{thm:spd}. Under a change of basis $V\mapsto VT_0$, where $T_0\in\mathrm{GL}(k,\R)$, the matrix $T_0^tH[V]T_0$ satisfies \eqref{eq:spd} with $G$ replaced by $T_0^tGT_0$. By uniqueness, the following diagram commutes:
\[
  \begin{array}{ccc}
    V & \xrightarrow{\quad(\cdot)\,T_0\quad} & VT_0 \\[5pt]
    \Big\downarrow && \Big\downarrow \\[5pt]
    H[V] & \xrightarrow{\quad T_0^t(\cdot)T_0\quad} & H[VT_0].
  \end{array}
\]
Thus $H$ defines a metric on $M\times\Hh_V$. Indeed, if $u,v$ are the coordinate vectors of $\eta,\zeta\in\Hh_V$ in the chosen basis, then
\[
 \langle\eta,\zeta\rangle_{H,x}:=u^tH[V](x)v
 =(T_0^{-1}u)^tH[VT_0](x)(T_0^{-1}v).
\]

It is worth noting that $G(x)$ represents the pullback of the inner product on $\Lambda_x^\sigma$ by the evaluation map $\eta\mapsto\eta(x)$ on $\Hh_V$. Since $\Lambda^\sigma$ has rank three, $G(x)$ is singular everywhere when $k>3$. Nevertheless, the $L^2$ Gram matrix of the chosen forms is positive definite. Indeed, by linear independence, for every constant $v\in\R^k\setminus\{0\}$ we have
\[
  v^t\left(\int_M G\,\mathrm{d}V_g\right)v
  =\int_M|Vv|^2\,\mathrm{d}V_g>0.
\]
In Lemma~\ref{compact:lemma}, we shall use this global positivity to obtain a uniform positive lower bound for the smallest eigenvalue of the solution on the compactification.

\subsection{The connection and conformal covariance}

We describe the connection used in Section~\ref{sec:identities}. Here we assume that $H$ satisfies \eqref{eq:spd}. 

Let $\partial$ denote the flat connection on the column bundle for which the frame determined by $\eta_1,\ldots,\eta_k$ is parallel, i.e., for any smooth section $v=(v_1,\ldots,v_k)^t$ in this frame,
\[
  \partial v=(\mathrm{d}v_1,\ldots,\mathrm{d}v_k)^t.
\]

Its $H$-dual $\partial^\vee$ is characterized by
\[
  \mathrm{d}\langle u,v\rangle_H
  =\langle\partial u,v\rangle_H
  +\langle u,\partial^\vee v\rangle_H
\]
for any two smooth sections $u,v$ of the column bundle. Differentiating $\langle u,v\rangle_H=u^tHv$ in the fixed column frame gives
\[
  \partial^\vee=\partial+K,
  \qquad K=H^{-1}\mathrm{d}H.
\]
Here $K$ is a matrix-valued one-form. We write $K_i=K(\mathbf{e}_i)=H^{-1}H_i$, so that $K_i^tH=HK_i=H_i$.

Interchanging $u$ and $v$ in the defining identity for $\partial^\vee$ and averaging, we find that
\[
  \Dd:=\frac12(\partial+\partial^\vee)
  =\partial+\frac12K
\]
is compatible with $H$, i.e.,
\[
  \mathrm{d}\langle u,v\rangle_H
  =\langle\Dd u,v\rangle_H+\langle u,\Dd v\rangle_H.
\]

\emph{Conformal covariance.}
We now turn to the construction of $H$. For $k=1$, writing $H=u^2$ with $u>0$ gives
\[
 \Delta_gH-\tfrac12H^{-1}|\mathrm{d}H|_g^2=2u\Delta_g u.
\]
The leading term of $u$ in \eqref{eq:spd} is $\sqrt{H_\infty}\,r^{-2}$, which is harmonic on $\R^4\setminus\{0\}$. Replacing $-\Delta_g$ by the conformal Laplacian gives
\[
 2u\left(\Delta_g u-\tfrac16 R_gu\right)
 =\Delta_gH-\tfrac12H^{-1}|\mathrm{d}H|_g^2-\tfrac13R_gH.
\]
For arbitrary $k$, we therefore set
\[
  \mathcal P_g(H)
  =\Delta_gH-\tfrac12H_iH^{-1}H_i-\tfrac13R_gH,
\]
where $R_g$ is the scalar curvature of $g$. Since $g$ is Ricci-flat, the equation in \eqref{eq:spd} is precisely $\mathcal P_g(H)=-G$. Under a conformal change $\widehat g=w^2g$ with $w>0$, the Gram matrix of the same two-forms is $\widehat G=w^{-4}G$. Put $\widehat H=w^{-2}H$ and $f=\log w$. Using $\Delta_{\widehat g}u=w^{-2}(\Delta_g u+2f_i u_i)$, we have
\[
 \begin{aligned}
 w^4\Delta_{\widehat g}\widehat H
 &=\Delta_g H-2f_iH_i-2(\Delta_g f)H,\\
 w^4\widehat g^{ij}\widehat H_i\widehat H^{-1}\widehat H_j
 &=H_i H^{-1}H_i-4f_iH_i+4|\mathrm{d}f|_g^2 H .
 \end{aligned}
\]
Subtracting half the second identity from the first cancels the terms involving $f_iH_i$. Since $w^3R_{\widehat g}=wR_g-6\Delta_g w$ and $w^{-1}\Delta_g w=\Delta_g f+|\mathrm{d}f|_g^2$, we obtain
\begin{equation}\label{eq:cov}
 \mathcal P_{\widehat g}(w^{-2}H)=w^{-4}\mathcal P_g(H).
\end{equation}
Thus the equation for $\widehat H$ is
\[
  \mathcal P_{\widehat g}(\widehat H)=-\widehat G.
\]
If $r^2w\to1$, the condition $r^4H\to H_\infty>0$ becomes $\widehat H\to H_\infty$ at the added point of the one-point compactification $\widehat M=M\cup\{p_\infty\}$.
To see the natural orbifold structure on $\widehat M$, consider the inversion
\[
  y=\frac{x}{|x|^2}
\]
in the ALE coordinates. Since inversion commutes with the action of $\Gamma$, a neighborhood of $p_\infty$ in $\widehat M$ is modeled on
\[
  B_\varepsilon(0)/\Gamma,
\]
where $p_\infty$ corresponds to the image of the origin. Thus $\widehat M$ is a compact orbifold with at most one isolated quotient singularity.

In the proof of Theorem~\ref{thm:spd}, we shall choose $w$ so that $\widehat g$ extends to $\widehat M$ as a $C^{3,\alpha}$ metric of positive scalar curvature.

\subsection{The compact equation with a degenerate source}

We recall the orbifold conventions used below. Let $\mathfrak M$ be a closed connected $n$-dimensional orbifold with at most one isolated quotient singularity. At each $x\in\mathfrak M$, fix a uniformizing chart
\[
 p_x:\widetilde U_x\longrightarrow U_x\simeq\widetilde U_x/\Gamma_x,\qquad p_x(0)=x,
\]
where $\widetilde U_x$ is a ball centered at the origin in $\R^n$ and $\Gamma_x\subset\mathrm{O}(n)$ is finite and acts freely away from the origin. At regular points $\Gamma_x$ is trivial.

Functions and tensor fields are described by compatible $\Gamma_x$-invariant lifts. Regularity is measured on the whole ball, including the origin, and entrywise for matrix fields. In particular, a $C^{m,\alpha}$ metric $g_{\mathfrak M}$ lifts to a positive definite $C^{m,\alpha}$ metric $\widetilde g$ on each ball. For $f$ compactly supported in $U_x$, we set
\[
 \int_{U_x}f\,\mathrm{d}V_{g_{\mathfrak M}}
 =\frac{1}{|\Gamma_x|}\int_{\widetilde U_x}(f\circ p_x)\,\mathrm{d}V_{\widetilde g}
\]
and use a partition of unity to integrate over $\mathfrak M$. Differential equations are understood on the lifts.

We briefly explain why interior estimates for weak solutions apply across the quotient point. The lifted weak formulation initially holds for invariant test fields. For an arbitrary smooth compactly supported test field $\psi$ on $\widetilde U_x$, its average
\[
 \overline\psi=\frac1{|\Gamma_x|}\sum_{\gamma\in\Gamma_x}\gamma^*\psi
\]
descends to $U_x$. By invariance of the lifted data and solution, a change of variables leaves both sides of the weak formulation unchanged when $\psi$ is replaced by $\gamma^*\psi$. By linearity, the identity for $\overline\psi$ therefore gives the identity for $\psi$ on the whole ball.

By compactness of $\mathfrak M$, a finite collection of uniformizing charts suffices to obtain the compact Sobolev and H\"older embeddings used below. Poincar\'e's inequality follows from the compact embedding of $W^{1,2}(\mathfrak M)$ into $L^2(\mathfrak M)$ and the connectedness of $\mathfrak M$. For more background on orbifold analysis, see~\cite[Sections~2 and~4]{Farsi} and~\cite[Sections~2 and~3]{Faulk}.

We shall apply the following lemma with $(\mathfrak M,g_{\mathfrak M})=(\widehat M,\widehat g)$, $a_0=R_{\widehat g}/3$ and source $\widehat G$.

\begin{lem}\label{compact:lemma}
Let $\mathfrak M$ be a connected closed $n$-dimensional orbifold with at most one isolated quotient singularity and a $C^{3,\alpha}$ metric $g_{\mathfrak M}$, $0<\alpha<1$. Let $a_0$ be a positive function and $G$ a positive semidefinite symmetric $k\times k$ matrix field, both of class $C^{1,\alpha}$. If $\int_{\mathfrak M} G\,\mathrm{d}V_{g_{\mathfrak M}}$ is positive definite, there is a unique symmetric positive definite $C^{3,\alpha}$ solution of
\[
 \mathcal P_{\mathfrak M}(H):=\Delta H-\tfrac12 H_iH^{-1}H_i-a_0H=-G .
\]
\end{lem}

\begin{proof}
We use the method of continuity with
\[
 G_t=(1-t)a_0I+tG,\qquad 0\le t\le1.
\]
At $t=0$, $H=I$ solves $\mathcal P_{\mathfrak M}(H)=-G_t$. Since the integrals of both endpoint sources are positive definite, convexity gives
\[
 \int_{\mathfrak M}G_t\,\mathrm{d}V_{g_{\mathfrak M}}\ge cI
\]
for some $c>0$ independent of $t$. We first prove a lower bound for positive definite fields $H_\circ$ satisfying $\mathcal P_{\mathfrak M}(H_\circ)\le-G$. This bound gives a comparison principle for the linearization and prevents degeneration along this path.

\emph{Lower bound.}
Fix constants $m_+,c>0$ and suppose that a $C^2$ symmetric matrix field $H_\circ$ satisfies
\[
 0<H_\circ\le m_+I,\qquad \mathcal P_{\mathfrak M}(H_\circ)\le-G,\qquad \int_{\mathfrak M} G\,\mathrm{d}V_{g_{\mathfrak M}}\ge cI.
\]
We use the ordering of symmetric matrices given by their quadratic forms. We claim that $H_\circ\ge m_-I$ for some $m_->0$ depending only on $m_+,c,k$, $(\mathfrak M,g_{\mathfrak M})$, $\max_{\mathfrak M} a_0$ and an upper bound for
\[
  \|G\|_{L^2(\mathfrak M)}
  :=\left(
  \int_{\mathfrak M}|G|^2\,\mathrm{d}V_{g_{\mathfrak M}}
  \right)^{1/2}.
\]

To prove the claim, we put
\[
  B_{\log}:=\log(m_+H_\circ^{-1}),
  \qquad b_{\log}:=\tr B_{\log}.
\]
Since $0<H_\circ\le m_+I$, we have $B_{\log}\ge0$ and hence $b_{\log}\ge0$. It therefore suffices to obtain a uniform upper bound for $b_{\log}$. We denote their averages over $\mathfrak M$ by
\[
  \bar B_{\log}
  :=\frac{1}{\operatorname{Vol}_{g_{\mathfrak M}}(\mathfrak M)}
  \int_{\mathfrak M}B_{\log}\,\mathrm{d}V_{g_{\mathfrak M}},
  \qquad
  \bar b_{\log}:=\tr\bar B_{\log}.
\]

We first estimate the $L^2(\mathfrak M)$ norm of $B_{\log}-\bar B_{\log}$. Since $b_{\log}=k\log m_+-\log\det H_\circ$, differentiating
\[
  \partial_i\log\det H_\circ
  =\tr(H_\circ^{-1}(H_\circ)_i)
\]
and using $\mathcal P_{\mathfrak M}(H_\circ)\le-G$, we obtain
\begin{equation}\label{compact:log}
  \Delta b_{\log}
  =\mathcal K-\tr(H_\circ^{-1}\Delta H_\circ)
  \ge\tfrac12\mathcal K+\tr(H_\circ^{-1}G)-ka_0,
\end{equation}
where
\[
  \mathcal K
  :=\sum_{i=1}^n\tr\big((H_\circ^{-1}(H_\circ)_i)^2\big)
  =\sum_{i=1}^n
  |H_\circ^{-1/2}(H_\circ)_iH_\circ^{-1/2}|^2.
\]
Since $\mathfrak M$ is a closed orbifold, the divergence theorem gives
\[
  \int_{\mathfrak M}\Delta b_{\log}\,\mathrm{d}V_{g_{\mathfrak M}}=0.
\]
Thus, integrating \eqref{compact:log} over $\mathfrak M$, we obtain
\[
  \int_{\mathfrak M}
  \bigl(\mathcal K+2\tr(H_\circ^{-1}G)\bigr)
  \,\mathrm{d}V_{g_{\mathfrak M}}
  \le 2k\int_{\mathfrak M}a_0\,\mathrm{d}V_{g_{\mathfrak M}}.
\]
Both terms on the left are nonnegative, since
\[
  \tr(H_\circ^{-1}G)
  =\tr(H_\circ^{-1/2}GH_\circ^{-1/2})\ge0.
\]

We next show that
\[
  |\mathrm{d}B_{\log}|^2\le\mathcal K.
\]
To see this, fix a point $x\in\mathfrak M$ and choose an orthonormal eigenbasis of $H_\circ(x)$ with eigenvalues $\lambda_1,\ldots,\lambda_k$. Since $\mathrm{d}B_{\log}=-\mathrm{d}(\log H_\circ)$, the resolvent formula for the matrix logarithm gives
\[
  (\mathrm{d}B_{\log})_{pq}
  =-(\mathrm{d}H_\circ)_{pq}
  \int_0^\infty
  \frac{\mathrm{d}t}{(\lambda_p+t)(\lambda_q+t)}.
\]
By the Cauchy--Schwarz inequality,
\[
  \int_0^\infty
  \frac{\mathrm{d}t}{(\lambda_p+t)(\lambda_q+t)}
  \le
  \left(\int_0^\infty\frac{\mathrm{d}t}{(\lambda_p+t)^2}\right)^{1/2}
  \left(\int_0^\infty\frac{\mathrm{d}t}{(\lambda_q+t)^2}\right)^{1/2}
  =\frac{1}{\sqrt{\lambda_p\lambda_q}}.
\]
Observing that in the chosen eigenbasis,
\[
  \bigl(H_\circ^{-1/2}(\mathrm{d}H_\circ)H_\circ^{-1/2}\bigr)_{pq}
  =\frac{(\mathrm{d}H_\circ)_{pq}}{\sqrt{\lambda_p\lambda_q}},
\]
we obtain
\[
  \begin{aligned}
    |\mathrm{d}B_{\log}|^2
    &=\sum_{p,q=1}^k|(\mathrm{d}B_{\log})_{pq}|^2\\
    &\le\sum_{p,q=1}^k
    \frac{|(\mathrm{d}H_\circ)_{pq}|^2}{\lambda_p\lambda_q}\\
    &=\sum_{i=1}^n
    |H_\circ^{-1/2}(H_\circ)_iH_\circ^{-1/2}|^2
    =\mathcal K.
  \end{aligned}
\]

Applying Poincar\'e's inequality entrywise and using the integrated form of \eqref{compact:log}, we obtain
\[
 \|B_{\log}-\bar B_{\log}\|_{L^2(\mathfrak M)}^2
 \le C\int_{\mathfrak M}|\mathrm{d}B_{\log}|^2\,\mathrm{d}V_{g_{\mathfrak M}}
 \le C\int_{\mathfrak M}\mathcal K\,\mathrm{d}V_{g_{\mathfrak M}}\le C.
\]

Having estimated the oscillation of $B_{\log}$, we now turn to its average $\bar B_{\log}$. It is here that we use the positive definiteness of the integral of $G$.

Since $\bar B_{\log}$ is a constant positive semidefinite matrix, we may choose an orthonormal eigenbasis $v_1,\ldots,v_k$ of $\R^k$ with corresponding eigenvalues $\mu_1,\ldots,\mu_k\ge0$. By the integral condition on $G$, we have
\[
  \begin{aligned}
    \tr\left(\bar B_{\log}\int_{\mathfrak M}G\,\mathrm{d}V_{g_{\mathfrak M}}\right)
    &=\sum_{\alpha=1}^k\mu_\alpha
    \int_{\mathfrak M}v_\alpha^tGv_\alpha\,\mathrm{d}V_{g_{\mathfrak M}}\\
    &\ge c\sum_{\alpha=1}^k\mu_\alpha
    =c\bar b_{\log}.
  \end{aligned}
\]

On the other hand, applying the elementary inequality $\log t\le t$ for $t>0$ to the eigenvalues of $m_+H_\circ^{-1}$, we obtain
\[
  B_{\log}=\log(m_+H_\circ^{-1})\le m_+H_\circ^{-1}.
\]
Since $G$ is positive semidefinite, it follows that
\[
  \tr(GB_{\log})\le m_+\tr(H_\circ^{-1}G).
\]
Writing $\bar B_{\log}=B_{\log}-(B_{\log}-\bar B_{\log})$ and applying the Cauchy--Schwarz inequality, we obtain
\begin{equation}\label{compact:anchor}
  \begin{aligned}
    c\bar b_{\log}
    &\le\int_{\mathfrak M}\tr(G\bar B_{\log})\,\mathrm{d}V_{g_{\mathfrak M}}\\
    &=\int_{\mathfrak M}\tr(GB_{\log})\,\mathrm{d}V_{g_{\mathfrak M}}
    -\int_{\mathfrak M}\tr\bigl(G(B_{\log}-\bar B_{\log})\bigr)\,\mathrm{d}V_{g_{\mathfrak M}}\\
    &\le m_+\int_{\mathfrak M}\tr(H_\circ^{-1}G)\,\mathrm{d}V_{g_{\mathfrak M}}
    +\|G\|_{L^2(\mathfrak M)}\|B_{\log}-\bar B_{\log}\|_{L^2(\mathfrak M)}\\
    &\le C.
  \end{aligned}
\end{equation}
Here, in the last inequality, we used the preceding estimate for $B_{\log}-\bar B_{\log}$ and the fact that
\[
  \int_{\mathfrak M}\tr(H_\circ^{-1}G)\,\mathrm{d}V_{g_{\mathfrak M}}
  \le k\int_{\mathfrak M}a_0\,\mathrm{d}V_{g_{\mathfrak M}},
\]
which follows by integrating \eqref{compact:log} and using the nonnegativity of $\mathcal K$.

We next use the local maximum principle to obtain a pointwise upper bound for $b_{\log}$. Since $b_{\log}\ge0$, it follows from \eqref{compact:anchor} that
\[
  \|b_{\log}\|_{L^1(\mathfrak M)}
  =\int_{\mathfrak M}b_{\log}\,\mathrm{d}V_{g_{\mathfrak M}}
  =\operatorname{Vol}_{g_{\mathfrak M}}(\mathfrak M)\bar b_{\log}
  \le C.
\]
By \eqref{compact:log}, $\Delta_{g_{\mathfrak M}}b_{\log}\ge-k\max_{\mathfrak M}a_0$. Choose finitely many uniformizing charts $p_j:B_{2r_j}(0)\to U_j$ extending to slightly larger balls, with the images of the half-balls covering $\mathfrak M$. Denote the lifted function and metric by $\widetilde b_{\log,j}$ and $\widetilde g_j$. The local maximum principle~\cite[Theorem~9.20]{GT} with $p=1$ and uniform equivalence of the lifted and Euclidean metrics give
\[
 \sup_{B_{r_j}(0)}\widetilde b_{\log,j}
 \le C_j\left(r_j^{-n}\int_{B_{2r_j}(0)}
 \widetilde b_{\log,j}\,\mathrm{d}V_{\widetilde g_j}
 +kr_j^2\max_{\mathfrak M}a_0\right).
\]
By orbifold integration,
\[
 \int_{B_{2r_j}(0)}\widetilde b_{\log,j}\,\mathrm{d}V_{\widetilde g_j}
 =|\Gamma_j|\int_{U_j}b_{\log}\,\mathrm{d}V_{g_{\mathfrak M}}
 \le|\Gamma_j|\|b_{\log}\|_{L^1(\mathfrak M)},
\]
where $\Gamma_j$ is the local group. The preceding $L^1$ bound and finiteness of the cover give $\sup_{\mathfrak M} b_{\log}\le C$ independently of $H_\circ$.

Since $B_{\log}$ is positive semidefinite, we have
\[
  \log\frac{m_+}{\lambda_{\min}(H_\circ)}
  =\lambda_{\max}(B_{\log})
  \le \tr B_{\log}=b_{\log}\le C,
\]
so $H_\circ\ge m_-I$ with $m_-:=m_+e^{-C}>0$.

\emph{Comparison and invertibility.}
To establish openness by the implicit function theorem, it suffices to show that the linearization of $\mathcal P_{\mathfrak M}$ at each positive definite solution is an isomorphism
\[
  C^{2,\alpha}(\mathfrak M,\operatorname{Sym}_k(\R))
  \longrightarrow C^{0,\alpha}(\mathfrak M,\operatorname{Sym}_k(\R)).
\]
A comparison principle for the linearized operator gives both its injectivity and uniqueness for the nonlinear equation. Surjectivity then follows from the Fredholm alternative.

Suppose that $H$ is a positive definite $C^{2,\alpha}$ solution of $\mathcal P_{\mathfrak M}(H)=-G$. For any $C^{2,\alpha}$ symmetric matrix field $Z'$, put
\[
  H_s=H+sZ'.
\]
Since $\mathfrak M$ is compact, $H_s$ remains positive definite for sufficiently small $|s|$. The linearization of $\mathcal P_{\mathfrak M}$ at $H$ is defined by
\[
  \mathcal LZ'
  :=\left.\frac{\mathrm{d}}{\mathrm{d}s}\right|_{s=0}
  \mathcal P_{\mathfrak M}(H_s).
\]
Recall that
\[
  K_i=H^{-1}H_i,\qquad K_i^t=H_iH^{-1}.
\]
Using
\[
  \left.\frac{\mathrm{d}}{\mathrm{d}s}\right|_{s=0}
  H_s^{-1}
  =-H^{-1}Z'H^{-1},
\]
we obtain by the product rule
\[
  \begin{aligned}
    \left.\frac{\mathrm{d}}{\mathrm{d}s}\right|_{s=0}
    \bigl((H_s)_iH_s^{-1}(H_s)_i\bigr)
    &=Z'_iH^{-1}H_i+H_iH^{-1}Z'_i\\
    &\quad-H_iH^{-1}Z'H^{-1}H_i\\
    &=Z'_iK_i+K_i^tZ'_i-K_i^tZ'K_i.
  \end{aligned}
\]
Consequently,
\[
  \mathcal LZ'
  =\Delta Z'-a_0Z'
  -\frac12\sum_{i=1}^n
  \bigl(Z'_iK_i+K_i^tZ'_i-K_i^tZ'K_i\bigr).
\]

We now observe two properties of $\mathcal P_{\mathfrak M}$ that will be useful in establishing the comparison principle. First, $\mathcal P_{\mathfrak M}$ is positively homogeneous of degree one, i.e.,
\[
  \mathcal P_{\mathfrak M}(\lambda H)
  =\lambda\mathcal P_{\mathfrak M}(H)
  \qquad\text{for all }\lambda>0.
\]
Differentiating with respect to $\lambda$ at $\lambda=1$, we obtain
\[
  \mathcal LH=\mathcal P_{\mathfrak M}(H)=-G.
\]

Second, for any positive definite $C^2$ symmetric matrix field $H_\circ$, completing the square gives
\[
  \begin{aligned}
    &\mathcal LH_\circ-\mathcal P_{\mathfrak M}(H_\circ)\\
    &\quad=\frac12\sum_{i=1}^n
    \Big(
    (H_\circ)_iH_\circ^{-1}(H_\circ)_i
    -(H_\circ)_iK_i-K_i^t(H_\circ)_i+K_i^tH_\circ K_i
    \Big)\\
    &\quad=\frac12\sum_{i=1}^n
    \bigl(K_i-H_\circ^{-1}(H_\circ)_i\bigr)^t
    H_\circ
    \bigl(K_i-H_\circ^{-1}(H_\circ)_i\bigr)\\
    &\quad\ge0.
  \end{aligned}
\]
Thus $\mathcal P_{\mathfrak M}$ agrees with its linearization at $H$ and satisfies
\[
  \mathcal P_{\mathfrak M}(H_\circ)
  \le\mathcal LH_\circ
\]
for every positive definite $H_\circ$. In view of the homogeneity established above, this is precisely the tangent inequality for the concavity of $\mathcal P_{\mathfrak M}$ with respect to the ordering of symmetric matrices.

We claim that for every $C^2$ symmetric matrix field $Z'$ and every constant $\mu\in\R$,
\[
  \mathcal LZ'\ge-\mu G
  \quad\Longrightarrow\quad
  Z'\le\mu H.
\]
To prove this, let $\lambda$ be the smallest real number such that
\[
  Z'\le\lambda H
  \qquad\text{on }\mathfrak M.
\]
Equivalently,
\[
  \lambda
  =\max_{x\in\mathfrak M}
  \lambda_{\max}\bigl(H^{-1/2}Z'H^{-1/2}\bigr)(x).
\]
Since $\mathfrak M$ is compact, this maximum is attained. Consequently, the matrix field
\[
  Y':=\lambda H-Z'
\]
is positive semidefinite and has a zero eigenvalue at some point of $\mathfrak M$.

It suffices to show that $\lambda\le\mu$. Suppose to the contrary that $\lambda>\mu$. By linearity and the identity $\mathcal LH=-G$, we have
\[
  \mathcal LY'
  =\lambda\mathcal LH-\mathcal LZ'
  \le-(\lambda-\mu)G.
\]
In order to apply the lower bound established above, we perturb $Y'$ by a positive definite matrix field. For $0<\varepsilon\le1$, put
\[
  H_\circ=Y'+\varepsilon H.
\]
Then
\[
  0<H_\circ\le Y'+H,
\]
so that $H_\circ$ admits an upper bound independent of $\varepsilon$. Moreover, by the preceding comparison between $\mathcal P_{\mathfrak M}$ and its linearization,
\[
  \begin{aligned}
    \mathcal P_{\mathfrak M}(H_\circ)
    &\le\mathcal LH_\circ\\
    &=\mathcal LY'+\varepsilon\mathcal LH\\
    &\le-(\lambda-\mu+\varepsilon)G\\
    &\le-(\lambda-\mu)G.
  \end{aligned}
\]
Since $\lambda-\mu>0$ is fixed, the new source $(\lambda-\mu)G$ satisfies
\[
  \int_{\mathfrak M}(\lambda-\mu)G\,\mathrm{d}V_{g_{\mathfrak M}}
  \ge(\lambda-\mu)cI>0.
\]
Applying the lower bound with this source, we obtain
\[
  Y'+\varepsilon H=H_\circ\ge m_-I
\]
for some $m_->0$ independent of $\varepsilon$. Letting $\varepsilon\downarrow0$, we conclude that
\[
  Y'\ge m_-I,
\]
contradicting the fact that $Y'$ has a zero eigenvalue at some point. This proves the comparison principle.

If $Z'$ is a second positive definite solution, then $\mathcal LZ'\ge\mathcal P_{\mathfrak M}(Z')=-G$. Comparison with $\mu=1$ gives $Z'\le H$. Interchanging the solutions yields equality. If $Z'\in\ker\mathcal L$, comparison with $\mu=0$ applied to both $Z'$ and $-Z'$ gives $Z'=0$.

The entrywise operator $\Delta-1$ is an isomorphism between the indicated H\"older spaces by the Lax--Milgram theorem for $1-\Delta$ and elliptic regularity in uniformizing charts. Since $\mathcal L-(\Delta-1)$ has order at most one, the compact embedding of $C^{2,\alpha}$ into $C^{1,\alpha}$ makes $\mathcal L$ a compact perturbation of $\Delta-1$. Hence $\mathcal L$ is Fredholm of index zero and injectivity implies surjectivity. The bounded inverse theorem completes the proof of invertibility.

\emph{Continuation.}
Let $\mathcal T$ be the set of $t\in[0,1]$ for which $\mathcal P_{\mathfrak M}(H)=-G_t$ admits a positive definite $C^{2,\alpha}$ solution. We have $0\in\mathcal T$. Since $\mathcal P_{\mathfrak M}$ is smooth on the open cone of positive definite $C^{2,\alpha}$ fields and its linearization is invertible at each solution, the implicit function theorem gives openness of $\mathcal T$ in $[0,1]$.

To prove closedness, we shall establish a priori estimates for the solutions independent of $t$. We first obtain a uniform upper bound for $H$. Fix a constant unit vector $v\in\R^k$. At a maximum point of the scalar function $v^tHv$, we have
\[
  \begin{aligned}
    0&\ge\Delta(v^tHv)\\
    &=\frac12\sum_{i=1}^n
    |H^{-1/2}H_iv|^2
    +a_0\,v^tHv-v^tG_tv.
  \end{aligned}
\]
Consequently,
\[
  \max_{\mathfrak M}v^tHv
  \le\frac{\max_{\mathfrak M}|G_t|}{\min_{\mathfrak M}a_0}.
\]
Since $\min_{\mathfrak M}a_0>0$ and $G_t$ is uniformly bounded in $C^{1,\alpha}$, we obtain $H\le m_+I$ for some $m_+>0$ independent of $t$.

The uniform integral lower bound for $G_t$ and its uniform $L^2(\mathfrak M)$ bound allow us to apply the lower bound proved above. Thus
\[
 m_-I\le H\le m_+I
\]
with both constants independent of $t$.

We next establish a uniform gradient bound by a blow-up argument. The difficulty in applying the standard elliptic estimates directly is the presence of the quadratic gradient term $H_iH^{-1}H_i$ in the equation for $H$.

Suppose to the contrary that there exists a sequence of solutions $H^{(j)}$ corresponding to parameters $t_j\in\mathcal T$ such that
\[
  \ell_j:=\max_{\mathfrak M}|\mathrm{d}H^{(j)}|
  \longrightarrow\infty.
\]
By compactness, after passing to a subsequence, we may choose lifts $x_j$ of the maximizing points in a single uniformizing ball $\widetilde U$ such that $x_j\to x_*$ for some $x_*$ in the interior of $\widetilde U$. In what follows, we use the same notation for the metric and matrix fields and their local lifts. Choose coordinates such that
\[
  (g_{\mathfrak M})_{ab}(x_*)=\delta_{ab}.
\]

To normalize the gradient at the maximizing points, we rescale the coordinates by setting
\[
  f_j(y):=x_j+\frac{y}{\ell_j},
  \qquad
  g_j:=\ell_j^2f_j^*g_{\mathfrak M},
  \qquad
  U^{(j)}:=H^{(j)}\circ f_j.
\]
Since $x_*$ lies in the interior of $\widetilde U$ and $\ell_j\to\infty$, every fixed ball in $\R^n$ is contained in $f_j^{-1}(\widetilde U)$ for all sufficiently large $j$. This remains true even if $x_*$ projects to the quotient singularity.

In these coordinates,
\[
  (g_j)_{ab}(y)
  =(g_{\mathfrak M})_{ab}
  \left(x_j+\frac{y}{\ell_j}\right).
\]
It follows that
\[
  g_j\longrightarrow g_{\mathrm{Euc}}
  \qquad\text{in }C^2_{\mathrm{loc}}(\R^n).
\]
Moreover, by the chain rule,
\[
  |\mathrm{d}U^{(j)}|_{g_j}
  =\ell_j^{-1}|\mathrm{d}H^{(j)}|_{g_{\mathfrak M}}\circ f_j.
\]
Thus our choice of the rescaling gives
\[
  |\mathrm{d}U^{(j)}|_{g_j}\le1,
  \qquad
  |\mathrm{d}U^{(j)}(0)|_{g_j}=1.
\]

We now consider the equation satisfied by $U^{(j)}$. Since
\[
  \Delta_{g_j}U^{(j)}
  =\ell_j^{-2}(\Delta_{g_{\mathfrak M}}H^{(j)})\circ f_j,
\]
and the quadratic gradient term has the same scaling as the Laplacian, we obtain
\[
  \begin{aligned}
    \Delta_{g_j}U^{(j)}
    &=\frac12 g_j^{ab}
    (\partial_aU^{(j)})(U^{(j)})^{-1}(\partial_bU^{(j)})\\
    &\quad+\ell_j^{-2}
    (a_0H^{(j)}-G_{t_j})\circ f_j.
  \end{aligned}
\]
In particular, the zeroth-order terms tend uniformly to zero under this rescaling.

The bounds
\[
  m_-I\le U^{(j)}\le m_+I,
  \qquad
  |\mathrm{d}U^{(j)}|_{g_j}\le1
\]
imply that the right-hand side of the rescaled equation is uniformly bounded. By the interior $W^{2,p}$ estimates and the Sobolev embedding theorem, taking $p>n/(1-\alpha)$, we obtain uniform local $C^{1,\alpha}$ bounds for $U^{(j)}$. Together with the uniform positive lower bound for $U^{(j)}$, these yield uniform local $C^{0,\alpha}$ bounds for the right-hand side. The interior Schauder estimates then give uniform local $C^{2,\alpha}$ bounds for $U^{(j)}$.

By a diagonal argument, after passing to a subsequence, we obtain
\[
  U^{(j)}\longrightarrow U_\infty
  \qquad\text{in }C^2_{\mathrm{loc}}(\R^n).
\]
Passing to the limit in the rescaled equation, we find that
\[
  \Delta U_\infty
  =\frac12\sum_{i=1}^n
  (U_\infty)_iU_\infty^{-1}(U_\infty)_i
  \qquad\text{on }\R^n,
\]
where $\Delta$ denotes the Euclidean Laplacian. Furthermore,
\[
  m_-I\le U_\infty\le m_+I,
  \qquad
  |\mathrm{d}U_\infty|\le1,
  \qquad
  |\mathrm{d}U_\infty(0)|=1.
\]
In particular, $U_\infty$ is nonconstant.

We show that $U_\infty$ is constant by applying the mean value inequality to the quadratic forms of $U_\infty$ and $J_\infty:=U_\infty^{-1}$. The limiting equation gives $\Delta U_\infty\ge0$. Differentiating $(J_\infty)_i=-J_\infty(U_\infty)_iJ_\infty$, we obtain
\[
 \begin{aligned}
 \Delta J_\infty
 &=2\sum_{i=1}^n (J_\infty)_iU_\infty(J_\infty)_i
   -J_\infty(\Delta U_\infty)J_\infty\\
 &=\tfrac32\sum_{i=1}^n (J_\infty)_iU_\infty(J_\infty)_i\ge0.
 \end{aligned}
\]
Thus $v^tU_\infty v$ and $v^tJ_\infty v$ are bounded subharmonic functions for every constant vector $v\in\R^k$.

For a scalar or matrix-valued function $F$ on $\R^n$, we denote its average over the Euclidean ball $B_R(x)$ by
\[
  \langle F\rangle_{R,x}
  :=\frac{1}{|B_R(x)|}\int_{B_R(x)}F(y)\,\mathrm{d}y.
\]
Since
\[
  m_-I\le\langle U_\infty\rangle_{R,0}\le m_+I,
\]
we may choose a sequence of radii $R_m\to\infty$ such that
\[
  \langle U_\infty\rangle_{R_m,0}
  \longrightarrow\bar U_\infty
\]
for some constant positive definite matrix $\bar U_\infty$.

We first observe that the same limit is obtained for every fixed center $x\in\R^n$. Indeed,
\[
  \begin{aligned}
    \big|\langle U_\infty\rangle_{R,x}
    -\langle U_\infty\rangle_{R,0}\big|
    &\le\|U_\infty\|_{L^\infty(\R^n)}
    \frac{|B_R(x)\mathbin{\triangle}B_R(0)|}{|B_R(0)|}\\
    &\longrightarrow0
    \qquad\text{as }R\to\infty,
  \end{aligned}
\]
where $\triangle$ denotes the symmetric difference. Hence
\[
  \langle U_\infty\rangle_{R_m,x}
  \longrightarrow\bar U_\infty
  \qquad\text{for every }x\in\R^n.
\]

Applying the mean value inequality to $v^tU_\infty v$, we obtain
\[
  v^tU_\infty(x)v
  \le v^t\langle U_\infty\rangle_{R_m,x}v.
\]
Letting $m\to\infty$ and using the arbitrariness of $v$, we conclude that
\[
  U_\infty(x)\le\bar U_\infty
  \qquad\text{for every }x\in\R^n.
\]

To obtain the reverse inequality, we need to identify the limit of the averages of $J_\infty$. Since $\bar U_\infty-U_\infty\ge0$, we have
\[
 \big\langle|\bar U_\infty-U_\infty|\big\rangle_{R_m,x}
 \le\tr\bigl(\bar U_\infty-\langle U_\infty\rangle_{R_m,x}\bigr)
 \longrightarrow0.
\]
Using $J_\infty-\bar U_\infty^{-1}=J_\infty(\bar U_\infty-U_\infty)\bar U_\infty^{-1}$ and $\bar U_\infty\ge U_\infty\ge m_-I$, we obtain
\[
 \big|\langle J_\infty\rangle_{R_m,x}-\bar U_\infty^{-1}\big|
 \le m_-^{-2}\big\langle|\bar U_\infty-U_\infty|\big\rangle_{R_m,x}
 \longrightarrow0.
\]
The mean value inequality now gives $J_\infty(x)\le\bar U_\infty^{-1}$. Inverting yields $U_\infty(x)\ge\bar U_\infty$, so $U_\infty\equiv\bar U_\infty$. This contradicts $|\mathrm{d}U_\infty(0)|=1$ and proves the uniform bound $\|\mathrm{d}H\|_{L^\infty(\mathfrak M)}\le C$.

We can now complete the proof of closedness. The uniform gradient bound, together with the uniform upper and positive lower bounds for $H$, gives a uniform bound for the right-hand side of
\[
  \Delta H
  =\frac12\sum_{i=1}^nH_iH^{-1}H_i+a_0H-G_t.
\]
As in the blow-up argument, the $W^{2,p}$ estimates with $p>n/(1-\alpha)$ and the Sobolev embedding theorem give a uniform $C^{1,\alpha}$ bound for $H$. Applying the Schauder estimates, we obtain a uniform $C^{2,\alpha}$ bound. Since $a_0$ and $G_t$ are uniformly bounded in $C^{1,\alpha}$, the right-hand side is now uniformly bounded in $C^{1,\alpha}$. A second application of the Schauder estimates gives
\[
  \|H\|_{C^{3,\alpha}(\mathfrak M)}\le C.
\]

Finally, suppose that $t_j\in\mathcal T$ and $t_j\to t_\infty\in[0,1]$. Let $H^{(j)}$ be the corresponding solutions. By the compact embedding of $C^{3,\alpha}$ into $C^{2,\alpha}$, after passing to a subsequence, we have
\[
  H^{(j)}\longrightarrow H_*
  \qquad\text{in }C^{2,\alpha}(\mathfrak M).
\]
The uniform positive lower bound implies that $H_*\ge m_-I$. Passing to the limit in the equation for $H^{(j)}$, we obtain
\[
  \mathcal P_{\mathfrak M}(H_*)=-G_{t_\infty}.
\]
Thus $t_\infty\in\mathcal T$, proving that $\mathcal T$ is closed.

Since $[0,1]$ is connected, we conclude that $\mathcal T=[0,1]$. Taking $t=1$ gives the desired positive definite solution, which is of class $C^{3,\alpha}$ by the preceding regularity argument. Uniqueness has already been established. This completes the proof of the lemma.
\end{proof}

\subsection{Conformal compactification}

\begin{proof}[Proof of Theorem~\ref{thm:spd}]
Fix $0<\alpha<1$. To apply Lemma~\ref{compact:lemma} on $\widehat M=M\cup\{p_\infty\}$, we first construct a $C^{3,\alpha}$ metric $\widehat g=w^2g$ on $\widehat M$ such that
\[
 R_{\widehat g}>0,\qquad r^2w\longrightarrow 1\quad\text{as }r\to\infty.
\]
We do this in two steps.

\emph{Regularity at the point at infinity.}
Choose a smooth positive function $w_0$ on $M$ which equals $r^{-2}$ near infinity and put $g_0=w_0^2g$. Recall that in the uniformizing chart at $p_\infty$ we have
\[
 y=\frac{x}{|x|^2},\qquad \rho=|y|=r^{-1},\qquad x=\frac{y}{\rho^2}.
\]
We give $\widehat M$ the orientation extending that of $M$. In the ALE coordinates, write $g_{ij}=\delta_{ij}+h_{ij}$. Since
\[
 D_yx=\rho^{-2}Q(y),\qquad Q(y)=I-2\frac{yy^t}{\rho^2},\qquad Q(y)^tQ(y)=I,
\]
the factor $w_0^2=\rho^4$ cancels the factor $\rho^{-4}$ from the change of coordinates. Thus the matrix of $g_0$ in the $y$ coordinates is
\[
 g_0(y)=I+Q(y)^t h(x(y))Q(y).
\]
In the ALE coordinates of order four fixed in the introduction, $D_x^\ell h=O(r^{-4-\ell})$. Since $D_y^j x=O(\rho^{-1-j})$ and $D_y^j Q=O(\rho^{-j})$, the chain rule gives
\[
 D_y^j(g_0-I)=O(\rho^{4-j}),\qquad 0\le j\le 4.
\]
In particular, $g_0-I$ and its derivatives through order three extend by zero at the origin. The fourth derivatives are bounded on the punctured ball, so the extended third derivatives are Lipschitz. Hence $g_0$ extends to a $C^{3,1}$ metric on $\widehat M$. The same estimates show that $R_{g_0}(p_\infty)=0$.

\emph{Positive scalar curvature.}
We now make a second conformal change. For the conformal Laplacian
\[
 L_{g_0}=-\Delta_{g_0}+\tfrac16 R_{g_0},
\]
the scalar curvature of $\phi^2g_0$ is $6\phi^{-3}L_{g_0}\phi$. It therefore suffices to find a positive function $\phi$ on $\widehat M$ such that $L_{g_0}\phi>0$. We shall show that a positive first eigenfunction of $L_{g_0}$ has this property.

For $u\in C^2(\widehat M)$, conformal covariance and the scalar flatness of $g$ give
\[
 L_{g_0}u=w_0^{-3}\bigl(-\Delta_g(w_0u)\bigr)\qquad\text{on }M.
\]
Since $\mathrm{d}V_{g_0}=w_0^4\,\mathrm{d}V_g$, integration by parts gives
\[
 \begin{aligned}
 \int_{\widehat M}\left(|\mathrm{d}u|_{g_0}^2+\tfrac16 R_{g_0}u^2\right)\,\mathrm{d}V_{g_0}
 &=\int_{\widehat M}uL_{g_0}u\,\mathrm{d}V_{g_0}\\
 &=-\int_M (w_0u)\Delta_g(w_0u)\,\mathrm{d}V_g\\
 &=\int_M |\mathrm{d}(w_0u)|_g^2\,\mathrm{d}V_g.
 \end{aligned}
\]
To justify the last equality, let $\boldsymbol{\nu}$ be the outward unit normal to $\{r=R\}$. Since $u$ is $C^2$ in the $y$ coordinates, we have $w_0u=O(r^{-2})$ and $|\mathrm{d}(w_0u)|_g=O(r^{-3})$. The area of $\{r=R\}$ is $O(R^3)$, so
\[
 \left|\int_{\{r=R\}}(w_0u)\,\partial_{\boldsymbol{\nu}}(w_0u)\,\mathrm{d}S_g\right|
 \le C R^3 R^{-2}R^{-3}=O(R^{-2}).
\]

Let $\lambda_1$ be the infimum of the Rayleigh quotient
\[
 \frac{\displaystyle\int_{\widehat M}\left(|\mathrm{d}u|_{g_0}^2+\tfrac16 R_{g_0}u^2\right)\,\mathrm{d}V_{g_0}}
      {\displaystyle\int_{\widehat M}u^2\,\mathrm{d}V_{g_0}},
 \qquad 0\ne u\in W^{1,2}(\widehat M).
\]
Since $R_{g_0}$ is bounded, a minimizing sequence normalized in $L^2(\widehat M,g_0)$ is bounded in $W^{1,2}(\widehat M)$. By the compact embedding into $L^2(\widehat M,g_0)$ and weak lower semicontinuity, the infimum is attained. Taking the absolute value of a minimizer, we obtain a nonnegative first eigenfunction $\phi$ satisfying
\[
 L_{g_0}\phi=\lambda_1\phi.
\]
Since $g_0\in C^{3,1}$ and $R_{g_0}\in C^{1,\alpha}$, interior $W^{2,p}$ estimates followed by Schauder estimates in uniformizing charts give $\phi\in C^{3,\alpha}(\widehat M)$. For $C>0$ sufficiently large we have $(\Delta_{g_0}-C)\phi\le0$. The strong minimum principle and the connectedness of $\widehat M$ thus give $\phi>0$ everywhere. Applying the preceding integral identity to $\phi$, we obtain
\[
 \lambda_1\int_{\widehat M}\phi^2\,\mathrm{d}V_{g_0}
 =\int_M |\mathrm{d}(w_0\phi)|_g^2\,\mathrm{d}V_g>0,
\]
where the strict inequality follows since $w_0\phi$ is positive on $M$ and tends to zero at infinity.

Normalize $\phi$ by $\phi(p_\infty)=1$ and put
\[
 w=\phi w_0,\qquad \widehat g=\phi^2g_0=w^2g\quad\text{on }M.
\]
Then $\widehat g$ extends to a $C^{3,\alpha}$ metric on $\widehat M$ with
\[
 R_{\widehat g}=6\phi^{-3}L_{g_0}\phi=6\lambda_1\phi^{-2}>0.
\]
Moreover, $r^2w=\phi\to1$ as $r\to\infty$.

\emph{Extension of the harmonic two-forms.}
We next show that the Gram matrix of the columns of $V$ with respect to $\widehat g$ extends across $p_\infty$ with the regularity required in Lemma~\ref{compact:lemma}. Let $\eta$ be any column of $V$. In dimension four, the Hodge star on two-forms is conformally invariant. Thus on $M$ we have
\[
 \mathrm{d}\eta=0,\qquad \mathrm{d}_{\widehat g}^*\eta=0,\qquad
 |\eta|_{\widehat g}^2\,\mathrm{d}V_{\widehat g}=|\eta|_g^2\,\mathrm{d}V_g.
\]
In particular, $\eta$ defines an $L^2$ two-form on $\widehat M$.

Let $\Delta_H$ denote the Hodge Laplacian of $\widehat g$. We first show that $\Delta_H\eta=0$ in the sense of distributions on $\widehat M$. Choose a smooth radial cutoff $\chi_\varepsilon$ which vanishes on $\{\rho\le\varepsilon\}$, equals one outside $\{\rho<2\varepsilon\}$ and satisfies $|\mathrm{d}\chi_\varepsilon|_{\widehat g}\le C\varepsilon^{-1}$. For a smooth two-form $\zeta$ on $\widehat M$, we test the two first-order equations above against $\chi_\varepsilon\mathrm{d}\zeta$ and $\chi_\varepsilon\mathrm{d}_{\widehat g}^*\zeta$, respectively. Integrating by parts gives
\[
 \begin{aligned}
 0&=\int_{\widehat M}\big\langle\eta,
 \mathrm{d}_{\widehat g}^*(\chi_\varepsilon\mathrm{d}\zeta)
 +\mathrm{d}(\chi_\varepsilon\mathrm{d}_{\widehat g}^*\zeta)
 \big\rangle_{\widehat g}\,\mathrm{d}V_{\widehat g}\\
 &=\int_{\widehat M}\chi_\varepsilon\langle\eta,\Delta_H\zeta\rangle_{\widehat g}\,\mathrm{d}V_{\widehat g}\\
 &\quad+\int_{D_\varepsilon}\big\langle\eta,
 \mathrm{d}\chi_\varepsilon\wedge\mathrm{d}_{\widehat g}^*\zeta
 -\iota_{\nabla_{\widehat g}\chi_\varepsilon}\mathrm{d}\zeta
 \big\rangle_{\widehat g}\,\mathrm{d}V_{\widehat g},
 \end{aligned}
\]
where $D_\varepsilon=\{\varepsilon<|y|<2\varepsilon\}/\Gamma$. Since $\operatorname{Vol}_{\widehat g}(D_\varepsilon)=O(\varepsilon^4)$, the absolute value of the last integral is bounded by
\[
 C_\zeta\|\eta\|_{L^2(D_\varepsilon,\widehat g)}
 \|\mathrm{d}\chi_\varepsilon\|_{L^2(D_\varepsilon,\widehat g)}
 \le C_\zeta\varepsilon\|\eta\|_{L^2(D_\varepsilon,\widehat g)}\longrightarrow0.
\]
Letting $\varepsilon\to0$ proves the distributional equation.

To obtain $W^{2,2}$ regularity, put $P=\Delta_H+\lambda$ for a sufficiently large constant $\lambda>0$. By the Weitzenb\"ock formula and the boundedness of the curvature of $\widehat g$, the bilinear form of $P$ is coercive on $W^{1,2}$ two-forms. The Lax--Milgram theorem and interior $W^{2,2}$ estimates in uniformizing charts show that $P$ maps $W^{2,2}$ two-forms onto $L^2$ two-forms on $\widehat M$. Let $\eta_\lambda\in W^{2,2}$ solve $P\eta_\lambda=\lambda\eta$. By the distributional equation, formal self-adjointness and density, we have
\[
 \int_{\widehat M}\langle\eta-\eta_\lambda,P\zeta\rangle_{\widehat g}\,\mathrm{d}V_{\widehat g}=0
\]
for every $W^{2,2}$ two-form $\zeta$ on $\widehat M$. Taking $P\zeta=\eta-\eta_\lambda$ gives $\eta=\eta_\lambda\in W^{2,2}$.

In dimension four, $W^{2,2}$ embeds into $W^{1,4}$. Thus the lower order terms in $\Delta_H\eta$ belong to $L^4$, and interior estimates for the scalar principal part give $\eta\in W^{2,4}$. Since $W^{2,4}$ embeds into $W^{1,p}$ for every $1<p<\infty$, the same argument gives $\eta\in W^{2,p}$. Taking $p>4/(1-\alpha)$ and applying the Sobolev embedding and then the Schauder estimates, we obtain successively $\eta\in C^{1,\alpha}$ and $\eta\in C^{2,\alpha}$.

\emph{Construction of the matrix potential.}
The Gram matrix $\widehat G$ of the extended forms is positive semidefinite and of class $C^{2,\alpha}$. Since $\widehat G=w^{-4}G$ and $\mathrm{d}V_{\widehat g}=w^4\,\mathrm{d}V_g$ on $M$,
\[
 \int_{\widehat M}\widehat G\,\mathrm{d}V_{\widehat g}
 =\int_M G\,\mathrm{d}V_g>0
\]
by the linear independence of the columns of $V$. Since $a_0=R_{\widehat g}/3$ is positive and of class $C^{1,\alpha}$, Lemma~\ref{compact:lemma} gives a unique $C^{3,\alpha}$ symmetric positive definite matrix field $\widehat H$ on $\widehat M$ satisfying
\[
 \mathcal P_{\widehat g}(\widehat H)=-\widehat G.
\]
Putting $H=w^2\widehat H$ on $M$ and using \eqref{eq:cov}, we obtain
\[
 \mathcal P_g(H)=w^4\mathcal P_{\widehat g}(\widehat H)=-G.
\]
Since $R_g=0$, this is the equation in \eqref{eq:spd}. Interior elliptic regularity gives smoothness of $H$ on $M$.

\emph{Decay at infinity.}
In the inverted coordinates we have
\[
 r^4H(x)=(\phi^2\widehat H)(y),\qquad
 H_\infty:=\widehat H(p_\infty)>0.
\]
Since $\phi(p_\infty)=1$ and $|y|=r^{-1}$, we obtain $r^4H-H_\infty=O(r^{-1})$. To obtain the corresponding estimates for derivatives of all orders, we use the equation for $H$ on rescaled annuli.

On the fixed annulus $\{1/2<|z|<2\}\subset\R^4$, let $\delta_R(z)=Rz$ and put
\[
 g_R=R^{-2}\delta_R^*g,\qquad V_R=R^2\delta_R^*V,\qquad
 H_R=R^4H\circ\delta_R,\qquad H_0(z)=|z|^{-4}H_\infty.
\]
By the ALE assumption, $g_R-g_{\mathrm{Euc}}=O(R^{-4})$ in every $C^{m,\alpha}$ norm on compact subannuli. Since $V$ extends continuously to $\widehat M$, we have
\[
 |V|_g=w^2|V|_{\widehat g}=O(r^{-4}),\qquad
 |V_R|_{g_R}(z)=R^4|V|_g(Rz)=O(1).
\]
The columns of $V_R$ are harmonic with respect to $g_R$. Interior elliptic estimates therefore give uniform bounds for $V_R$ in every $C^{m,\alpha}$ norm on compact subannuli. Rescaling back gives $V=O_*(r^{-4})$. In particular, in the same norms,
\[
 R^6G(Rz)=R^{-2}\operatorname{Gram}_{g_R}(V_R)=O(R^{-2}).
\]

The equation for $H_R$ is
\[
 \Delta_{g_R}H_R-\tfrac12 g_R^{ij}(\partial_iH_R)H_R^{-1}(\partial_jH_R)
 =-R^6G(Rz).
\]
By the formula for $r^4H$,
\[
 H_R(z)=|z|^{-4}(\phi^2\widehat H)\left(\frac{z}{R|z|^2}\right).
\]
It follows that $H_R-H_0=O(R^{-1})$ in $C^{1,\alpha}$ and that $H_R$ is uniformly positive definite for large $R$.

Suppose that $H_R-H_0=O(R^{-1})$ locally in $C^{m+1,\alpha}$ for some $m\ge0$. Then $H_R^{-1}-H_0^{-1}=O(R^{-1})$ in the same norm. Since $H_0$ solves the homogeneous equation for the Euclidean metric, subtracting its equation from that for $H_R$ gives
\[
 \Delta_{g_R}(H_R-H_0)=O(R^{-1})\qquad\text{locally in }C^{m,\alpha}.
\]
Interior Schauder estimates give $H_R-H_0=O(R^{-1})$ locally in $C^{m+2,\alpha}$. By induction and rescaling, we obtain
\[
 D_x^\ell\bigl(H-r^{-4}H_\infty\bigr)=O(r^{-5-\ell})
 \qquad\text{for every integer }\ell\ge0.
\]
This proves the asymptotic expansion in \eqref{eq:spd}.

\emph{Uniqueness.}
Let $\widetilde H$ be another solution of \eqref{eq:spd}, with limiting matrix $\widetilde H_\infty>0$. We show that $w^{-2}\widetilde H$ extends to a solution of the same equation as $\widehat H$ on $\widehat M$. Near infinity,
\[
 w^{-2}\widetilde H=\phi^{-2}r^4\widetilde H\longrightarrow\widetilde H_\infty.
\]
Moreover, $D_x(r^4\widetilde H)=O(r^{-2})$ and $D_yx=O(r^2)$, so the first derivatives of $w^{-2}\widetilde H$ in the punctured chart are bounded. Thus the extension is Lipschitz and positive definite.

By \eqref{eq:cov}, the equation holds away from $p_\infty$. Testing the weak formulation with a smooth matrix field multiplied by $\chi_\varepsilon$, we see that the term involving $\mathrm{d}\chi_\varepsilon$ is bounded in absolute value by
\[
 C\|\mathrm{d}\chi_\varepsilon\|_{L^1(D_\varepsilon,\widehat g)}
 =O(\varepsilon^3).
\]
Letting $\varepsilon\to0$, we obtain the equation weakly on all of $\widehat M$. Since the first derivatives and the inverse of the extended matrix field are bounded, its Laplacian is bounded. Interior $W^{2,p}$ estimates with $p>4/(1-\alpha)$ give $C^{1,\alpha}$ regularity. Two applications of the Schauder estimates then give $C^{3,\alpha}$ regularity. By uniqueness in Lemma~\ref{compact:lemma}, we have $w^{-2}\widetilde H=\widehat H$ on $\widehat M$. Hence $\widetilde H=H$ on $M$ and $\widetilde H_\infty=H_\infty$.
\end{proof}
\section{Integral identities and a Codazzi formula}\label{sec:identities}

Let $V$ and $H$ be as in Theorem~\ref{thm:spd}. We now use the asymptotic expansion of $H$ to obtain the factor $k\omega$ in \eqref{goal}. We shall express $16k\omega$ as the integral of a function containing $|S|^2$. The formula for $\Delta s$ in Section~\ref{sec:spd} will then allow us to compare this term with the Weyl energy by completing the square.

\subsection{Notation and preliminary computations}
Reversing the orientation interchanges $\Lambda^+$ and $\Lambda^-$. Thus in Sections~\ref{sec:identities}--\ref{sec:estimates} we may assume that $\sigma=+$ and write $W=W^+$. We write $B:C$ for the full contraction of two arrays of the same size in orthonormal frames.

\emph{The column frame.}
Recall that $K=H^{-1}\mathrm{d}H$ in the fixed column frame and that $\Dd=\partial+K/2$ preserves $H$. On tensors with both tangent and column indices, we use the Levi-Civita connection on the tangent indices. On the column indices, we use either the flat connection $\partial$ or the metric connection $\Dd=\partial+\frac12K$. We denote the resulting connections by $\nabla$ and $\Dd$, respectively. We use $\Dd$ when we also differentiate the column indices using the metric connection. Since $V$ maps the column bundle to $\Lambda^+$ and $K$ is an endomorphism-valued one-form, in the fixed frame we have
\[
 \Dd_i V=\nabla_i V-\tfrac12 VK_i,\qquad
 \Dd_i K_j=\nabla_i K_j+\tfrac12[K_i,K_j].
\]

We pass to the $H$-orthonormal frame given by the columns of $H^{-1/2}$. In this frame the adjoint is represented by the transpose. In particular, the matrix representing $K_i$ becomes
\[
 H^{1/2}(H^{-1}H_i)H^{-1/2}=H^{-1/2}H_iH^{-1/2},
\]
which is symmetric. Unless otherwise indicated, we use this frame for all column indices below and continue to write $K_i$ for this matrix.

The matrices of $V$ and $\nabla_i V$ in the new frame are
\[
 A=VH^{-1/2},\qquad Z_i=(\nabla_i V)H^{-1/2}.
\]
Here the right-hand sides use the fixed frame. Transforming the formula for $\Dd_i V$ gives
\[
 \Dd_i A=Z_i-\tfrac12 T_i,\qquad T_i:=A K_i.
\]
Indeed, if $L_H=H^{-1/2}$, the connection matrix in the new frame is $L_H^{-1}\partial_iL_H+\tfrac12 L_H^{-1}(H^{-1}H_i)L_H$. Its first term cancels the term $V\partial_i L_H$ from differentiating $A=VL_H$. No commutativity of $H$ and $H_i$ is needed.

The two products
\[
 G_H:=A^tA=H^{-1/2}GH^{-1/2},\qquad S=AA^t
\]
act on the column bundle and on $\Lambda^+$, respectively. They have the same nonzero eigenvalues with multiplicities. In particular,
\[
 s=\tr S=\tr G_H,\qquad |S|^2=|G_H|^2,\qquad
 W:S=W:\mathring{S},
\]
where $\mathring S=S-sI/3$ as in Section~\ref{sec:spd} and the last equality follows from $\tr W=0$.

\emph{Derivatives of $K$.}
To use the equation for $H$, we put
\[
 U_{ij}=\Dd_iK_j,\qquad
 \Theta_{ij}=K_i\circ K_j,\qquad D=\tr_g\Theta=\sum_i K_i^2,
\]
where $D_1\circ D_2=(D_1D_2+D_2D_1)/2$ is the Jordan product. In the fixed frame, differentiating $K=H^{-1}\mathrm{d}H$ gives
\[
 \nabla_i K_j-\nabla_j K_i=-[K_i,K_j],\qquad
 U_{ij}=H^{-1}(\nabla^2H)_{ij}-\Theta_{ij}.
\]
The first identity is the Maurer--Cartan equation. It gives the curvature of $\Dd$ by expanding $\Dd=\partial+K/2$. The second identity gives $\tr_g U=H^{-1}\Delta H-D$ in this frame. Using \eqref{eq:spd} and returning to the $H$-orthonormal frame, we obtain
\begin{equation}\label{geom}
 U_{ij}=U_{ji},\qquad \tr_g U=-G_H-D/2,\qquad
 F^{\Dd}_{ij}=-[K_i,K_j]/4.
\end{equation}
Since $\Dd$ preserves $H$, the covariant derivative of each $H$-self-adjoint endomorphism is again $H$-self-adjoint. Thus each $U_{ij}$ is also symmetric in the column indices.

We shall separate the trace and trace-free parts of $U-\Theta/2$ in the tangent indices. By \eqref{geom}, its trace is $-G_H-D$, so its trace-free part is
\[
 X_{ij}:=U_{ij}-\tfrac12\Theta_{ij}+\tfrac14 g_{ij}(G_H+D).
\]
Put $d=\tr D=|K|^2$ and $\mathcal{C}=\sum_{i,j}|[K_i,K_j]|^2$. We use $\mathrm{d}$ for exterior differentiation. Taking the column trace of the middle identity in \eqref{geom} and using $\tr K=\mathrm{d}\log\det H$ gives
\[
 -\Delta\log\det H=s+\tfrac12 d.
\]
The two terms on the right will give rise to our two integral identities.

\emph{The constraint on the first derivatives of the forms.}
Identify a local oriented orthonormal tangent frame with the standard basis of $\mathbb H$. Let $J_1,J_2,J_3$ act by left multiplication by the imaginary quaternion units, with $J_1J_2=J_3$. We use the components $(J_a)_{ij}=g(\mathbf e_i,J_a\mathbf e_j)$. Since
\[
 J_a:J_b=4\delta_{ab},\qquad
 \langle\eta,\eta'\rangle_{\Lambda^2}=\tfrac12\eta:\eta',
\]
the matrices $J_a/2$ are orthonormal under full contraction, while the two-forms $J_a/\sqrt2$ form an orthonormal basis of $\Lambda^+$. We use the latter basis on every $\Lambda^+$ index. At the point of differentiation we take the tangent frame parallel to first order.

Using $g$ to identify one-forms with vectors, regard $Z$ and $T$ as $3\times k$ arrays of one-forms. For such an array $Y=(\mathbf{Y}_{a\alpha})$, define
\[
 (QY)_\alpha=\sum_{a=1}^3J_a\mathbf{Y}_{a\alpha}.
\]
The equation $\mathrm{d}^*\eta_\alpha=0$ for each column of $V$ reads $\sum_i\nabla_i(\eta_\alpha)_{ij}=0$. Expressing the forms in the basis $J_a/\sqrt2$ and multiplying on the right by $H^{-1/2}$ gives $QZ=0$. Equivalently, this follows from closedness and self-duality.

Since $QQ^t=\sum_a J_aJ_a^t=3I$, the orthogonal projection onto $\ker Q$ is $\Pi=I-Q^tQ/3$. In particular $Z:T=Z:\Pi T$. To complete the square in $Z$ we shall use
\[
 Z_*=Z-\tfrac32\Pi T,\qquad \xi=|QT|^2-|T|^2.
\]
Indeed, $|T|^2=\sum_i\tr(K_iG_HK_i)=G_H:D$, so
\[
 3|\Pi T|^2=3|T|^2-|QT|^2=2G_H:D-\xi.
\]

\subsection{Two integral identities}
By Theorem~\ref{thm:spd}, the leading term of $K$ is $-4I\,\mathrm{d}r/r$. Thus $d=16kr^{-2}+O_*(r^{-3})$, so integrating $-\tfrac12\Delta d$ over $M$ gives the boundary term $16k\omega$. The formula for $\Delta s$ in Section~\ref{sec:spd} supplies the Weyl curvature term needed to complete the square. We shall add opposite divergence terms to $-\tfrac12\Delta d$ and $-\Delta s$ to complete the squares in $U$ and $Z$, respectively. Define
\[
 \mathcal A=\tfrac34|G_H|^2-|X|^2-\tfrac5{16}\mathcal{C},\qquad
 \mathcal B=2W:\mathring{S}-|Z_*|^2-|G_H|^2-\tfrac34\xi.
\]

\begin{lem}\label{lem:integrals}
The following integrals converge absolutely and satisfy
\begin{equation}\label{eq:integrals}
 \int_M\mathcal A\,\mathrm{d}V_g=16k\omega,\qquad
 \int_M\mathcal B\,\mathrm{d}V_g=0.
\end{equation}
\end{lem}
\begin{proof}
\emph{The first identity.}
Since $\tfrac12\nabla_i d=\tr(K_jU_{ij})$, computing $\Delta d$ requires the divergence of $U$. Write $U_{\mathrm{tr}}=\tr_g U$. By the symmetry of $U$ and the curvature formula in \eqref{geom},
\[
 \Dd_i U_{ij}=\Dd_i\Dd_j K_i
 =\Dd_j U_{\mathrm{tr}}+R_{ijim}K_m-\tfrac14[[K_i,K_j],K_i].
\]
Here we use $[\nabla_i,\nabla_j]\alpha_l=R_{ijlm}\alpha_m$ for one-forms, so the Riemannian curvature term vanishes by Ricci flatness. For the column curvature term, cyclicity of the trace and skew-symmetry of $[K_i,K_j]$ give, for fixed $i,j$,
\[
 \tr([[K_i,K_j],K_i]K_j)=\tr([K_i,K_j]^2)=-|[K_i,K_j]|^2.
\]
To cancel the term containing $\Dd_j U_{\mathrm{tr}}$, we subtract the divergence of the one-form with components $\tr(K_i U_{\mathrm{tr}})$. By the product rule,
\begin{align*}
 \nabla_i\tr(K_jU_{ij}-K_iU_{\mathrm{tr}})&=|U|^2-|U_{\mathrm{tr}}|^2+\mathcal{C}/4,\\
 \nabla_i\tr(K_iD)&=U_{\mathrm{tr}}:D+2U:\Theta,
\end{align*}
where the second line follows from $\Dd_i D=\sum_j(U_{ij}K_j+K_jU_{ij})$.

By \eqref{geom}, $U_{\mathrm{tr}}+D/2=-G_H$. Thus subtracting half the second line from the first leaves the correction $\mathbf{m}^0_i:=\tr(G_HK_i)$. Its contribution to the boundary integral tends to zero as $R\to\infty$. Completing the square in $U$ gives
\begin{align*}
 \tfrac12\Delta d+\operatorname{div}\mathbf{m}^0
 &=|U-\Theta/2|^2-\tfrac14|\Theta|^2\\
 &\quad-|U_{\mathrm{tr}}|^2-\tfrac12 U_{\mathrm{tr}}:D+\tfrac14\mathcal{C}.
\end{align*}
The symmetric and skew-symmetric parts of $K_iK_j$ are $\Theta_{ij}$ and $[K_i,K_j]/2$. Since $\sum_{i,j}|K_iK_j|^2=\sum_{i,j}\tr(K_i^2K_j^2)=|D|^2$, we obtain
\[
 |\Theta|^2=|D|^2-\tfrac14\mathcal{C},\qquad
 |U-\Theta/2|^2=|X|^2+\tfrac14|G_H+D|^2,
\]
where the second equality follows by separating the trace in the tangent indices. Substituting these expressions and $U_{\mathrm{tr}}=-G_H-D/2$, we see that the terms in $|D|^2$ and $G_H:D$ cancel. Hence
\[
 \tfrac12\Delta d+\operatorname{div}\mathbf{m}^0
 =|X|^2-\tfrac34|G_H|^2+\tfrac5{16}\mathcal{C}=-\mathcal A.
\]

To justify the integration, recall that $V=O_*(r^{-4})$ by the proof of Theorem~\ref{thm:spd}. Since $r^4H$ tends to a positive definite matrix with error $O_*(r^{-1})$, the same error estimate holds for its inverse square root. It follows that $A=O_*(r^{-2})$, $G_H=O_*(r^{-4})$ and
\begin{align*}
 K&=-4I\,\mathrm{d}r/r+O_*(r^{-2}),&
 U&=4I(2\mathrm{d}r\otimes\mathrm{d}r-g)/r^2+O_*(r^{-3}),\\
 \Theta/2&=8I\,\mathrm{d}r\otimes\mathrm{d}r/r^2+O_*(r^{-3}),&
 gD/4&=4I\,g/r^2+O_*(r^{-3}).
\end{align*}
The terms of order $r^{-2}$ cancel in $X$, so $X=O_*(r^{-3})$. Since the leading term of $K$ is scalar, $[K_i,K_j]=O_*(r^{-4})$. Thus all three terms in $\mathcal A$ are integrable.

Let $\Omega_R$ be the compact truncation at $r=R$, with outward unit normal $\boldsymbol{\nu}$ and induced hypersurface measure $\mathrm{d}S_g$. The expansion of $K$ gives
\[
 d=16k r^{-2}+O_*(r^{-3}),\qquad \mathbf{m}^0=O_*(r^{-5}),
\]
where the factor $k$ comes from $\tr I=k$ on the column bundle. Since $\partial_{\boldsymbol{\nu}} r=1+O(R^{-4})$ and $\operatorname{Area}_g(\partial\Omega_R)\sim\omega R^3$, the divergence theorem gives
\begin{align*}
 \int_M\mathcal A\,\mathrm{d}V_g
 &=-\lim_{R\to\infty}\int_{\partial\Omega_R}
 \big(\tfrac12\partial_{\boldsymbol{\nu}}d+\mathbf{m}^0(\boldsymbol{\nu})\big)\,\mathrm{d}S_g\\
 &=-\lim_{R\to\infty}\int_{\partial\Omega_R}
 \big(-16kR^{-3}+O(R^{-4})\big)\,\mathrm{d}S_g=16k\omega.
\end{align*}

\emph{The second identity.}
We return to the formula for $\Delta s$ preceding Theorem~\ref{thm:spd}. To check the curvature sign, let $\eta$ be a column of $V$ and put $\Delta^\nabla=\tr_g\nabla^2$. Applying $\nabla^i$ to $(\mathrm{d}\eta)_{ijk}=0$ and using $\mathrm{d}^*\eta=0$ gives
\begin{align*}
 0&=(\Delta^\nabla\eta)_{jk}+[\nabla_i,\nabla_j]\eta_{ki}
       +[\nabla_i,\nabla_k]\eta_{ij}\\
  &=(\Delta^\nabla\eta)_{jk}+(R_{ikjm}-R_{ijkm})\eta_{im}
   =(\Delta^\nabla\eta)_{jk}+2(W\eta)_{jk}.
\end{align*}
Here the Ricci terms vanish and $R_{ikjm}-R_{ijkm}=R_{jkim}$ by the first Bianchi identity.

In the formula for $\Delta s$, we have
\[
 (\nabla_i V-VH^{-1}H_i)H^{-1/2}=Z_i-T_i,\qquad
 \tr(H^{-1}GH^{-1}\Delta H)=\tfrac12|T|^2-|G_H|^2
\]
by the change of frame and \eqref{eq:spd}. Hence
\begin{equation}\label{SA}
 \Delta s=-4W:\mathring{S}+|G_H|^2+2|Z-T|^2-\tfrac12|T|^2.
\end{equation}
To complete the square in $Z$ subject to $QZ=0$, we use the same one-form $\mathbf{m}^0$ as above. Differentiating $G_H=A^tA$ gives
\[
 \Dd_i G_H=Z_i^tA+A^tZ_i-G_H\circ K_i.
\]
Contracting with $K_i$ and adding $G_H:U_{\mathrm{tr}}$ yields
\begin{equation}\label{divm}
 \operatorname{div}\mathbf{m}^0
 =2Z:T-\tfrac32 G_H:D-|G_H|^2
 =2Z_*:T+\tfrac12 G_H:D-\xi-|G_H|^2,
\end{equation}
where we used $3|\Pi T|^2=2G_H:D-\xi$. Subtracting \eqref{divm} from \eqref{SA} gives
\begin{align*}
 \Delta s-\operatorname{div}\mathbf{m}^0
 &=-4W:\mathring{S}+2|G_H|^2+2|Z|^2-6Z:T+3|T|^2\\
 &=-4W:\mathring{S}+2|G_H|^2+2|Z_*|^2+\tfrac32\xi=-2\mathcal B.
\end{align*}
Indeed, $Z:T=Z:\Pi T$, so completing the square leaves $3|T|^2-\tfrac92|\Pi T|^2=\tfrac32\xi$.

Since $Z,T=O_*(r^{-3})$ and $W=O_*(r^{-6})$, $\mathcal B$ is integrable. Also $\mathrm{d}s-\mathbf{m}^0=O_*(r^{-5})$, so
\[
 \int_M\mathcal B\,\mathrm{d}V_g
 =-\tfrac12\lim_{R\to\infty}\int_{\partial\Omega_R}
 (\mathrm{d}s-\mathbf{m}^0)(\boldsymbol{\nu})\,\mathrm{d}S_g=0.
\]
\end{proof}

The two divergences involving $\mathbf{m}^0$ cancel when we combine the pointwise identities. In view of \eqref{geom}, this gives
\[
 \mathcal A+2\mathcal B=-\Delta(s+d/2)=\Delta^2\log\det H.
\]
Keeping the two identities separate allows us to choose the coefficients of $\mathcal A$ and $\mathcal B$ independently.

\emph{Derivatives of the weights.}
In Section~\ref{decomp} we shall use weights depending on $s$ and $d$. To compute their derivatives, define the one-forms
\[
 \mathbf{j}^0_i=\tr(DK_i),\qquad \mathbf{n}^0_i=\tr(X_{ij}K_j).
\]
We claim that
\begin{align}
 (\mathrm{d}s)_i&=2A:Z_{*i}+\mathbf{m}_i^0,\qquad
 \nabla_i d=2\mathbf{n}_i^0+(\mathbf{j}_i^0-\mathbf{m}_i^0)/2,\label{diffL}\\
 \operatorname{div}\mathbf{j}^0&=2X:\Theta-\mathcal{C}/4-\tfrac32G_H:D.\label{divj}
\end{align}
Indeed, differentiating $s=|A|^2$ gives $(\mathrm{d}s)_i=2A:Z_i-\mathbf{m}_i^0$. Since $AK_jA^t$ is symmetric and $J_aJ_b+J_bJ_a=-2\delta_{ab}I$,
\[
 A:(Q^tQT)_i
 =\sum_{a,b,j}(-J_aJ_b)_{ij}(AK_jA^t)_{ab}=A:T_i=\mathbf{m}_i^0.
\]
Thus $A:(\Pi T)_i=2\mathbf{m}_i^0/3$, which proves the first equality in \eqref{diffL}. For the second, substitute $U=X+\Theta/2-g(G_H+D)/4$ in $\nabla_i d=2\tr(U_{ij}K_j)$ and use $\sum_j\tr(\Theta_{ij}K_j)=\mathbf{j}_i^0$. The same substitution in $\operatorname{div}\mathbf{j}^0=2U:\Theta+U_{\mathrm{tr}}:D$ gives \eqref{divj}.

\subsection{A preliminary energy bound}
By \eqref{eq:integrals}, a pointwise lower bound of the form $|W|^2\ge\ell\mathcal A+\gamma\mathcal B$ would imply $E^\sigma\ge16\ell k\omega$. We first ask how large we can take $\ell$ by completing the square in $W$.

Suppose $k=1$. Then $G_H$ is the scalar $s$, $|\mathring{S}|^2=2s^2/3$ and $\mathcal{C}=0$. Also $K$ is a scalar one-form and $QT=(\sum_a A_{a1}J_a)K$. By the quaternion relations, $|QT|^2=s|K|^2=|T|^2$, so $\xi=0$. For $\ell,\gamma>0$ we obtain
\begin{align*}
 |W|^2-\ell\mathcal A-\gamma\mathcal B
 &=|W-\gamma\mathring{S}|^2+\ell|X|^2+\gamma|Z_*|^2\\
 &\quad+\big(\gamma-\tfrac23\gamma^2-\tfrac34\ell\big)s^2.
\end{align*}
The maximum of $\gamma-2\gamma^2/3$ is $3/8$ at $\gamma=3/4$. Thus the largest $\ell$ for which the coefficient of $s^2$ can be nonnegative is $1/2$. Integrating gives
\[
 E^\sigma-8\omega
 =\int_M\left(|W-\tfrac34\mathring{S}|^2+\tfrac12|X|^2+\tfrac34|Z_*|^2\right)\,\mathrm{d}V_g\ge0.
\]
As we shall see in Section~\ref{sec:end}, when $|\Gamma|=2$ we shall need a lower bound strictly greater than $10\omega$ to rule out one of the cases allowed by the topological formulas.

For arbitrary $k$, we have $|\mathring{S}|^2=|G_H|^2-s^2/3$. The same choice of coefficients gives
\begin{align*}
 |W|^2-\tfrac12\mathcal A-\tfrac34\mathcal B
 &=|W-\tfrac34\mathring{S}|^2+\tfrac12|X|^2+\tfrac34|Z_*|^2\\
 &\quad+\tfrac3{16}(s^2-|G_H|^2)+\tfrac5{32}\mathcal{C}+\tfrac9{16}\xi.
\end{align*}
Since $G_H$ is positive semidefinite, $s^2-|G_H|^2\ge0$. For $k=1$ all three terms on the last line vanish.

For $k=2$, even the sum of these terms can be negative. Indeed, at a point fix a unit covector $\boldsymbol{\beta}$ and consider the algebraic data
\[
 A=\begin{pmatrix}1&0\\0&1\\0&0\end{pmatrix},
 \qquad K=\frac1{\sqrt2}\begin{pmatrix}J_3\boldsymbol\beta&\boldsymbol\beta\\\boldsymbol\beta&-J_3\boldsymbol\beta\end{pmatrix}.
\]
The two columns of $\sqrt2\,QT$ are $(J_1J_3+J_2)\boldsymbol\beta$ and $(J_1-J_2J_3)\boldsymbol\beta$, both zero. Thus $\xi=-|T|^2=-2$. To compute $\mathcal C$, choose an orthonormal coframe beginning with $\boldsymbol\beta,J_3\boldsymbol\beta$. Only $K_1$ and $K_2$ are nonzero, and $|[K_1,K_2]|^2=2$. Since $s^2-|G_H|^2=2$ and $\mathcal C=4$, the remainder is
\[
 \tfrac3{16}(s^2-|G_H|^2)+\tfrac5{32}\mathcal C+\tfrac9{16}\xi
 =\tfrac38+\tfrac58-\tfrac98=-\tfrac18.
\]
Taking $W=\tfrac34\mathring S$, $X=0$ and $Z=\tfrac32\Pi T$ makes all three squares vanish while preserving $QZ=0$. Thus the closure constraint alone does not suffice to prove the pointwise estimate for several columns.

\subsection{A Codazzi identity}
To improve the preceding estimate we shall add weighted divergences. In particular, to change the coefficient of $W:\mathring{S}$ in the square completion, we need a divergence containing this curvature term. Recall that $U_{jl}=\Dd_j K_l$. Antisymmetrizing $\Dd_i U_{jl}$ in $i,j$ gives a curvature commutator. To select the self-dual part of the Riemannian curvature and pair it with $\mathring{S}$, we put
\[
 T^{S}_{ijlp}=\sum_{a,b}\mathring{S}_{ab}(J_a)_{ij}(J_b)_{lp},\qquad
 \mathbf{P}_i^0=T^{S}_{ijlp}\tr(X_{jl}K_p).
\]
As we shall see, replacing $X_{jl}$ by $U_{jl}$ in this contraction leaves $\mathbf{P}^0$ unchanged.

\begin{lem}\label{cod}
The divergence of $\mathbf{P}^0$ is given by
\begin{equation}\label{codazzi}
\begin{aligned}
 \operatorname{div}\mathbf{P}^0
 ={}&d\,(W:\mathring{S})
   +\tfrac3{32}T^{S}_{ijlp}\langle[K_i,K_j],[K_l,K_p]\rangle_{\rm HS}\\
 &+(\nabla_i T^{S}_{ijlp})\tr(X_{jl}K_p)
   +T^{S}_{ijlp}\tr\big(X_{jl}(X_{ip}+\Theta_{ip})\big).
\end{aligned}
\end{equation}
\end{lem}
\begin{proof}
The tensor $T^S$ is skew-symmetric in each pair $i,j$ and $l,p$. Every contraction between the two pairs vanishes by the quaternion relations and the symmetry and trace-freeness of $\mathring{S}$. Moreover, $\tr(\Theta_{jl}K_p)$ is symmetric in $j,l,p$ by cyclicity of the trace and transposition. Thus both correction terms in $X_{jl}-U_{jl}$ drop out of $\mathbf{P}^0$.

Differentiating $\mathbf{P}_i^0=T^S_{ijlp}\tr(U_{jl}K_p)$, we obtain
\begin{align*}
 \operatorname{div}\mathbf{P}^0
 &= (\nabla_i T^S_{ijlp})\tr(X_{jl}K_p)\\
 &\quad+T^S_{ijlp}\tr((\Dd_iU_{jl})K_p)
       +T^S_{ijlp}\tr(U_{jl}U_{ip}).
\end{align*}
In the first term, we have used the same symmetries for the derivative of $T^S$. In a tangent frame parallel to first order, we compute this derivative using
\[
 \nabla_i\mathring{S}=(\Dd_iA)A^t+A(\Dd_iA)^t-\tfrac13(\mathrm{d}s)_iI.
\]

\emph{The curvature terms.}
Antisymmetry in $i,j$ and \eqref{geom} give
\begin{align*}
 T^S_{ijlp}\tr((\Dd_iU_{jl})K_p)
 &=\tfrac12 T^S_{ijlp}\tr\big(([\Dd_i,\Dd_j]K_l)K_p\big)\\
 &=\tfrac12 T^S_{ijlp}\left(R_{ijlm}\tr(K_mK_p)
   -\tfrac14\tr([[K_i,K_j],K_l]K_p)\right).
\end{align*}
The contraction in $i,j$ selects the self-dual component of the curvature. By Ricci flatness and the normalization of our basis of $\Lambda^+$, we may therefore replace $R_{ijlm}$ in this contraction by $\tfrac12 W_{ac}(J_a)_{ij}(J_c)_{lm}$. Since $J_a:J_b=4\delta_{ab}$,
\[
 \tfrac12T^S_{ijlp}R_{ijlm}\tr(K_mK_p)
 =\mathring{S}_{ab}W_{ac}(J_b)_{lp}(J_c)_{lm}\tr(K_mK_p)
 =d\,(W:\mathring{S}).
\]
Indeed, $\tr(K_mK_p)$ is symmetric in $m,p$, and the symmetric part of $\sum_l(J_b)_{lp}(J_c)_{lm}$ in these indices is $\delta_{bc}g_{mp}$.

For the column curvature term, put $C_{ij}=[K_i,K_j]$. Since $C_{ij}$ is skew-symmetric,
\[
 \tr([C_{ij},K_l]K_p)=\tr(C_{ij}C_{lp})
 =-\langle C_{ij},C_{lp}\rangle_{\rm HS}.
\]
Thus this term contributes $\tfrac18 T^S_{ijlp}\langle C_{ij},C_{lp}\rangle_{\rm HS}$.

\emph{The quadratic term in $U$.}
In $T^S_{ijlp}\tr(U_{jl}U_{ip})$ we can replace $U$ by $X+\Theta/2$ since the trace terms vanish. The two mixed terms agree upon interchanging $i,j$ and $l,p$ simultaneously. Hence
\[
 T^S_{ijlp}\tr(U_{jl}U_{ip})
 =T^S_{ijlp}\tr\big(X_{jl}(X_{ip}+\Theta_{ip})\big)
 +\tfrac14T^S_{ijlp}\tr(\Theta_{jl}\Theta_{ip}).
\]
Expanding the Jordan products and using cyclicity and transposition, we find
\[
 \tr(\Theta_{jl}\Theta_{ip})
 =\tfrac12\tr(K_iK_jK_lK_p)+\tfrac12\tr(K_iK_lK_jK_p).
\]
The second trace is symmetric in $l,p$. Antisymmetrizing the first trace in both $i,j$ and $l,p$ gives $\tfrac14\tr(C_{ij}C_{lp})$. It follows that
\[
 T^S_{ijlp}\tr(\Theta_{jl}\Theta_{ip})
 =-\tfrac18T^S_{ijlp}\langle C_{ij},C_{lp}\rangle_{\rm HS}.
\]
The total coefficient of the commutator contraction is therefore $1/8-1/32=3/32$. This proves \eqref{codazzi}.
\end{proof}
\section{Reduction to a quadratic form in four variables}\label{decomp}
We seek a lower bound of the form $E^\sigma>16\ell k\omega$. By Lemma~\ref{lem:integrals}, for any $\ell,\gamma>0$ we have
\[
 \int_M\bigl(|W|^2-\ell\mathcal A-\gamma\mathcal B\bigr)\,\mathrm{d}V_g
 =E^\sigma-16\ell k\omega.
\]
Thus we would like to make the integrand positive by adding divergences with zero integral over $M$. The preliminary estimate in Section~\ref{sec:identities} suggests two changes. We need more freedom in completing the square in $W$, and for several columns we also need to control the term involving $\xi$.

We proceed in four steps.
\begin{enumerate}
\item We introduce three weighted divergences and show that it suffices to prove the pointwise inequality where both $A$ and $K$ are nonzero.
\item At such a point we normalize $|A|^2=1$. An oriented orthonormal eigenbasis of $AA^t$ gives three complex structures on the tangent space. We use them to decompose $X$ and contract each component with $K/|K|$.
\item We separate the means of the three resulting vectors from their deviations and obtain two estimates for the mixed terms.
\item We minimize in $W$ and in the first derivatives of the forms subject to the closure equations. This leaves the same four-variable quadratic form in each tangent coordinate, independently of $k$, together with three groups of terms that we estimate in Section~\ref{sec:estimates}.
\end{enumerate}

\subsection{Reduction to a pointwise inequality}\label{sec:integration}
Recall that $s=|A|^2$ and $d=|K|^2$. To allow the weights to depend on the relative sizes of $A$ and $K$, fix $c>0$ and put
\[
 \mathcal L_c=s+cd,\qquad \theta=\frac{s}{\mathcal L_c}\quad\text{on }\{\mathcal L_c>0\}.
\]
Let $\mathcal P,\mathcal F,\mathcal J$ be polynomials in $\theta$ with $\mathcal F(0)=\mathcal J(0)=0$. We consider
\begin{equation}\label{objective}
 \mathcal I=|W|^2-\ell\mathcal A-\gamma\mathcal B+
 \operatorname{div}\big(\mathcal{P} \mathbf{m}^0+(\mathcal{F}/s)\mathbf{P}^0+\mathcal{J} \mathbf{j}^0\big).
\end{equation}
We suppress the argument $\theta$ of the three polynomials. Each divergence adjusts a different term in the preliminary estimate. By \eqref{divm}, $\mathcal P\operatorname{div}\mathbf m^0$ contributes $-\mathcal P|G_H|^2$. By \eqref{codazzi}, the term involving $\mathbf P^0$ changes the coefficient of $W:\mathring S$ to $-2\gamma+(d/s)\mathcal F$ on $\{s>0\}$. Thus we can vary the center of the curvature square with $\theta$, since $d/s=(1-\theta)/(c\theta)$. Finally, by \eqref{divj}, $\mathcal J\operatorname{div}\mathbf j^0$ changes the coefficients of $X:\Theta$ and $\mathcal C$. We compute the terms involving derivatives of the weights in Subsection~\ref{master}.

Write $\boldsymbol{\Phi}$ for the one-form in parentheses in \eqref{objective}. Since $\mathcal F(0)=0$, the quotient $\mathcal F_\circ(\theta)=\mathcal F(\theta)/\theta$ is a polynomial. We therefore interpret $\mathcal F/s$ as $\mathcal F_\circ(\theta)/\mathcal L_c$ wherever $\mathcal L_c>0$. The condition $\mathcal J(0)=0$ ensures that the contribution of the last term in $\boldsymbol{\Phi}$ to the boundary integral tends to zero as $R\to\infty$.

Expanding the divergence in \eqref{objective} leaves only the pointwise values of $A,K,X,Z_*,W$. Indeed, \eqref{diffL} determines $\mathrm{d}\theta$, and we compute $\nabla T^S$ by differentiating $\mathring S=AA^t-sI/3$ with $\Dd A=Z_*+\tfrac32\Pi T-T/2$. We call any choice of these five tensors with the following symmetries \emph{algebraic data}. Here $A$ is a $3\times k$ matrix, $K_i$ and $X_{ij}$ are symmetric $k\times k$ matrices, $X_{ij}=X_{ji}$, $\tr_g X=0$, $QZ_*=0$, and $W$ is symmetric and trace-free on $\Lambda^+$.

\begin{lem}\label{integration}
If $\mathcal I>0$ for all algebraic data with $sd>0$, then $E^\sigma>16\ell k\omega$.
\end{lem}
\begin{proof}
Where exactly one of $A,K$ vanishes, we have $\mathcal L_c>0$. The expanded expression for $\mathcal I$ is continuous there by the interpretation of $\mathcal F/s$ above. Perturbing the vanishing tensor while keeping the other algebraic data fixed gives $\mathcal I\ge0$. We still have to justify integration across the common zero set $\Sigma_0=\{A=K=0\}$ and show that strict positivity holds on a nonempty open set.

\emph{Extension across $\Sigma_0$.}
To rule out a contribution to the divergence supported on $\Sigma_0$, we regularize the denominator. For $\eps>0$, put $\mathcal L_{c,\eps}=\mathcal L_c+\eps$, $\theta_\eps=s/\mathcal L_{c,\eps}$ and
\[
 \boldsymbol{\Phi}_\eps=\mathcal{P}(\theta_\eps)\mathbf{m}^0+\mathcal{F}_\circ(\theta_\eps)\mathbf{P}^0/\mathcal{L}_{c,\eps}+\mathcal{J}(\theta_\eps)\mathbf{j}^0.
\]
On any fixed compact subset of $M$ the first derivatives of $A,K,X$ are bounded. Since $|A|+|K|\le C_0\sqrt{\mathcal L_c}$, we have $|\mathrm{d}s|+|\mathrm{d}\mathcal L_c|\le C_0\sqrt{\mathcal L_c}$ and hence
\[
 |\mathrm{d}\theta_\eps|=\frac{|\mathrm{d}s-\theta_\eps\,\mathrm{d}\mathcal{L}_c|}{\mathcal{L}_{c,\eps}}
 \le C_0\frac{\sqrt{\mathcal{L}_c}}{\mathcal{L}_{c,\eps}}.
\]
Here $C_0$ may depend on the compact set and is independent of $0<\eps\le1$. Each of $\mathbf m^0,\mathbf j^0,\mathbf P^0$ contains three factors from $A,K$. In particular, $\mathbf P^0$ contains two factors of $A$ in $T^S$ and one of $K$ in the contraction with $X$. Thus the three one-forms are $O(\mathcal L_c^{3/2})$ and their derivatives are $O(\mathcal L_c)$. Since $\theta_\eps\in[0,1]$, the polynomials and their derivatives are uniformly bounded. The product rule gives
\[
 \left|\nabla\left(\frac{\mathcal{F}_\circ(\theta_\eps)\mathbf{P}^0}{\mathcal{L}_{c,\eps}}\right)\right|
 \le C_0\left(\frac{\mathcal{L}_c}{\mathcal{L}_{c,\eps}}+\frac{\mathcal{L}_c^2}{\mathcal{L}_{c,\eps}^2}\right)\le 2C_0.
\]
The first fraction comes from differentiating $\mathbf P^0$ and the second from differentiating either scalar factor. The other two terms of $\boldsymbol{\Phi}_\eps$ have derivatives $O(\mathcal L_c)$. Thus $\boldsymbol{\Phi}_\eps=O(\sqrt{\mathcal L_c})$ and $\nabla\boldsymbol{\Phi}_\eps$ is uniformly bounded on compact sets. For each fixed $\eps>0$ both vanish on $\Sigma_0$.

Extend $\boldsymbol{\Phi}$ and its classical divergence $\mathcal G_{\boldsymbol{\Phi}}$ by zero on $\Sigma_0$. These extensions are the pointwise limits of $\boldsymbol{\Phi}_\eps$ and $\operatorname{div}\boldsymbol{\Phi}_\eps$, respectively. For any $\varphi\in C_c^\infty(M)$, dominated convergence gives
\[
 \int_M\varphi \mathcal{G}_{\boldsymbol{\Phi}}\,\mathrm{d}V_g
 =\lim_{\eps\downarrow0}\int_M\varphi\,\operatorname{div}\boldsymbol{\Phi}_\eps\,\mathrm{d}V_g
 =-\int_M\langle \mathrm{d}\varphi,\boldsymbol{\Phi}\rangle\,\mathrm{d}V_g.
\]
Hence $\mathcal G_{\boldsymbol{\Phi}}$ is the distributional divergence on $M$, with no restriction on the size or regularity of $\Sigma_0$. With this extension, $\mathcal I=|W|^2+\ell|X|^2+\gamma|Z_*|^2\ge0$ on $\Sigma_0$.

\emph{The boundary term and strictness.}
By the decay estimates in the proof of Lemma~\ref{lem:integrals}, $\mathcal L_c\sim16ckr^{-2}$, $\theta=O_*(r^{-2})$ and
\[
 \mathbf m^0=O_*(r^{-5}),\qquad
 \mathbf P^0=O_*(r^{-8}),\qquad
 \mathbf j^0=O_*(r^{-3}).
\]
Since $\mathcal F_\circ(\theta)/\mathcal L_c=O_*(r^2)$ and $\mathcal J(\theta)=O_*(r^{-2})$, it follows that $\boldsymbol{\Phi}=O_*(r^{-5})$ and $\mathcal G_{\boldsymbol{\Phi}}$ is integrable. For fixed large $R$, apply the divergence theorem to $\boldsymbol{\Phi}_\eps$ on the compact truncation $\Omega_R$. The convergence as $\eps\downarrow0$ is smooth near $\partial\Omega_R$, where $\mathcal L_c>0$. Thus
\[
 \int_{\Omega_R}\mathcal G_{\boldsymbol{\Phi}}\,\mathrm{d}V_g
 =\int_{\partial\Omega_R}\boldsymbol{\Phi}(\boldsymbol{\nu})\,\mathrm{d}S_g=O(R^{-2}),
\]
where $\boldsymbol{\nu}$ is the outward unit normal. Letting $R\to\infty$ gives $\int_M\mathcal G_{\boldsymbol{\Phi}}\,\mathrm{d}V_g=0$.

It remains to see that $\{sd>0\}$ is nonempty. Since the columns of $V$ are linearly independent and $H>0$, we have $s>0$ on a nonempty open set. If $K$ vanished throughout this set, so would $\mathrm{d}\log\det H=\tr K$. This contradicts $\Delta\log\det H=\tr(\tr_g U)=-s-d/2$ by \eqref{geom}. Hence $\mathcal I$ is positive on a nonempty open set and nonnegative elsewhere. By \eqref{eq:integrals},
\[
 0<\int_M\mathcal I\,\mathrm{d}V_g=E^\sigma-16\ell k\omega.\qedhere
\]
\end{proof}

\subsection{Normalization and the three Hermitian projections}
\emph{Normalization at a point.}
By Lemma~\ref{integration} we may fix algebraic data with $sd>0$. We first remove the dependence on the size of $A$. For $b>0$, consider the rescaling
\[
 (A,K,X,Z_*,W)\longmapsto(b A,b K,b^2 X,b^2 Z_*,b^2 W).
\]
Under this rescaling $s,d$ are multiplied by $b^2$ and $\theta$ is unchanged. By \eqref{diffL}, $\mathrm{d}s,\nabla d$ are multiplied by $b^3$, so $\mathrm{d}\theta$ is multiplied by $b$. The one-forms $\mathbf m^0,\mathbf j^0,\mathbf P^0$ scale by $b^3,b^3,b^5$, respectively. The factor $1/s$ in \eqref{objective} accounts for the two extra powers of $b$ in $\mathbf P^0$. Using the divergence identities of Section~\ref{sec:identities}, we see that every term of $\mathcal I$ scales by $b^4$.

Taking $b=s^{-1/2}$ therefore divides $\mathcal I$ by $s^2$. Keeping the same notation for the rescaled data, we have
\[
 s=1,\qquad d=h:=\frac{1-\theta}{c\theta}>0,\qquad 0<\theta<1.
\]
This normalization applies only to the values at the chosen point. All differentiations in \eqref{objective} are performed before imposing $s=1$ or choosing frames that diagonalize the data.

In the rest of this section, $\mu,\nu,\rho,\zeta$ denote tangent indices, $i,j$ index the three rows of $A$, and $\alpha,\beta$ index the columns. Repeated tangent indices are summed. We write sums over rows and columns explicitly. We identify one-forms with tangent vectors using $g$. Unless otherwise indicated, column sums include every column.

By a singular value decomposition we may choose orthonormal frames on $\Lambda^+$ and on the column bundle so that $A_{i\alpha}=a_i\delta_{i\alpha}$ with $a_i\ge0$. We may arrange that the row frame is oriented by changing the sign of a zero row or by changing the signs of a row and the corresponding column together. This ensures that the associated $J_i$ still satisfy the quaternion relations.

If $k<3$, we set $a_i=0$ for $k<i\le3$, append zero columns to $A,Z_*$ and extend $K,X$ by zero in both column indices. This leaves all contractions unchanged and allows us to use the first three column indices in every case. In the chosen frame $S=AA^t$ is diagonal. Put
\[
 \begin{gathered}
 w_i=a_i^2,\qquad \sum_i w_i=1,\qquad \mathring S_i=w_i-\tfrac13,\qquad
 q=\sum_i w_i^2\in[1/3,1],\\
 \bar K=K/\sqrt h,\qquad \bar D=D/h,\qquad \bar\Theta=\Theta/h.
 \end{gathered}
\]
Thus the $w_i$ and $\mathring S_i$ are the eigenvalues of $S$ and $\mathring S$, respectively. In particular, $|G_H|^2=q$ and $|\mathring S|^2=q-1/3$. We have $|\bar K|=1$ and $\tr\bar D=1$. Contracting $\bar K$ with $G_H$ and $\bar D$ gives the two vectors
\[
 \mathbf m:=\frac{\mathbf m^0}{\sqrt h}
 =\big(\tr(G_H\bar K_\mu)\big)_\mu,\qquad
 \mathbf J:=\frac{\mathbf j^0}{h^{3/2}}
 =\big(\tr(\bar D\bar K_\mu)\big)_\mu.
\]
We use bold type to distinguish $\mathbf J$ from the complex structures $J_1,J_2,J_3$ corresponding to the chosen row frame.

\emph{The commutator terms.}
The commutator term in \eqref{codazzi} involves only the self-dual part of $\bar C_{\mu\nu}:=[\bar K_\mu,\bar K_\nu]$, whereas $\mathcal C$ involves both the self-dual and anti-self-dual parts. To compare them, put
\[
 \Omega_i=\tfrac12(J_i)_{\mu\nu}[\bar K_\mu,\bar K_\nu],\qquad
 \mathcal{C}_i=|\Omega_i|^2,\qquad \mathcal{C}_*=\sum_i \mathcal{C}_i .
\]
By cyclicity of the trace,
\[
 \tr(\bar C_{\mu\nu}\bar C_{\rho\zeta})
 =\tr\big(\bar K_\mu[\bar K_\nu,[\bar K_\rho,\bar K_\zeta]]\big).
\]
The cyclic sum over $\nu,\rho,\zeta$ vanishes by the Jacobi identity. Hence the complete alternation vanishes, which gives $\langle\bar C,*\bar C\rangle=0$ with the Hodge star acting on the tangent indices. Thus the self-dual and anti-self-dual parts of $\bar C$ have equal norms. Using the orthonormal basis $J_i/2$ for full contraction, we obtain
\[
 \mathcal{C}_*=\sum_i|\Omega_i|^2=|(\bar C)^+|^2=\tfrac12|\bar C|^2=\mathcal{C}/(2h^2).
\]

\emph{Hermitian projections.}
The terms quadratic in $X$ include both $|X|^2$ and the contraction of two copies of $X$ with $T^S$ in \eqref{codazzi}. We shall diagonalize these two quadratic forms simultaneously. The same decomposition will apply to the mixed terms involving $X$ and $\mathring{\bar\Theta}:=\bar\Theta-g\bar D/4$.

Let $B$ be symmetric and trace-free in the tangent indices, with values in the symmetric column matrices. For $i=1,2,3$ let $B_i$ be its $J_i$-Hermitian part, i.e.,
\[
 B_i=\tfrac12(B-J_i B J_i),
\]
where $J_i$ acts on the tangent indices. We claim that $B=\sum_i B_i$ is an orthogonal decomposition. Indeed, the maps $B\mapsto-J_i B J_i$ are commuting orthogonal involutions, and the product of any two distinct ones is the third. Thus on each common eigenspace either all three eigenvalues are positive or exactly one is positive. In the first case every column entry of $B$ is a real symmetric endomorphism commuting with all three $J_i$. Its eigenspaces are quaternionic, so in real dimension four it is scalar. The trace-free condition forces this scalar to vanish. Hence the three projections have mutually orthogonal images and sum to the identity.

The divergences in \eqref{objective} also involve contractions of $X$ with $K$. We associate a tangent vector to each $B_i$ and record the difference of the squared norms by setting
\[
 \mathbf z_i(B)_\mu:=2\tr\big((B_i)_{\mu\nu}\bar K_\nu\big),\qquad
 \mathcal U_i(B):=|B_i|^2-|\mathbf z_i(B)|^2 .
\]
Write $\mathcal U_i(B,B')=B_i:B'_i-\mathbf z_i(B)\cdot\mathbf z_i(B')$ for the polarization. We show that each $\mathcal U_i$ is nonnegative.

Let $\{F_p\}$ be an orthonormal basis of the symmetric column matrices. Write $B_i=\sum_p B_{i,p}F_p$ and $\bar K=\sum_p\mathbf k_p F_p$. Each $B_{i,p}$ is Hermitian and trace-free in complex dimension two. Its two eigenvalues are opposite and each occurs twice over the reals. Hence $B_{i,p}^2=|B_{i,p}|^2I/4$ for the real Hilbert--Schmidt norm. This explains the factor $2$ in the definition of $\mathbf z_i$. Indeed,
\[
 |\mathbf z_i(B)|=\left|2\sum_p B_{i,p}\mathbf k_p\right|
 \le\sum_p |B_{i,p}|\,|\mathbf k_p|
 \le |B_i|\,|\bar K|=|B_i|.
\]
Thus $\mathcal U_i(B)\ge0$. For a single column, before the zero extension, there is only one summand and both inequalities are equalities.

We shall use the two contraction identities
\begin{equation}\label{contract}
 \sum_i \mathbf{z}_i(B)_\mu=2\tr(B_{\mu\nu}\bar K_\nu),\qquad
 T^{S}_{\mu\nu\rho\zeta}\tr(B_{\nu\rho}B'_{\mu\zeta})
       =-2\sum_i \mathring{S}_i\, B_i:B'_i .
\end{equation}
The first follows from $B=\sum_i B_i$. In the second the left-hand side equals $\sum_i\mathring S_i(J_i B J_i):B'$. The result follows from $J_i B J_i=B-2B_i$, $\sum_i\mathring S_i=0$ and $B_i:B'=B_i:B'_i$.

When we apply \eqref{contract} to $X$ and $\mathring{\bar\Theta}$, replacing each component by its contraction introduces the projection defects $\mathcal U_i(X)$ and $\mathcal U_i(X,\mathring{\bar\Theta})$. Completing the square in these terms will leave a multiple of $\mathcal U_i(\mathring{\bar\Theta})$. The following lemma bounds this quantity in terms of $\mathbf J$ alone.

\begin{lem}\label{defect}
We have $|\mathbf{J}|\le1$, $\mathbf{z}_i(\mathring{\bar\Theta})=\mathbf{J}/2$ and $\mathcal{U}_i(\mathring{\bar\Theta})\le(1-|\mathbf{J}|^2)/8$.
\end{lem}
\begin{proof}
Since $\bar D$ is positive semidefinite and $\tr\bar D=1$, we have $|\mathbf J|\le|\bar D|\,|\bar K|\le1$. To compute $\mathbf z_i(\mathring{\bar\Theta})$, observe that $\tr(\bar\Theta_{\mu\nu}\bar K_\rho)$ is symmetric in all three indices. Consequently,
\[
 \tr(\bar\Theta_{\mu\nu}\bar K_\nu)=\mathbf J_\mu,\qquad
 \tr\big((J_i\bar\Theta J_i)_{\mu\nu}\bar K_\nu\big)=0.
\]
Since $J_i g J_i=-g$, removing the trace of $\bar\Theta$ changes these contractions to $3\mathbf J/4$ and $\mathbf J/4$, respectively. Their difference is $\mathbf z_i(\mathring{\bar\Theta})=\mathbf J/2$.

It remains to estimate the norm of the projected tensor. Expanding the Jordan products as in the proof of Lemma~\ref{cod}, we have
\[
 \bar\Theta:J_i\bar\Theta J_i
 =\tfrac18(J_i)_{\mu\nu}(J_i)_{\rho\zeta}\tr(\bar C_{\mu\nu}\bar C_{\rho\zeta})
 =\tfrac12\tr(\Omega_i^2)=-\mathcal{C}_i/2 .
\]
Indeed, in the expansion of the two Jordan products the terms symmetric in $\rho,\zeta$ vanish against $J_i$, and antisymmetrizing the remaining trace in both pairs gives the first equality. The trace part $g\bar D/4$ is fixed by each involution. Projecting and then removing this trace, and using $|\bar\Theta|^2=|\bar D|^2-\mathcal C_*/2$, gives
\[
 4|\mathring{\bar\Theta}_i|^2=2|\bar\Theta|^2-2\bar\Theta:J_i\bar\Theta J_i-|\bar D|^2
 =|\bar D|^2-\mathcal{C}_*+\mathcal{C}_i\le|\bar D|^2 .
\]
Since $\mathbf{z}_i(\mathring{\bar\Theta})=\mathbf J/2$, this gives
\[
 \mathcal{U}_i(\mathring{\bar\Theta})=|\mathring{\bar\Theta}_i|^2-\tfrac14|\mathbf J|^2
 \le\tfrac14\big(|\bar D|^2-|\mathbf J|^2\big).
\]
To conclude, it suffices to show that $2|\bar D|^2\le1+|\mathbf J|^2$. If the largest eigenvalue $\lambda$ of $\bar D$ is at most $1/2$, then $|\bar D|^2\le\lambda\tr\bar D\le1/2$. Suppose $\lambda>1/2$. For this estimate alone we choose the column frame to diagonalize $\bar D$, with $\bar D_{11}=\lambda$. Write $\bar{\mathbf K}_{\alpha\beta}$ for the vector with components $(\bar K_\mu)_{\alpha\beta}$ and put
\[
 u=1-\lambda,\qquad t_1=\sum_{\alpha>1}|\bar{\mathbf K}_{1\alpha}|^2.
\]
Since $\bar D_{\alpha\alpha}=\sum_\beta|\bar{\mathbf K}_{\alpha\beta}|^2$, symmetry of $\bar K$ gives
\[
 |\bar{\mathbf K}_{11}|^2=\lambda-t_1,\qquad
 \sum_{\alpha>1}|\bar{\mathbf K}_{\alpha\alpha}|^2\le u-t_1.
\]
In particular $t_1\le u$. Applying the triangle inequality to $\mathbf J=\sum_\alpha\bar D_{\alpha\alpha}\bar{\mathbf K}_{\alpha\alpha}$ gives
\[
 |\mathbf{J}|\ge\lambda\sqrt{\lambda-t_1}-u\sqrt{u-t_1}\ge\lambda-u ,
\]
where the middle expression is nonnegative and its square equals $(\lambda-u)^2+(u\sqrt{\lambda-t_1}-\lambda\sqrt{u-t_1})^2$. Since $\lambda+u=1$, we conclude that
\[
 2|\bar D|^2\le2(\lambda^2+u^2)=1+(\lambda-u)^2\le1+|\mathbf J|^2.\qedhere
\]
\end{proof}

\subsection{Row means and variances}\label{rows:variance}
\emph{The two contractions of $X$.}
Returning to the frame in which $A_{i\alpha}=a_i\delta_{i\alpha}$, write $\mathbf z_i=\mathbf z_i(X)$. The identity for $\nabla d$ in \eqref{diffL} involves $\mathbf n^0$, whereas the Codazzi identity involves $\mathbf P^0$. These two vectors are determined by the ordinary and weighted means of the three $\mathbf z_i$. In fact,
\[
 \frac{2\mathbf n^0}{\sqrt h}=\sum_i\mathbf z_i,\qquad
 \frac{\mathbf P^0}{\sqrt h}=-\sum_i\mathring S_i\mathbf z_i .
\]
The first identity is \eqref{contract}. For the second, substitute $J_i X J_i=X-2X_i$ into the definition of $\mathbf P^0$ and use $\sum_i\mathring S_i=0$.

To separate these two combinations from the remaining components, put
\[
 \mathbf Z_\Sigma=\sum_i\mathbf z_i,\qquad
 \mathbf O_i=\mathbf z_i-\tfrac13\mathbf Z_\Sigma,\qquad
 \mathbf P=\sum_iw_i\mathbf O_i=\sum_i\mathring S_i\mathbf z_i.
\]
Thus $\sum_i\mathbf O_i=0$ and $\mathbf P$ is the difference between the weighted and ordinary means. We shall use the weighted variance $r_*$ of the $\mathbf O_i$ and a second nonnegative quantity $\delta$, defined by
\[
 r_*=\sum_i w_i|\mathbf O_i-\mathbf P|^2,\qquad
 \delta=\sum_i|\mathbf O_i|^2-\tfrac32|\mathbf P|^2-2r_* .
\]
To see that $\delta\ge0$, fix one tangent coordinate and write $o_i$ for the corresponding component of $\mathbf O_i$. Since $r_*=\sum_i w_i|\mathbf O_i|^2-|\mathbf P|^2$, this coordinate contributes $\sum_i(1-2w_i)o_i^2+(\sum_iw_i o_i)^2/2$ to $\delta$. Eliminating $o_3=-o_1-o_2$ gives the matrix
\[
 \begin{pmatrix}2w_2&1-2w_3\\1-2w_3&2w_1\end{pmatrix}
 +\tfrac12\begin{pmatrix}w_1-w_3\\w_2-w_3\end{pmatrix}
           \begin{pmatrix}w_1-w_3&w_2-w_3\end{pmatrix}.
\]
Its diagonal entries are nonnegative and its determinant is $9w_1w_2w_3\ge0$. Hence it is positive semidefinite.

\emph{The closure equations.}
We shall minimize in $Z_*$ subject to $QZ_*=0$. We choose coordinates in which this constraint says that the three entries of each column sum to zero. For a column $\alpha$, let $L_\alpha=J_\alpha$ for $\alpha\le3$ and $L_\alpha=I$ otherwise. Given a three-row array $f$ of tangent vectors, write $\mathbf f_{i\alpha}=J_i L_\alpha\widetilde{\mathbf f}_{i\alpha}$. Since $J_i^2=-I$ and this change of coordinates is orthogonal,
\[
 (Qf)_\alpha=-L_\alpha\sum_i\widetilde{\mathbf f}_{i\alpha},\qquad
 \widetilde{(\Pi f)}_{i\alpha}
 =\widetilde{\mathbf f}_{i\alpha}-\tfrac13\sum_j\widetilde{\mathbf f}_{j\alpha}.
\]
In particular, $\Pi$ subtracts the mean of each column in these coordinates.

Apply this change of coordinates to the first three rows of $\bar K$, to $Z_*/\sqrt h$ and to $T/\sqrt h=A\bar K$. Thus
\[
 \begin{aligned}
 \bar{\mathbf K}_{i\alpha}&=J_iL_\alpha\widetilde{\mathbf K}_{i\alpha},&
 \mathbf Z_{*i\alpha}&=\sqrt h\,J_iL_\alpha\widetilde{\mathbf Z}_{*i\alpha},\\
 \widetilde{\mathbf T}_{i\alpha}&=a_i\widetilde{\mathbf K}_{i\alpha},&
 \mathbf y_\alpha&=\sum_i\widetilde{\mathbf T}_{i\alpha}.
 \end{aligned}
\]
We have $\sum_i\widetilde{\mathbf Z}_{*i\alpha}=0$. The factors $L_\alpha$ also simplify the symmetry of $\bar K$. For $1\le i,j\le3$, the quaternion relations give
\[
 \widetilde{\mathbf K}_{ii}=-\bar{\mathbf K}_{ii},\qquad
 \widetilde{\mathbf K}_{ij}=-\widetilde{\mathbf K}_{ji}\quad(i\ne j).
\]
Consequently $\sum_{j=1}^3a_j\widetilde{\mathbf K}_{ij}=2a_i\widetilde{\mathbf K}_{ii}-\mathbf y_i$. This identity concerns only the first three columns. The norms of $\widetilde T$ and $QT$ still involve all columns.

\emph{Two estimates for the mixed terms.}
We first compare the column sums of $\widetilde T$ with the deviations $\mathbf O_i$. Put
\[
 t=|\widetilde T|^2=\frac{G_H:D}{h},\qquad
 x=\frac{\xi}{h}=\sum_\alpha|\mathbf y_\alpha|^2-t,\qquad
 \mathbf Y_i=-a_i\mathbf y_i.
\]
By the skew-symmetry of the off-diagonal entries above,
\[
 \sum_i\mathbf Y_i=-\sum_iw_i\widetilde{\mathbf K}_{ii}=\mathbf m.
\]
Set $a_\alpha=0$ and $\mathbf O_\alpha=0$ for $\alpha>3$. Since $\sum_\alpha a_\alpha^2=1$, the orthogonal projection of $(-\mathbf y_\alpha)_\alpha$ onto the subspace of arrays $(a_\alpha\mathbf w)_\alpha$, with $\mathbf w$ a tangent vector, is $(a_\alpha\mathbf m)_\alpha$. The two arrays
\[
 (-\mathbf y_\alpha-a_\alpha\mathbf m)_\alpha,\qquad
 \big(a_\alpha(\mathbf O_\alpha-\mathbf P)\big)_\alpha
\]
therefore have squared norms $\tau:=t+x-|\mathbf m|^2$ and $r_*$, respectively. Their inner product is
\[
 \chi_*:=\sum_i\mathbf Y_i\cdot\mathbf O_i-\mathbf m\cdot\mathbf P.
\]
In particular, $\chi_*^2\le r_*\tau$.

We next estimate $x$, which has no fixed sign, by the commutators of the $\bar K_\mu$. For each cyclic permutation $(i,j,p)$ of $(1,2,3)$ we have $(J_jL_\alpha)^tJ_i(J_pL_\alpha)=-I$. Expanding $\Omega_i$ and using the symmetry of $\bar K$, we obtain
\[
 (\Omega_i)_{jp}
 =\sum_\alpha\bar{\mathbf K}_{j\alpha}\cdot J_i\bar{\mathbf K}_{p\alpha}
 =-\sum_\alpha\widetilde{\mathbf K}_{j\alpha}\cdot\widetilde{\mathbf K}_{p\alpha}.
\]
Expanding $\sum_\alpha|\mathbf y_\alpha|^2$ now gives $x=-2\sum_{\rm cyc}a_ja_p(\Omega_i)_{jp}$. Since $\Omega_i$ is skew-symmetric, $2(\Omega_i)_{jp}^2\le\mathcal C_i$. Applying Cauchy--Schwarz and using $2\sum_{\rm cyc}w_jw_p=1-q$ gives the last estimate in the following summary.
\begin{equation}\label{three:variance}
 \delta\ge0,\qquad \tau\ge0,\qquad \chi_*^2\le r_*\tau,\qquad
 x^2\le(1-q)\mathcal C_* .
\end{equation}

\subsection{Minimization and the four remaining vectors}\label{master}
For fixed $A,K,X$ we now minimize $\mathcal I$ over symmetric trace-free $W$ and arrays $\widetilde Z_*$ with zero column sums. We shall express the minimum in terms of the four vectors
\[
 \mathbf Z_\Sigma,\qquad \mathbf P,\qquad \mathbf m,\qquad \mathbf J
\]
and the quantities estimated in the preceding two subsections. The first two vectors come from the contractions of $X$ with $\bar K$, and the last two from the contractions of $\bar K$ with $G_H$ and $\bar D$.

Three linear combinations of these vectors enter the minimization. We write $\mathbf D_*$ for the part of $\mathrm{d}\theta/(\theta\sqrt h)$ independent of $\widetilde Z_*$, and $\mathbf R$ for the vector paired with it when we differentiate the weights. The vector $\mathbf H_*$ will appear when we complete the square in $\widetilde Z_*$. Explicitly, with primes denoting differentiation in $\theta$, put
\begin{align*}
 \mathbf D_*&=(1-\theta+c\theta/2)\mathbf m-c\theta\mathbf Z_\Sigma-(1-\theta)\mathbf J/2,\\
 \mathbf R&=\theta(\mathcal P'\mathbf m+h\mathcal J'\mathbf J-\mathcal F'\mathbf P),\\
 \mathbf H_*&=2\mathcal P\mathbf m+\tfrac32\mathcal F\mathbf P+2(1-\theta)\mathbf R.
\end{align*}
The scalar term arising from the coefficients of $|G_H|^2$ and $|\mathring S|^2$ after minimizing in $W$ is
\[
 \mathcal S(q)=(\gamma-\mathcal P-3\ell/4)q-(\gamma-h\mathcal F/2)^2(q-1/3).
\]
The quadratic form in the four vectors is
\begin{align}
 \mathcal{N}_0={}&\tfrac\ell3|\mathbf{Z}_\Sigma|^2+(3\ell/2-\mathcal{F})|\mathbf{P}|^2
             -\tfrac43 \mathcal{F} \mathbf{P}\cdot \mathbf{Z}_\Sigma\notag\\
 &+h\left(\tfrac{\mathcal{P}-3\mathcal{J}}2|\mathbf{m}|^2+(\mathcal{J}\mathbf{Z}_\Sigma-\mathcal{F}\mathbf{P})\cdot \mathbf{J}
      +\tfrac32\mathcal{F} \mathbf{P}\cdot \mathbf{m} +\mathbf{D}_*\cdot \mathbf{R}-\tfrac{|\mathbf{H}_*|^2}{6\gamma}\right).
 \label{matrix0}
\end{align}
For fixed $\theta$, expanding the dot products in an orthonormal frame writes \eqref{matrix0} as a sum of four copies of the same quadratic form. Each copy involves just the four components of $\mathbf Z_\Sigma,\mathbf P,\mathbf m,\mathbf J$ in one tangent direction.

\begin{lem}\label{common}
Put $\lambda_i=\ell-2\mathcal{F}\mathring{S}_i$, $\rho_i=\mathcal{J}-\mathcal{F}\mathring{S}_i$ and
\[
 \begin{aligned}
 \kappa&=\ell+2\mathcal{F}/3-h\mathcal{F}^2/(4\gamma),&
 \kappa_1&=2\ell-2\mathcal{F}/3-h\mathcal{F}^2/(6\gamma),\\
 \lambda_*&=\mathcal{F}(1/2+\mathcal{P}/(3\gamma)),&
 a&=(\mathcal{P}-3\mathcal{J})/2-2\mathcal{P}^2/(3\gamma),\\
 \mathcal{X}_*&=3\gamma/4-3\mathcal{P}/2+3\mathcal{J}/2+\mathcal{P}^2/\gamma,&
 \mathcal{Y}&=5\ell/8-\mathcal{J}/2-\mathcal{F}/8 .
 \end{aligned}
\]
For the normalized data with $A,K,X$ fixed, the minimum of \eqref{objective} is
\begin{equation}\label{master:rest}
\begin{aligned}
 \min_{W,\widetilde Z_*}\mathcal I
  &= \mathcal S(q)+\mathcal{N}_0\\
  &\quad+\kappa\delta+\kappa_1 r_*+h(a\tau+\lambda_*\chi_*)\\
  &\quad+h \mathcal{X}_* x+h^2\sum_i(\mathcal{Y}+3\mathcal{F}w_i/8)\mathcal{C}_i\\
  &\quad+\sum_i\big(\lambda_i\mathcal{U}_i(X)
             +2h\rho_i\mathcal{U}_i(X,\mathring{\bar\Theta})\big).
\end{aligned}
\end{equation}
\end{lem}
\begin{proof}
We compute the derivatives in \eqref{objective} first. We then complete the squares in $W$ and $\widetilde Z_*$ and separate the projection defects in the terms involving $X$.

\emph{Derivatives of the weights.}
Before normalization we have
\[
 \frac{\mathrm{d}\theta}{\theta}=\frac{\mathrm{d}s}{s}-\frac{\mathrm{d}s+c\,\nabla d}{\mathcal L_c}.
\]
For an array $\widetilde Z_*$ with zero column sums, put $\mathbf v=\mathbf v(\widetilde Z_*):=-\sum_i a_i\widetilde{\mathbf Z}_{*ii}$. At the normalized point $A:Z_*=\sqrt h\,\mathbf v$ since $J_i L_i=-I$. Using $2\mathbf n^0=\sqrt h\,\mathbf Z_\Sigma$ in \eqref{diffL} gives
\[
 \frac{\mathrm{d}s}{\sqrt h}=\mathbf m+2\mathbf v,\qquad
 \frac{\nabla d}{\sqrt h}=\mathbf Z_\Sigma+\tfrac12(h\mathbf J-\mathbf m).
\]
Since $c\theta h=1-\theta$, we obtain $\mathrm{d}\theta/(\theta\sqrt h)=\mathbf D_*+2(1-\theta)\mathbf v$.

\emph{Derivative of $T^S$.}
The remaining derivative in \eqref{codazzi} involves the full matrix $\mathring S$, including its off-diagonal entries. We use the linear combinations
\[
 \mathbf U_i(\widetilde Z_*)
 :=-\sum_\alpha a_\alpha\widetilde{\mathbf Z}_{*i\alpha}
 +2a_i\widetilde{\mathbf Z}_{*ii}+\tfrac23\mathbf v,
\]
where the last term makes $\sum_i\mathbf U_i(\widetilde Z_*)=0$. We claim that
\begin{equation}\label{derivative}
 \mathbf{P}^0=-\sqrt h\,\mathbf{P},\qquad
 (\nabla_\mu T^{S}_{\mu\nu\rho\zeta})\tr(X_{\nu\rho}K_\zeta)
 =h\sum_i \mathbf{O}_i\cdot(\mathbf{U}_i(\widetilde Z_*)+\mathbf{Y}_i/2).
\end{equation}
To verify both identities, we first contract $J_i X J_j$ with $\bar K$. Since $J_i X J_j=-J_iJ_j(X-2X_j)$, this gives
\[
 \big(\tr((J_i X J_j)_{\mu\zeta}\bar K_\zeta)\big)_\mu
 =J_iJ_j\big(\mathbf z_j-\mathbf Z_\Sigma/2\big).
\]
Taking $i=j$ and summing with coefficients $\mathring S_i$ recovers the first identity of \eqref{derivative} from Subsection~\ref{rows:variance}.

For the second identity, extend the chosen frames to be parallel to first order at the point. Since $\Dd A=Z_*+\tfrac32\Pi T-T/2$ and $\Pi$ subtracts column means in the rotated coordinates,
\[
 (\Dd A)_{i\alpha}=\sqrt h\,J_iL_\alpha\mathbf D^A_{i\alpha},\qquad
 \mathbf D^A_{i\alpha}=\widetilde{\mathbf Z}_{*i\alpha}
       +\widetilde{\mathbf T}_{i\alpha}-\mathbf y_\alpha/2.
\]
In differentiating $(AA^t)_{ij}$ the two terms contain $J_iJ_j$ and $J_jJ_i=(2\delta_{ij}-1)J_iJ_j$, respectively. Thus, writing
\[
 \mathbf d^S_{ij}=a_j\mathbf D^A_{ij}+(2\delta_{ij}-1)a_i\mathbf D^A_{ji},
 \qquad \mathbf d_0=\sum_i\mathbf d^S_{ii},
\]
we obtain $\nabla(AA^t)_{ij}=\sqrt h\,J_iJ_j\mathbf d^S_{ij}$ and $\mathrm{d}s=-\sqrt h\,\mathbf d_0$. It follows that
\[
 \nabla\mathring S_{ij}=\sqrt h\,J_iJ_j
       \big(\mathbf d^S_{ij}-\delta_{ij}\mathbf d_0/3\big).
\]
In the contraction in \eqref{derivative}, the two factors $J_iJ_j$ cancel by orthogonality. Moreover, $\mathbf d^S_{ij}=-\mathbf d^S_{ji}$ for $i\ne j$, so $\sum_{i,j}\mathbf d^S_{ij}=\mathbf d_0$. After dividing by $h$, the contraction reduces to
\[
 \sum_{i,j}(\mathbf d^S_{ij}-\delta_{ij}\mathbf d_0/3)\cdot
       (\mathbf z_j-\mathbf Z_\Sigma/2)
 =\sum_j\mathbf O_j\cdot\sum_i\mathbf d^S_{ij}.
\]
To compute the column sum on the right, write
\[
 \sum_i\mathbf d^S_{ij}
 =a_j\sum_i\mathbf D^A_{ij}-\sum_i a_i\mathbf D^A_{ji}+2a_j\mathbf D^A_{jj}.
\]
The first term is $-a_j\mathbf y_j/2=\mathbf Y_j/2$ by the closure equations. In the last two terms the contribution from $\widetilde Z_*$ is $\mathbf U_j(\widetilde Z_*)-2\mathbf v/3$. The contribution from $\widetilde T$ is $a_j\mathbf y_j$ by the skew-symmetry of the off-diagonal entries of $\widetilde K$ in the first three columns. The terms from $-\mathbf y_\alpha/2$ give $-\mathbf m/2-a_j\mathbf y_j$. Hence
\[
 \sum_i\mathbf d^S_{ij}
 =\mathbf U_j(\widetilde Z_*)+\mathbf Y_j/2-\mathbf m/2-2\mathbf v/3.
\]
Since $\sum_j\mathbf O_j=0$, the last two terms drop out. This proves \eqref{derivative}.

\emph{Minimization in $W$.}
In the product rule for the divergence in \eqref{objective}, differentiating the three polynomials contributes
\[
 \mathrm{d}\theta\cdot
 \big(\mathcal P'\mathbf m^0+\mathcal F'\mathbf P^0/s+\mathcal J'\mathbf j^0\big)
 =h\big(\mathbf D_*+2(1-\theta)\mathbf v\big)\cdot\mathbf R.
\]
Differentiating $1/s$ contributes $-\mathcal F\,\mathbf P^0\cdot\mathrm{d}s/s^2=h\mathcal F\,\mathbf P\cdot(\mathbf m+2\mathbf v)$. The remaining terms are given by \eqref{divm}, \eqref{divj} and \eqref{codazzi}. In particular the $W$ terms are
\[
 |W|^2-(2\gamma-h\mathcal F)W:\mathring S
 =|W-(\gamma-h\mathcal F/2)\mathring S|^2
 -(\gamma-h\mathcal F/2)^2(q-1/3).
\]
Since $\mathring S$ is symmetric and trace-free, we may set the square equal to zero. Substituting \eqref{derivative}, we obtain
\begin{align*}
 \min_W\mathcal I
 ={}&\mathcal S(q)+h^2\sum_i(\mathcal Y+3\mathcal F w_i/8)\mathcal C_i\\
 &+\sum_i\big(\lambda_i|X_i|^2+2h\rho_i X_i:\mathring{\bar\Theta}_i\big)\\
 &+h\Big[\gamma|\widetilde Z_*|^2+2\mathcal P\widetilde Z_*:\widetilde T
      +\tfrac{\mathcal P-3\mathcal J}2t+(\tfrac34\gamma-\mathcal P)x\\
 &\qquad+\mathcal F\sum_i\mathbf O_i\cdot(\mathbf U_i(\widetilde Z_*)+\mathbf Y_i/2)
      +\mathcal F\mathbf P\cdot(\mathbf m+2\mathbf v)\\
 &\qquad+\big(\mathbf D_*+2(1-\theta)\mathbf v\big)\cdot\mathbf R\Big].
\end{align*}
Here the commutator contraction in \eqref{codazzi} is $4h^2\sum_i\mathring S_i\mathcal C_i$. Multiplying by $3\mathcal F/32$ and adding $(5\ell/16-\mathcal J/4)\mathcal C$ gives the sum in the first line. For the second line, \eqref{contract} contributes $-2\mathcal F\mathring S_i$ to the coefficient of $|X_i|^2$ and $-2h\mathcal F\mathring S_i$ to that of $X_i:\mathring{\bar\Theta}_i$. The remaining contributions to these coefficients are $\ell$ and $2h\mathcal J$, respectively.

\emph{Minimization under the column constraints.}
Inside the brackets the terms involving $\widetilde Z_*$ are $\gamma|\widetilde Z_*|^2$ and a linear functional. We represent the latter by an array with zero column sums. Recall that $\Pi$ is the orthogonal projection onto this subspace. In the rotated coordinates the adjoints of $\mathbf v$ and $\mathbf U$ are given by
\[
 \begin{aligned}
 \mathbf v^*(\mathbf w)_{i\alpha}
 &=a_\alpha(1/3-\delta_{i\alpha})\mathbf w,\\
 \mathbf U^*(\mathbf O)_{i\alpha}
 &=a_\alpha\big(-\mathbf O_i+2(\delta_{i\alpha}-1/3)\mathbf O_\alpha\big).
 \end{aligned}
\]
Indeed, before projection the coefficient of $\widetilde{\mathbf Z}_{*i\alpha}$ in $\mathbf v\cdot\mathbf w$ is $-a_\alpha\delta_{i\alpha}\mathbf w$. Since $\sum_i\mathbf O_i=0$, the corresponding coefficient in $\sum_i\mathbf O_i\cdot\mathbf U_i(\widetilde Z_*)$ is $a_\alpha(-\mathbf O_i+2\delta_{i\alpha}\mathbf O_\alpha)$. Subtracting the column means gives the two formulas above. Thus the linear term in brackets is $L_*:\widetilde Z_*$, where
\[
 L_*=2\mathcal P\Pi\widetilde T+\mathcal F\mathbf U^*\mathbf O
      +\mathbf v^*(2\mathcal F\mathbf P+2(1-\theta)\mathbf R).
\]
Since $L_*$ has zero column sums, the minimum is attained at $\widetilde Z_*=-L_*/(2\gamma)$ and completing the square subtracts $h|L_*|^2/(4\gamma)$. If $k<3$, all three terms vanish on the added columns, so this minimizer respects the zero extension. If $k>3$, for $\alpha>3$ we have $\mathbf L_{*i\alpha}=2\mathcal P(\widetilde{\mathbf T}_{i\alpha}-\mathbf y_\alpha/3)$, which can be nonzero even though $A_{i\alpha}=0$.

In $L_*$, all terms involving derivatives of the weights lie in the image of $\mathbf v^*$. To compute $|L_*|^2$, we first project onto this image. From the diagonal entries we obtain
\[
 \mathbf{v}\mathbf{v}^*=\tfrac23 I,\qquad
 \mathbf{v}(\Pi\widetilde T)=\mathbf m+\tfrac13\sum_i a_i \mathbf{y}_i=\tfrac23\mathbf m,\qquad
 \mathbf{v}(\mathbf{U}^*\mathbf{O})=-\tfrac13\mathbf P.
\]
The orthogonal projection $\mathbf v^*(\mathbf v\mathbf v^*)^{-1}\mathbf v$ therefore sends $\Pi\widetilde T$ to $\mathbf v^*\mathbf m$ and $\mathbf U^*\mathbf O$ to $-\mathbf v^*\mathbf P/2$. In particular the coefficient of $\mathbf P$ in the projected term, before expanding $\mathbf R$, is $2\mathcal F-\mathcal F/2=3\mathcal F/2$. This gives precisely the combination $\mathbf H_*$ defined above, and
\[
 L_*=\mathbf{v}^*\mathbf{H}_*+2\mathcal{P}(\Pi \widetilde T-\mathbf{v}^*\mathbf{m})+\mathcal{F}(\mathbf{U}^*\mathbf{O}+\mathbf{v}^*\mathbf{P}/2).
\]
Both parenthesized arrays are orthogonal to the image of $\mathbf v^*$. To compute their norms and inner product, we first sum over all columns to get
\begin{align*}
 |\Pi\widetilde T|^2&=t-\tfrac13\sum_\alpha|\mathbf y_\alpha|^2=(2t-x)/3,\\
 |\mathbf{U}^*\mathbf{O}|^2&=\sum_i|\mathbf{O}_i|^2-\tfrac43\sum_i w_i|\mathbf{O}_i|^2
 =\sum_i|\mathbf{O}_i|^2-\tfrac43(r_*+|\mathbf P|^2),\\
 \widetilde T:\mathbf{U}^*\mathbf{O}&=\sum_i a_i \mathbf{y}_i\cdot \mathbf{O}_i-\tfrac23\sum_i a_i \mathbf{y}_i\cdot \mathbf{O}_i
 =-\tfrac13\sum_i \mathbf{Y}_i\cdot \mathbf{O}_i .
\end{align*}
The last line uses $\sum_j a_j\widetilde{\mathbf K}_{ij}=2a_i\widetilde{\mathbf K}_{ii}-\mathbf y_i$ from Subsection~\ref{rows:variance}. Subtracting the orthogonal projections and using $|\mathbf v^*\mathbf w|^2=2|\mathbf w|^2/3$, the two squared norms become
\[
 \frac{2t-x}{3}-\frac23|\mathbf m|^2=\frac{2\tau-3x}{3},\qquad
 \sum_i|\mathbf O_i|^2-\tfrac43(r_*+|\mathbf P|^2)-\tfrac16|\mathbf P|^2
 =\delta+\tfrac23r_*.
\]
Their inner product is $-\tfrac13(\sum_i\mathbf Y_i\cdot\mathbf O_i-\mathbf m\cdot\mathbf P)=-\chi_*/3$. Thus the quantity subtracted in minimizing over $\widetilde Z_*$ is
\[
 \frac{h|L_*|^2}{4\gamma}=\frac h{4\gamma}\left(
 \tfrac23|\mathbf{H}_*|^2+\tfrac{4\mathcal{P}^2}3(2\tau-3x)
       +\mathcal{F}^2(\delta+2r_*/3)-\tfrac{4\mathcal{P}\mathcal{F}}3\chi_*\right).
\]

\emph{Separation of the projection defects.}
By the definition of $\mathcal U_i$ and Lemma~\ref{defect},
\[
 |X_i|^2=|\mathbf z_i|^2+\mathcal U_i(X),\qquad
 X_i:\mathring{\bar\Theta}_i=\tfrac12\mathbf z_i\cdot\mathbf J
       +\mathcal U_i(X,\mathring{\bar\Theta}).
\]
The two defects give the last line of \eqref{master:rest}. Substituting $\mathbf z_i=\mathbf Z_\Sigma/3+\mathbf O_i$ into the remaining terms gives
\[
\begin{aligned}
 &\sum_i(\lambda_i |\mathbf{z}_i|^2+h\rho_i \mathbf{z}_i\cdot \mathbf{J})\\
 &\quad=\tfrac\ell3|\mathbf{Z}_\Sigma|^2-\tfrac43 \mathcal{F}\mathbf{P}\cdot \mathbf{Z}_\Sigma
   +(\ell+2\mathcal{F}/3)\sum_i|\mathbf{O}_i|^2-2\mathcal{F}(r_*+|\mathbf{P}|^2)\\
 &\qquad +h(\mathcal{J}\mathbf{Z}_\Sigma-\mathcal{F}\mathbf{P})\cdot \mathbf{J} .
\end{aligned}
\]
We now use
\[
 \sum_i|\mathbf O_i|^2=\delta+\tfrac32|\mathbf P|^2+2r_*,
 \quad t=|\mathbf m|^2+\tau-x,
 \quad \sum_i\mathbf Y_i\cdot\mathbf O_i=\chi_*+\mathbf m\cdot\mathbf P.
\]
Before subtracting $h|L_*|^2/(4\gamma)$ the coefficients of $\delta,r_*$ are $\ell+2\mathcal F/3$ and $2\ell-2\mathcal F/3$, respectively. Subtraction gives $\kappa,\kappa_1$ and changes the coefficient of $h\chi_*$ from $\mathcal F/2$ to $\mathcal F/2+\mathcal P\mathcal F/(3\gamma)=\lambda_*$. The coefficients of $h\tau$ and $hx$ are now
\[
 \frac{\mathcal P-3\mathcal J}{2}-\frac{2\mathcal P^2}{3\gamma}=a,
 \qquad
 \left(\frac{3\gamma}{4}-\mathcal P\right)-\frac{\mathcal P-3\mathcal J}{2}
      +\frac{\mathcal P^2}{\gamma}=\mathcal X_*.
\]
The remaining terms in the four vectors give exactly $\mathcal N_0$ in \eqref{matrix0}. This proves \eqref{master:rest}.
\end{proof}

Thus far the weights in \eqref{objective} are arbitrary subject to the stated conditions. The last three lines of \eqref{master:rest} contain the variances, the commutators and the projection defects, respectively. In Section~\ref{sec:estimates} we choose the weights and use \eqref{three:variance} and Lemma~\ref{defect} to control these terms. The distinction between one and several columns enters here, since for one column all commutators and projection defects vanish.
\section{Weyl energy estimates}\label{sec:estimates}
Recall from Lemma~\ref{integration} that if $\mathcal I>0$ for all algebraic data with $sd>0$, then
\[
 E^\sigma>16\ell k\omega.
\]
Thus $\ell=9/16$ gives the coefficient in Theorem~\ref{main}. For a single harmonic two-form, we shall see that two of the three divergences in \eqref{objective} suffice to take $\ell=2/3$. This gives the stronger estimate needed in Section~\ref{sec:end}.

Throughout this section we use the normalization of Section~\ref{decomp}, so that
\[
 s=1,\qquad d=h=\frac{1-\theta}{c\theta},\qquad 0<\theta<1.
\]
The eigenvalues $w_1,w_2,w_3$ of $S$ are nonnegative and sum to one. We write $q=\sum_i w_i^2\in[1/3,1]$ as before.

\subsection{A single harmonic two-form}\label{one:logarithmic}
\begin{prop}\label{one:gap}
If $\dim\Hh^\sigma\ge1$, then $E^\sigma>(32/3)\omega$.
\end{prop}
\begin{proof}
Take $k=1$ and choose the row frame so that $w_1=1$ and $w_2=w_3=0$. Before adjoining zero columns, $G_H$ and $\bar D$ are both scalars equal to one. Thus the contractions of $\bar K$ with these two matrices coincide, i.e.,
\[
 \mathbf{m}=\mathbf{J}=\bar{\mathbf{K}}_{11},\qquad |\mathbf{J}|=1.
\]
Moreover, $\mathbf{P}=\mathbf{O}_1$, $\mathbf{Y}_1=\mathbf{m}$ and $\mathbf{Y}_2=\mathbf{Y}_3=0$. Since the commutators vanish and $\mathbf{O}_2+\mathbf{O}_3=-\mathbf{O}_1$, we obtain
\[
 t=q=1,\qquad x=\mathcal{C}_*=r_*=\tau=\chi_*=0,\qquad
 \delta=\tfrac12|\mathbf{O}_2-\mathbf{O}_3|^2.
\]
The projection defects vanish in a one-dimensional column space. Hence \eqref{master:rest} reduces to
\[
 \min_{W,\widetilde Z_*}\mathcal I=\mathcal S(1)+\mathcal{N}_0+\kappa\delta.
\]

\emph{Choice of the weights.}
Recall from Section~\ref{sec:identities} that in this case $K=\mathrm{d}\log H$ and $s+d/2=-\Delta\log H$. We take $c=1/2$, so that before normalization $\theta=s/(s+d/2)$. Since the variance $\tau$ and the projection defects vanish, we set $\mathcal{J}=0$ and take the two remaining weights to be linear in $\theta$. More precisely, we put
\[
 \mathcal{P}=-\alpha\theta,\qquad \mathcal{F}=\gamma\theta/2.
\]
Then $h\mathcal{P}$ and $h\mathcal{F}$ remain bounded as $\theta\downarrow0$, and the center of the curvature square becomes
\[
 (\gamma-h\mathcal{F}/2)\mathring{S}=\tfrac{\gamma}{2}(1+\theta)\mathring{S}.
\]

To determine $\alpha$ and $\gamma$, we first test the desired inequality on the data $Z_*=X=0$. Here $\mathbf{Z}_\Sigma=\mathbf{P}=0$, $\mathbf{D}_*=(2-\theta)\mathbf{J}/4$ and $\mathbf{R}=-\alpha\theta\mathbf{J}$. Since $Z_*$ is fixed at zero, we minimize only in $W$. Using the expression in the proof of Lemma~\ref{common} before minimization in $\widetilde Z_*$ gives
\begin{align*}
 \mathcal I_0(\theta):=\min_W\mathcal I
 &=\mathcal S(1)+h(\mathcal{P}/2+\mathbf{D}_*\cdot\mathbf{R})\\
 &=\gamma-3\ell/4+\alpha\theta-\gamma^2(1+\theta)^2/6
   -\alpha(1-\theta)(4-\theta)/2.
\end{align*}
Positivity on $(0,1)$ requires both endpoint values to be nonnegative. We have
\[
 \mathcal I_0(0)=\gamma-3\ell/4-\gamma^2/6-2\alpha,\qquad
 \mathcal I_0(1)=\gamma-3\ell/4-2\gamma^2/3+\alpha.
\]
For fixed $\gamma$, increasing $\alpha$ decreases the first value and increases the second. Their minimum is therefore largest when they agree, i.e., when $\alpha=\gamma^2/6$. The common value is
\[
 \gamma-\gamma^2/2-3\ell/4
 =\tfrac12-\tfrac12(\gamma-1)^2-3\ell/4.
\]
Within this family of weights the largest $\ell$ allowed by this test is $2/3$, attained for $\gamma=1$ and $\alpha=1/6$. With this choice, $\mathcal I_0(\theta)=\theta(1-\theta)/4$.

\emph{Completing the square.}
We now verify positivity for arbitrary $Z_*$ and $X$ with
\[
 \ell=\tfrac23,\qquad\gamma=1,\qquad
 (\mathcal{P},\mathcal{F},\mathcal{J})=(-\theta/6,\theta/2,0).
\]
Put $z=\theta(1-\theta)$. Since $\kappa=2/3+\theta/3-z/8>0$ and $\delta\ge0$, it suffices to prove $\mathcal S(1)+\mathcal{N}_0>0$. Substituting $\mathbf{m}=\mathbf{J}$ into the three vectors in \eqref{matrix0} gives
\[
 \mathbf{D}_*=\tfrac{2-\theta}4\mathbf{J}-\tfrac\theta2\mathbf{Z}_\Sigma,\qquad
 \mathbf{R}=-\tfrac\theta6(\mathbf{J}+3\mathbf{P}),\qquad
 \mathbf{H}_*=-\tfrac{\theta(2-\theta)}3\mathbf{J}+\theta(\theta-\tfrac14)\mathbf{P}.
\]
Collecting the terms involving $\mathbf{Z}_\Sigma$ and using $|\mathbf{J}|=1$, we obtain
\begin{align*}
 \mathcal S(1)+\mathcal{N}_0
 &=\tfrac29|\mathbf{Z}_\Sigma|^2+\tfrac16\mathbf{Z}_\Sigma\cdot
   \big(z\mathbf{J}-\theta(1+3\theta)\mathbf{P}\big)\\
 &\quad+(1-\theta/2)|\mathbf{P}|^2+\tfrac z4(1+\mathbf{P}\cdot\mathbf{J})
       -\tfrac h6|\mathbf{H}_*|^2.
\end{align*}
Completing the square in $\mathbf{Z}_\Sigma$ subtracts $|z\mathbf{J}-\theta(1+3\theta)\mathbf{P}|^2/32$. The remaining coefficient of $\mathbf{J}\cdot\mathbf{P}$ is $z(20+81\theta-5\theta^2)/144$. To absorb this mixed term, we use the combination $\mathbf{J}+3\mathbf{P}$ appearing in $\mathbf{R}$. Substituting $6\mathbf{J}\cdot\mathbf{P}=|\mathbf{J}+3\mathbf{P}|^2-|\mathbf{J}|^2-9|\mathbf{P}|^2$, we obtain
\begin{align*}
 \mathcal S(1)+\mathcal{N}_0
 &=\tfrac29\left|\mathbf{Z}_\Sigma+\tfrac{3z}8\mathbf{J}-\tfrac{3\theta(1+3\theta)}8\mathbf{P}\right|^2\\
 &\quad+\tfrac z{864}\left[(20+81\theta-5\theta^2)|\mathbf{J}+3\mathbf{P}|^2+(68+20\theta)|\mathbf{J}|^2\right]\\
 &\quad+\tfrac{1-\theta}{96}(96+26\theta-20\theta^2)|\mathbf{P}|^2.
\end{align*}
All coefficients are positive for $0<\theta<1$. Since $|\mathbf{J}|=1$, the term containing $|\mathbf{J}|^2$ is strictly positive. Thus $\mathcal I>0$, and Lemma~\ref{integration} gives $E^\sigma>16\ell\omega=(32/3)\omega$.
\end{proof}

\subsection{The estimate for an arbitrary number of forms}\label{sec:three-fields}
We now take $\ell=9/16$ and seek weights in \eqref{objective} that work for every $k$.

\emph{The role of the third divergence.}
For $k=1$ we used both $q=1$ and $\mathbf{m}=\mathbf{J}$. For arbitrary $k$, the condition $q=1$ says only that $S$ has rank one. For example, take $k=2$, let $A_{11}=1$ be the only nonzero entry of $A$ and put
\[
 \bar K=\operatorname{diag}(0,1)\otimes\boldsymbol{\beta},\qquad K=\sqrt h\,\bar K
\]
for a unit covector $\boldsymbol{\beta}$. In the original column space $G_H=\operatorname{diag}(1,0)$ and $\bar D=\operatorname{diag}(0,1)$. Hence $q=1$, but $\mathbf{m}=0$ and $\mathbf{J}=\boldsymbol{\beta}$.

Taking $X=0$ in this example gives $\mathbf{Z}_\Sigma=\mathbf{P}=0$. The commutators vanish and $A\bar K=0$, so the variance terms, commutator terms and projection defects in \eqref{master:rest} all vanish. In \eqref{matrix0} only the terms multiplied by $h$ can remain, and the expression in parentheses is bounded as $\theta\uparrow1$. Since $h\to0$, we have $\mathcal{N}_0\to0$. Thus positivity for all algebraic data requires
\[
 0\le\lim_{\theta\uparrow1}\mathcal S(1)
 =\gamma-\tfrac23\gamma^2-\tfrac{27}{64}-\mathcal{P}(1)
 =-\tfrac23(\gamma-\tfrac34)^2-\tfrac3{64}-\mathcal{P}(1).
\]
In particular, $\mathcal{P}(1)<0$. On the other hand, to control the mixed term $h\lambda_*\chi_*$ by the variances $r_*$ and $\tau$, we would like the coefficient of $h\tau$ to satisfy
\[
 a=\frac{\mathcal{P}-3\mathcal{J}}{2}-\frac{2\mathcal{P}^2}{3\gamma}>0.
\]
With $\mathcal{J}=0$ this fails near $\theta=1$. Including $\operatorname{div}(\mathcal{J}\mathbf{j}^0)$ in \eqref{objective} allows us to take $\mathcal{J}$ negative there and make $a$ positive.

We choose
\begin{equation}\label{choice}
 c=\tfrac34,\qquad \ell=\tfrac9{16},\qquad \gamma=\tfrac{25}{28},
 \qquad(\mathcal{P},\mathcal{F},\mathcal{J})=\tfrac1{28}\big(5-7\theta,\ \theta(13-3\theta),\ -\theta(2+4\theta)\big).
\end{equation}
For fixed $c$ and $\ell$, taking $\mathcal{P},\mathcal{F}/\theta,\mathcal{J}/\theta$ affine in $\theta$ leaves seven parameters including $\gamma$. We searched for coefficients giving positive scalar bounds and positive smallest eigenvalues of the two matrices below at finitely many values of $\theta$. We then tested nearby rational coefficients with a common denominator. The proof uses only the values in \eqref{choice} and verifies the inequalities on the whole interval by exact arithmetic.

\begin{proof}[Proof of Theorem~\ref{main}]
The weights in \eqref{choice} satisfy $\mathcal{F}(0)=\mathcal{J}(0)=0$ as required in Section~\ref{decomp}. We first estimate the variance terms, the commutators and the projection defects in \eqref{master:rest}. Our aim is to retain an affine dependence on $q$ in the resulting lower bound. This will allow us to consider only the two spectra corresponding to $q=1/3$ and $q=1$.

\emph{Bounds for the coefficients.}
We record the signs needed to complete the squares. By \eqref{choice},
\[
 0<\mathcal{F}\le\tfrac5{14},\qquad |\mathcal{P}|\le\tfrac5{28},\qquad
 \mathcal{P}-3\mathcal{J}=\tfrac{5-\theta+12\theta^2}{28}\ge\tfrac17,\qquad
 h\mathcal{F}^2=\frac{\theta(1-\theta)(13-3\theta)^2}{588}<\frac1{12}.
\]
For the last bound we used $\theta(1-\theta)\le1/4$. Since $\mathcal{J}\le0$ and $|\mathcal{P}|/(3\gamma)\le1/15$, the coefficients in Lemma~\ref{common} satisfy
\[
 \begin{aligned}
 \lambda_i&\ge\ell-4\mathcal{F}/3\ge29/336,&
 \mathcal{Y}&\ge45/128-5/112>0,\\
 \kappa&>\ell-1/(48\gamma)>1/2,&
 \kappa_1&>2\ell-5/21-1/(72\gamma)>1/2,\\
 a&\ge1/14-1/42=1/21,&
 0&<\lambda_*<3\mathcal{F}/5.
 \end{aligned}
\]

\emph{Variances and commutators.}
By \eqref{three:variance}, $\delta\ge0$ and $\chi_*\ge-\sqrt{r_*\tau}$. Completing the square in $\sqrt{r_*}$ gives
\[
 \kappa\delta+\kappa_1r_*+h(a\tau+\lambda_*\chi_*)
 \ge\kappa_1\left(\sqrt{r_*}-\frac{h\lambda_*}{2\kappa_1}\sqrt\tau\right)^2
 +\frac{h}{\kappa_1}\left(\kappa_1 a-\frac{h\lambda_*^2}4\right)\tau.
\]
The last coefficient is positive since $h\lambda_*^2/4<9h\mathcal{F}^2/100<3/400<1/42<\kappa_1a$. Thus the sum of the variance terms is nonnegative.

For the commutators we use $\mathcal{C}_*=\sum_i\mathcal{C}_i$ and $|x|\le\sqrt{(1-q)\mathcal{C}_*}$ from \eqref{three:variance}. Dropping the nonnegative term $3h^2\mathcal{F}\sum_i w_i\mathcal{C}_i/8$ and completing the square in $h\sqrt{\mathcal{C}_*}$ gives
\[
 h\mathcal{X}_*x+h^2\mathcal{Y}\mathcal{C}_*
 \ge\mathcal{Y}(h\sqrt{\mathcal{C}_*})^2-|\mathcal{X}_*|\sqrt{1-q}\,h\sqrt{\mathcal{C}_*}
 \ge-\frac{\mathcal{X}_*^2(1-q)}{4\mathcal{Y}}.
\]
This also holds at $q=1$, where $x=0$. Combining this bound with $\mathcal S(q)$ leaves the affine function
\[
 \mathcal E(q):=\mathcal S(q)-\frac{\mathcal{X}_*^2(1-q)}{4\mathcal{Y}}.
\]

\emph{Projection defects.}
By the nonnegativity of $\mathcal U_i$ and Lemma~\ref{defect},
\begin{align*}
 &\lambda_i\mathcal U_i(X)+2h\rho_i\mathcal U_i(X,\mathring{\bar\Theta})\\
 &=\lambda_i\mathcal U_i\big(X+(h\rho_i/\lambda_i)\mathring{\bar\Theta}\big)
    -\frac{h^2\rho_i^2}{\lambda_i}\mathcal U_i(\mathring{\bar\Theta})
 \ge-\frac{h^2\rho_i^2}{8\lambda_i}(1-|\mathbf{J}|^2).
\end{align*}
Thus for fixed $\theta$ we have
\[
 \mathcal I\ge\mathcal{N}_0+\mathcal E(q)
 -\tfrac18(1-|\mathbf{J}|^2)h^2\sum_{i=1}^3\frac{\rho_i^2}{\lambda_i}.
\]
The last sum still depends on the individual eigenvalues $w_i$. We next bound it in terms of $q$ alone.

\emph{Reduction to the two extreme spectra.}
At $q=1/3$ all $w_i=1/3$, while at $q=1$ the eigenvalues are $1,0,0$ up to permutation. Let $\mathcal V(q)$ be the affine function interpolating the values of $h^2\sum_i\rho_i^2/\lambda_i$ at these two spectra. Explicitly,
\[
 \mathcal V(1/3)=3h^2\mathcal{J}^2/\ell,\qquad
 \mathcal V(1)=h^2\left(\frac{(\mathcal{J}-2\mathcal{F}/3)^2}{\ell-4\mathcal{F}/3}
               +2\frac{(\mathcal{J}+\mathcal{F}/3)^2}{\ell+2\mathcal{F}/3}\right).
\]
We claim that $h^2\sum_i\rho_i^2/\lambda_i\le\mathcal V(q)$. To see this, write
\[
 \frac{(\mathcal{J}-\mathcal{F} u)^2}{\ell-2\mathcal{F} u}
 =\frac{\mathcal{J}^2}{\ell}+\frac{2\mathcal{F}\mathcal{J}(\mathcal{J}-\ell)}{\ell^2}u
   +\mathcal{F}^2(1-2\mathcal{J}/\ell)^2\frac{u^2}{\ell-2\mathcal{F} u}.
\]
Taking $u=\mathring{S}_i=w_i-1/3$ and summing over $i$, the linear terms cancel. It remains to find an affine upper bound for $\sum_i\mathring{S}_i^2/\lambda_i$ which is exact at both endpoints.

Put $a_-=\ell-4\mathcal{F}/3$ and $a_+=\ell+2\mathcal{F}/3$. Since $\lambda_i=(1-w_i)a_++w_i a_-$, convexity of the reciprocal gives
\[
 \frac1{\lambda_i}\le\frac{1-w_i}{a_+}+\frac{w_i}{a_-}.
\]
Using $\sum_iw_i=1$ and summing over cyclic permutations $(i,j,p)$ of $(1,2,3)$, we obtain
\[
 \tfrac23\sum_i\mathring{S}_i^2-\sum_iw_i\mathring{S}_i^2
 =\tfrac13\sum_{\rm cyc}w_i(w_j-w_p)^2\ge0.
\]
Since $a_-^{-1}>a_+^{-1}$ and $\sum_i\mathring{S}_i^2=q-1/3$, it follows that
\[
 \sum_i\frac{\mathring{S}_i^2}{\lambda_i}
 \le\frac{q-1/3}{a_+}+(a_-^{-1}-a_+^{-1})\sum_iw_i\mathring{S}_i^2
 \le(q-1/3)\left(\frac1{3a_+}+\frac2{3a_-}\right).
\]
At $q=1/3$ every $\mathring{S}_i$ vanishes. At $q=1$ each $w_i$ equals zero or one and the cyclic sum vanishes. Thus the bound is exact at both endpoints, proving the claim.

\emph{The four-variable lower bound.}
The loss from the projection defects is now at most $\mathcal V(q)(1-|\mathbf{J}|^2)/8$. To combine it with $\mathcal E(q)$, we write
\[
 \mathcal E(q)-\tfrac18\mathcal V(q)(1-|\mathbf{J}|^2)
 =\mathcal A_q(1-|\mathbf{J}|^2)+\mathcal E(q)|\mathbf{J}|^2,\qquad
 \mathcal A_q:=\mathcal E(q)-\tfrac18\mathcal V(q).
\]
The last term on the right is quadratic in $\mathbf{J}$. Let $N(q)$ be the symmetric matrix representing $\mathcal{N}_0+\mathcal E(q)|\mathbf{J}|^2$ in one tangent coordinate, in the order $\mathbf{Z}_\Sigma,\mathbf{P},\mathbf{m},\mathbf{J}$. Each mixed coefficient in \eqref{matrix0} is twice the corresponding off-diagonal entry. For example,
\[
 2N(q)_{12}=-4\mathcal{F}/3+hc\theta^2\mathcal{F}'
 =-4\mathcal{F}/3+\theta(1-\theta)\mathcal{F}',
\]
where the derivative term comes from $h\mathbf{D}_*\cdot\mathbf{R}$, since $\mathbf{H}_*$ is independent of $\mathbf{Z}_\Sigma$. Writing $N(q)[v]=v^tN(q)v$ for $v\in\R^4$ and summing over tangent coordinates, we obtain
\begin{equation}\label{last}
 \mathcal I\ge\mathcal A_q(1-|\mathbf{J}|^2)+
 \sum_{\mu=1}^4N(q)[(\mathbf{Z}_\Sigma)_\mu,\mathbf{P}_\mu,\mathbf{m}_\mu,\mathbf{J}_\mu].
\end{equation}
Recall that $|\mathbf{J}|\le1$. If $\mathcal A_q>0$ and $N(q)$ is positive definite, the first term is positive when $|\mathbf{J}|<1$, and the sum is positive when $|\mathbf{J}|=1$. Thus these two conditions imply $\mathcal I>0$.

For fixed $\theta$, $\mathcal A_q$ and $N(q)$ are affine in $q$. In fact, only the last diagonal entry of $N(q)$ depends on $q$. By convexity, it suffices to verify both conditions at $q=1/3$ and $q=1$. We shall prove positive definiteness on all of $\R^4$ at each endpoint, even when the four components in \eqref{last} satisfy additional relations.
\par
\emph{From positive definiteness to the determinant.}
Fix $q=1/3$ or $q=1$. To prove positive definiteness for every $\theta\in(0,1)$, it suffices to prove it for small $\theta>0$ and to show that $\mathcal{D}_N(q):=\det N(q)$ never vanishes on $(0,1)$. Indeed, the eigenvalues depend continuously on $\theta$.

Let $N_3(q)$ be the leading $3\times3$ block of $N(q)$. Its quadratic form is obtained by setting $\mathbf{J}=0$ in \eqref{matrix0}. Since $h=(1-\theta)/(c\theta)$ grows as $\theta\downarrow0$, we replace $\mathbf{m}$ by $\sqrt\theta\,\mathbf{m}$ to obtain a finite limit. This is a congruence for every $\theta>0$. With this substitution,
\[
 \mathbf{R}=O(\theta),\qquad \mathbf{D}_*=O(\sqrt\theta),\qquad
 \mathbf{H}_*=2\mathcal{P}(0)\sqrt\theta\,\mathbf{m}+O(\theta).
\]
Since $\theta h\to1/c$, the resulting matrix converges to
\[
 \operatorname{diag}\left(\frac\ell3,\frac{3\ell}2,
 \frac1c\left(\frac{\mathcal{P}(0)}2-\frac{2\mathcal{P}(0)^2}{3\gamma}\right)\right)
 =\operatorname{diag}\left(\frac3{16},\frac{27}{32},\frac{11}{126}\right).
\]
Thus $N_3(q)$ is positive definite for all sufficiently small $\theta>0$. If $\mathcal{D}_N(q)>0$ on $(0,1)$, the Schur complement $\mathcal{D}_N(q)/\det N_3(q)$ is positive for small $\theta>0$. This proves positive definiteness of $N(q)$ there and hence on the whole interval.

\emph{Four polynomials in $\theta$.}
We are left with the four inequalities
\[
 \mathcal A_{1/3}>0,\qquad \mathcal A_1>0,\qquad
 \mathcal{D}_N(1/3)>0,\qquad \mathcal{D}_N(1)>0.
\]
We first clear the denominators. By \eqref{choice}, $\theta h$, $h\mathcal{F}$ and $h\mathcal{J}$ are polynomials in $\theta$. In particular, $\mathcal S(q)$ is a polynomial in $\theta$ for either value of $q$. At $q=1$ we have $\mathcal E(1)=\mathcal S(1)$, and the only denominators in $\mathcal V(1)$ depending on $\theta$ are $a_-$ and $a_+$. Thus $a_-a_+\mathcal A_1$ is a polynomial. At $q=1/3$, we have
\[
 6\mathcal{Y}\mathcal E(1/3)=6\mathcal{Y}\mathcal S(1/3)-\mathcal{X}_*^2,\qquad
 6\mathcal{Y}\mathcal A_{1/3}=6\mathcal{Y}\mathcal E(1/3)-4\mathcal{Y}(h\mathcal{J})^2,
\]
where the second equality uses $\ell=9/16$.

For the determinants, let $d_j$ be the leading principal minor of order $j$ of the matrix representing $\theta\mathcal{N}_0$ in \eqref{matrix0}. Adding $\theta\mathcal E(q)$ to its last diagonal entry gives $\theta N(q)$. Expanding in this entry gives
\[
 \theta^4\mathcal{D}_N(q)=d_4+\theta\mathcal E(q)d_3.
\]
The matrix of $\theta\mathcal{N}_0$ has polynomial entries. Its first two rows vanish at $\theta=0$. Indeed, in the terms multiplied by $\theta h$, the coefficients of $\mathbf{Z}_\Sigma$ and $\mathbf{P}$ in $\mathbf{D}_*,\mathbf{R},\mathbf{H}_*$ are divisible by $\theta$, as are $\mathcal{F}$ and $\mathcal{J}$. Its third row vanishes at $\theta=1$ since every term involving $\mathbf{m}$ carries a factor $\theta h$. Hence $\theta^2(1-\theta)$ divides both $d_3$ and $d_4$. Putting $\bar d_j=d_j/(\theta^2(1-\theta))$ for $j=3,4$, we obtain
\[
 \frac{\theta^2\mathcal{D}_N(q)}{1-\theta}=\bar d_4+\theta\mathcal E(q)\bar d_3.
\]
This is a polynomial for $q=1$ and becomes one after multiplication by $6\mathcal{Y}$ for $q=1/3$. Since $\mathcal{Y},a_-,a_+>0$ on $(0,1)$, the four inequalities are equivalent to the positivity of the four polynomials in the second column of the table below.

\emph{Positivity by trisection.}
For each row $i$, multiply the polynomial by a positive constant so that its coefficients are relatively prime integers. Denote the result by $\mathcal{P}_i(\theta)=\sum_{j=0}^{n_i}c_{ij}\theta^j$. The four multipliers, in order, are
\[
 7902720000,\quad9559130112,\quad3211867717632000000,\quad240890078822400.
\]
The coefficients $c_{ij}$ have mixed signs. To prove positivity, we divide $[0,1)$ into thirds and use a separate change of variables on each one. For $\iota=0,1,2$, the substitution
\[
 \theta=\frac{\iota+(\iota+1)\zeta}{3(1+\zeta)}
       =\frac{\iota}{3}+\frac{\zeta}{3(1+\zeta)}
\]
maps $\zeta\ge0$ onto $[\iota/3,(\iota+1)/3)$. Clearing the positive denominator gives
\[
 \mathcal{Q}_{i,\iota}(\zeta):=[3(1+\zeta)]^{n_i}\mathcal{P}_i(\theta)
 =\sum_{j=0}^{n_i}c_{ij}\big(\iota+(\iota+1)\zeta\big)^j[3(1+\zeta)]^{n_i-j}.
\]
For each $i$, the last column gives the least of the $3(n_i+1)$ integer coefficients of $\mathcal{Q}_{i,0},\mathcal{Q}_{i,1},\mathcal{Q}_{i,2}$. The preceding column gives one pair $(\iota,m)$ for which the coefficient of $\zeta^m$ in $\mathcal Q_{i,\iota}$ attains this value. Appendix~\ref{app:trisection} gives the code used to verify the table.
\[
 \begin{array}{c|c|c|c|r}
 i & \text{expression} & n_i & (\iota,m) & \text{smallest coefficient}\\ \hline
 1 & 6\mathcal{Y}\mathcal A_{1/3} & 6 & (0,0) & 8295564375\\
 2 & a_-a_+\mathcal A_1 & 8 & (2,8) & 47446048647\\
 3 & 6\mathcal{Y}\theta^2\mathcal{D}_N(1/3)/(1-\theta) & 15 & (1,0) & 973298510701360863075\\
 4 & \theta^2\mathcal{D}_N(1)/(1-\theta) & 13 & (2,0) & 13990410403579008
 \end{array}
\]
For example, $c_{10}=11379375$, so the constant term of $\mathcal{Q}_{1,0}$ is $3^6c_{10}=8295564375$. To reproduce the table using only polynomial addition and multiplication, fix $i,\iota$, put $n=n_i$ and start with $\mathcal{T}_n=c_{in}$. The recurrence
\[
 \mathcal{T}_{j-1}=\big(\iota+(\iota+1)\zeta\big)\mathcal{T}_j+c_{i,j-1}[3(1+\zeta)]^{n-j+1},
 \qquad j=n,n-1,\ldots,1
\]
gives $\mathcal{T}_0=\mathcal{Q}_{i,\iota}$.

All $3\sum_{i=1}^4(n_i+1)=138$ coefficients are positive. Hence $\mathcal{Q}_{i,\iota}(\zeta)>0$ for every $\zeta\ge0$, proving all four inequalities on $(0,1)$. It follows from \eqref{last} that $\mathcal I>0$ for all algebraic data with $sd>0$. Lemma~\ref{integration} now gives
\[
 E^\sigma>16\ell k\omega=9k\omega,
\]
as desired.
\end{proof}
\section{The order-two end}\label{sec:end}
\begin{proof}[Proof of Theorem~\ref{order}]
The nonidentity element of $\Gamma$ is an involution. Since $\Gamma$ acts freely on $S^3$, this involution has no eigenvalue $1$ and hence equals $-I$. Thus
\[
 \Gamma=\{\pm I\},\qquad S^3/\Gamma=\mathbb{RP}^3,\qquad \omega=\pi^2.
\]

\emph{Simple connectivity.}
We first show that $M$ is simply connected.

Fix $o\in M$ and choose any finite collection of distinct lifts $\tilde o_1,\ldots,\tilde o_m$ of $o$ to the universal cover $(\widetilde M,\tilde g)$. Let $\ell_0$ be the diameter of this collection. For each $x\in B(o,r)$, choose a minimizing geodesic from $o$ to $x$ and lift it starting at each $\tilde o_i$. The endpoints lie in $B(\tilde o_1,r+\ell_0)$ and are distinct by uniqueness of the lift of the reversed geodesic. Thus every $x\in B(o,r)$ has at least $m$ preimages in this ball. Since the covering map is a local isometry, integration gives
\[
 m\operatorname{Vol}_g B(o,r)\le\operatorname{Vol}_{\tilde g}B(\tilde o_1,r+\ell_0).
\]
The lifted metric is complete and Ricci-flat. Keeping the lifts fixed and letting $r\to\infty$, we obtain from \eqref{volgrowth} and Bishop--Gromov comparison
\[
 \frac m2\le\lim_{r\to\infty}
 \frac{\operatorname{Vol}_{\tilde g}B(\tilde o_1,r+\ell_0)}{\pi^2(r+\ell_0)^4/2}\le1.
\]
Since the finite collection of lifts was arbitrary, the cover has at most two sheets. If it had two, the volume ratio on the universal cover would be one at infinity and hence, by monotonicity, at every radius. By the equality case of volume comparison, $(\widetilde M,\tilde g)$ would be isometric to Euclidean space. The nontrivial deck transformation would then be an involution fixing the midpoint of the segment joining any point to its image. This contradicts the free action of the deck group. Hence $M$ is simply connected.

\emph{Remark.}
More generally, a Ricci-flat ALE four-manifold is simply connected whenever $|\Gamma|$ is prime. Indeed, for $R$ sufficiently large, the boundary of the compact truncation $\Omega_R$ is strictly mean convex, since its mean curvature is $3/R+o(R^{-1})$ in the sign convention of Fraser and Li. By~\cite[Proposition~2.8]{FL}, the inclusion induces a surjection
\[
 \Gamma\simeq\pi_1(\partial\Omega_R)\longrightarrow\pi_1(\Omega_R)\simeq\pi_1(M).
\]
Hence $|\pi_1(M)|$ divides $|\Gamma|$. If equality held, the same volume comparison with $m=|\Gamma|$ would show that $(\widetilde M,\tilde g)$ is isometric to $\R^4$. The deck group would then fix the barycenter of any of its orbits, a contradiction.

Returning to Theorem~\ref{order}, we may now fix an orientation on $M$ since it is simply connected. We shall use simple connectivity in the topological argument and later to construct a global parallel frame of $\Lambda^\sigma$ once we know that $E^\sigma=0$.

Our next goal is to show that one of the two Weyl energies vanishes. We shall express the two Weyl energies in terms of the positive and negative indices of the intersection form and compare them with the lower bounds proved in Section~\ref{sec:estimates}.

\emph{The intersection form and $L^2$ harmonic two-forms.}
Let $\Omega_R$ be the compact truncation of $M$ at $r=R$ for $R$ sufficiently large, and write $Y_R=\partial\Omega_R$. The product structure of the end gives a deformation retraction of $M$ onto $\Omega_R$. Since $Y_R\simeq\mathbb{RP}^3$, we have $H^1(Y_R;\R)=H^2(Y_R;\R)=0$. The exact sequence of the pair $(\Omega_R,Y_R)$ therefore gives the middle isomorphism in
\[
 H^2_c(M;\R)\simeq H^2(\Omega_R,Y_R;\R)\simeq H^2(\Omega_R;\R)\simeq H^2(M;\R).
\]
Under these identifications, the Poincar\'e--Lefschetz pairing between relative and absolute cohomology gives the nondegenerate intersection form on $H^2_c(M;\R)$. We denote its positive and negative indices by $b^+$ and $b^-$, respectively. Thus $b_2(M)=b^++b^-$.

To apply our energy estimates with $k=b^\sigma$ whenever $b^\sigma>0$, we need to show that
\[
 \dim\Hh^\sigma\ge b^\sigma,\qquad \sigma\in\{+,-\}.
\]
For this purpose, we associate to each class in $H^2_c(M;\R)$ an $L^2$ harmonic two-form and use its self-dual and anti-self-dual parts to compute the self-intersection of the class.

Let $\Pi_{\mathrm{ex}}$ be the orthogonal projection in $L^2(M,\Lambda^2T^*M)$ onto the closure of $\mathrm{d}C_c^\infty(M,\Lambda^1T^*M)$. For a smooth compactly supported closed two-form $\alpha$, put
\[
 \eta=\alpha-\Pi_{\mathrm{ex}}\alpha.
\]
This depends only on $[\alpha]\in H^2_c(M;\R)$, since $\Pi_{\mathrm{ex}}$ fixes the exterior derivative of every smooth compactly supported one-form. As an $L^2$ limit of exact forms, $\Pi_{\mathrm{ex}}\alpha$ is weakly closed. Thus $\mathrm{d}\eta=0$ weakly, while orthogonality gives $\mathrm{d}^*\eta=0$ weakly. By elliptic regularity, $\eta$ is smooth. Since $\Delta_H$ commutes with the Hodge star, $\eta^\pm=(\eta\pm *\eta)/2$ belong to $\Hh^\pm$, respectively.

For any weakly closed $L^2$ two-form $\beta$, the functional $u\mapsto\int_M\beta\wedge u$ vanishes on $\mathrm{d}C_c^\infty(M,\Lambda^1T^*M)$. It also vanishes on the closure of this space, since
\[
 \left|\int_M\beta\wedge u\right|
 =\left|\int_M\langle\beta,*u\rangle_g\,\mathrm{d}V_g\right|
 \le\|\beta\|_{L^2(M)}\|u\|_{L^2(M)}.
\]
Taking $u=\alpha-\eta$ and applying this observation first to $\beta=\alpha$ and then to $\beta=\eta$, we obtain
\[
 \int_M\alpha\wedge\alpha
 =\int_M\alpha\wedge\eta
 =\int_M\eta\wedge\eta
 =\|\eta^+\|_{L^2(M)}^2-\|\eta^-\|_{L^2(M)}^2.
\]
In particular, $\eta^+=0$ implies that $[\alpha]$ has nonpositive self-intersection. Hence the linear map $[\alpha]\mapsto\eta^+$ is injective on any positive definite subspace of the intersection form. Taking such a subspace of dimension $b^+$ gives $\dim\Hh^+\ge b^+$. Similarly, $[\alpha]\mapsto\eta^-$ is injective on any negative definite subspace, giving $\dim\Hh^-\ge b^-$.

\emph{The two Weyl energies.}
We next compute the Euler characteristic and signature of $M$. Since $\Omega_R$ is simply connected, $H_1(\Omega_R;\R)=0$. The boundary map sends the relative fundamental class $[\Omega_R,Y_R]$ to $[Y_R]$, which generates $H_3(Y_R;\R)$. Hence the map $H_3(Y_R;\R)\to H_3(\Omega_R;\R)$ is zero. By Poincar\'e--Lefschetz duality, $H_3(\Omega_R,Y_R;\R)\simeq H^1(\Omega_R;\R)=0$, so exactness gives $H_3(\Omega_R;\R)=0$. Also $H_4(\Omega_R;\R)=0$ since the boundary is nonempty. Thus
\[
 \chi(M)=1+b^++b^-,\qquad \tau(M)=b^+-b^-.
\]
The boundary term in the Gauss--Bonnet formula is $1/|\Gamma|=1/2$. In the signature correction~\cite[p.~392]{N} (see also~\cite[eq.\ (1-5)]{LV}), both rotation angles of $-I$ are $\pi$, so the factor $\cot^2(\pi/2)$ vanishes. By Ricci flatness and our normalization of the curvature tensor, the Gauss--Bonnet and signature formulas~\cite[eqs.\ (4.4)--(4.5)]{N} now give
\[
 \chi(M)=\frac{E^++E^-}{8\pi^2}+\frac12,\qquad
 \tau(M)=\frac{E^+-E^-}{12\pi^2}.
\]
Solving for the energies and recalling that $\omega=\pi^2$, we obtain
\[
 \begin{aligned}
 E&=4\pi^2(2b_2(M)+1),\\
 E^\sigma&=\tfrac12 E+6\pi^2(b^\sigma-b^{-\sigma})
          =(10b^\sigma-2b^{-\sigma}+2)\omega .
 \end{aligned}
\]

Choose $\sigma$ so that $b^\sigma\le b^{-\sigma}$. Then $E^\sigma\le(8b^\sigma+2)\omega$. If $b^\sigma\ge2$, we may take $k=b^\sigma$ in Theorem~\ref{main} by the dimension estimate above. This gives
\[
 9b^\sigma\omega<E^\sigma\le(8b^\sigma+2)\omega\le9b^\sigma\omega,
\]
a contradiction. The strict inequality in Theorem~\ref{main} is essential here, since the energy formula gives exactly $18\omega$ when $b^\sigma=b^{-\sigma}=2$. If $b^\sigma=1$, the upper bound is $10\omega$. In this case $\dim\Hh^\sigma\ge1$, and Proposition~\ref{one:gap} gives $E^\sigma>(32/3)\omega$, again a contradiction.

\emph{The integral intersection form.}
We have proved that $b^\sigma=0$. Consequently,
\[
 0\le E^\sigma=2(1-b^{-\sigma})\omega,\qquad b_2(M)=b^{-\sigma}\le1.
\]
To rule out $b_2(M)=0$, we use the torsion in $H_1(Y_R;\mathbb Z)$. Since $H_2(Y_R;\mathbb Z)=0$, $H_1(Y_R;\mathbb Z)\simeq\mathbb Z/2$ and $H_1(\Omega_R;\mathbb Z)=0$, the exact sequence of the pair gives
\[
 0\longrightarrow H_2(\Omega_R;\mathbb Z)\longrightarrow
 H_2(\Omega_R,Y_R;\mathbb Z)\longrightarrow\mathbb Z/2\longrightarrow0.
\]
Poincar\'e--Lefschetz duality and the universal coefficient theorem identify the middle group with
\[
 H^2(\Omega_R;\mathbb Z)
 \simeq\operatorname{Hom}\bigl(H_2(\Omega_R;\mathbb Z),\mathbb Z\bigr).
\]
This dual group is free of rank $b_2(M)$ and surjects onto $\mathbb Z/2$, so $b_2(M)\ge1$. Under these identifications, the injection into the dual is given by the intersection pairing. In particular, $H_2(\Omega_R;\mathbb Z)$ is torsion-free. The image has index two, so the pairing has determinant $\pm2$.

We conclude that $b^{-\sigma}=1$. Substituting into the energy formulas gives
\[
 b_2(M)=1,\qquad E^\sigma=0,\qquad E^{-\sigma}=E=12\pi^2.
\]
In particular, $\int_M|\mathrm{Rm}|^2\,\mathrm{d}V_g=48\pi^2$.

\emph{Holonomy.}
Since $E^\sigma=0$, smoothness gives $W^\sigma\equiv0$. By Ricci flatness, $\mathcal R=W^+\oplus W^-$, so the curvature of the Levi-Civita connection takes values in $\Lambda^{-\sigma}$ under the identification $\mathfrak{so}(4)=\Lambda^+\oplus\Lambda^-$. The induced curvature on $\Lambda^\sigma$ acts by commutators. The two summands commute, so the induced connection on $\Lambda^\sigma$ is flat.

At a base point choose an orthonormal tangent frame, positively oriented if $\sigma=+$ and negatively oriented if $\sigma=-$. In this frame the matrices $J_a/\sqrt2$ of Section~\ref{sec:identities} give an orthonormal basis of $\Lambda^\sigma$. By flatness and simple connectivity, parallel transport of this basis is independent of the path and gives a global parallel frame $\varpi_1,\varpi_2,\varpi_3$. Define the endomorphisms $I_a$ by
\[
 (I_a)^i{}_j=\sqrt2\,g^{i\ell}(\varpi_a)_{\ell j},\qquad a=1,2,3.
\]
They are parallel and agree with $J_a$ at the base point. Thus they are orthogonal and satisfy the quaternion relations everywhere. Since the Levi-Civita connection is torsion-free, each $I_a$ is integrable and its associated two-form is closed. Hence $g$ is hyper-K\"ahler.

\emph{Identification of the metric.}
We now use the hyper-K\"ahler orientation, reversing our choice if $\sigma=-$. The K\"ahler forms are then self-dual and the intersection form is negative definite. The isometry in Theorem~\ref{order} need not preserve the orientation chosen above.

To apply Kronheimer's classification, we first record the behavior of the parallel triple at infinity. In our ALE coordinates of order four the Christoffel symbols are $O_*(r^{-5})$. Since the $I_a$ are bounded and parallel, their first coordinate derivatives are $O(r^{-5})$. Integration along rays gives a limit on each ray with error $O(r^{-4})$. Any two points on the same coordinate sphere in the lifted end can be joined along the sphere by a curve of length $O(r)$. Thus the oscillation of each $I_a$ on the sphere is $O(r^{-4})$, and the limit is independent of the ray. Differentiating the parallel transport equations gives the corresponding estimates for all higher derivatives.

Both $M$ and the Eguchi--Hanson space are simply connected hyper-K\"ahler ALE four-manifolds with group at infinity $\{\pm I\}\subset\mathrm{SU}(2)$. By~\cite[Theorem~1.2 and Corollary~2.6]{Kro89b}, both manifolds are diffeomorphic to the minimal resolution of $\mathbb C^2/\{\pm I\}$. Fix such identifications. The exceptional sphere $\Sigma$ generates the second integral homology and has self-intersection $-2$. Thus the three K\"ahler classes of either metric are determined by the period vector
\[
 \left(\int_\Sigma\omega_1,\int_\Sigma\omega_2,\int_\Sigma\omega_3\right),
\]
where $\omega_1,\omega_2,\omega_3$ are the corresponding K\"ahler forms. By the nondegeneracy condition in~\cite[Theorem~1.2]{Kro89b}, the three classes cannot all vanish on a class of self-intersection $-2$.

Let $p$ and $p'$ be the resulting nonzero vectors for $g$ and the Eguchi--Hanson metric, respectively. Choose $R_0\in\mathrm{SO}(3)$ such that $R_0p/|p|=p'/|p'|$ and put $c=|p'|/|p|$. Rotating the parallel triple by $R_0$ preserves $g$ and rotates its period vector by $R_0$. Scaling $g$ by $c$ then multiplies each K\"ahler form by $c$. Since $cR_0p=p'$, the three K\"ahler classes now agree. It follows from~\cite[Theorem~1.3]{Kro89b} that $(M,cg)$ is isometric to the Eguchi--Hanson space.
\end{proof}

\emph{Remark.}
The energy estimates in Theorem~\ref{main} and
Proposition~\ref{one:gap} hold for an arbitrary group at
infinity. We explain why the above argument does not
extend directly to groups of higher order.

Suppose, for example, that $|\Gamma|=3$ and $b^+=b^-=m\ge1$.
As observed above, $M$ is automatically simply connected.
By~\cite[eq.\ (1-5)]{LV}, we have
\[
 |\eta(S^3/\Gamma)|=\frac23\cot^2\frac{\pi}{3}
 =\frac29.
\]
Since $\chi(M)=1+2m$ and $\tau(M)=0$, the Gauss--Bonnet
and signature formulas give
\[
 E^++E^-=(24m+8)\omega,\qquad
 |E^+-E^-|=4\omega.
\]
Hence
\[
 \min\{E^+,E^-\}=(12m+2)\omega.
\]
Thus our estimates with $k=m$ do not rule out this case.

In fact, the Eguchi--Hanson metric has $b_2=1$ and
$E=12\omega$, with one of the two Weyl energies vanishing.
Consequently, any estimate of the form
\[
 E^\sigma\ge Ck\omega,\qquad
 1\le k\le\dim\Hh^\sigma,
\]
valid for all groups at infinity, must satisfy $C\le12$.
Even with $C=12$, taking $k=m$ would give no contradiction
in the above example.

\appendix
\section{Verification of the polynomial inequalities}\label{app:trisection}

We used Python and SymPy to compute the table in Subsection~\ref{sec:three-fields}. The program below starts from \eqref{matrix0} and \eqref{choice} and uses exact rational and integer arithmetic throughout. We tested it with Python~3.12 and SymPy~1.14.

\emph{Forming the four polynomials.}
We write \texttt{t} for $\theta$ and \texttt{p, F, j} for the weights $\mathcal P,\mathcal F,\mathcal J$. The suffixes \texttt{13} and \texttt{1} indicate evaluation at $q=1/3$ and $q=1$, respectively. For example, \texttt{A13} denotes $\mathcal A_{1/3}$.

Fix one tangent coordinate and let \texttt{Z, P, m, J} be the corresponding components of $\mathbf Z_\Sigma,\mathbf P,\mathbf m,\mathbf J$. Since \eqref{matrix0} is quadratic in these variables, half the Hessian of $\theta\mathcal N_0$ is its matrix. We compute the leading principal minors $d_3,d_4$ of this matrix. The function \texttt{B} then gives the determinant terms by the identity
\[
 \frac{\theta^2\mathcal D_N(q)}{1-\theta}
 =\frac{d_4+\theta\mathcal E(q)d_3}{\theta^2(1-\theta)}.
\]

\emph{Checking the coefficients.}
For each entry $f$ of \texttt{rows}, the method \texttt{primitive()} writes $f=u\mathcal P_i$ with $u>0$ rational and $\mathcal P_i$ a polynomial with relatively prime integer coefficients. Thus $1/u$ is the multiplier in Subsection~\ref{sec:three-fields}.

We write \texttt{z} for $\zeta$ and \texttt{r} for $\iota$. The function \texttt{coefficients} computes $\mathcal Q_{i,\iota}$ by the recurrence in Subsection~\ref{sec:three-fields}, starting with the leading coefficient of $\mathcal P_i$. It records the coefficient of $\zeta^m$ under the key $(\iota,m)$ for every $0\le m\le n_i$, including any zero coefficients.

{\footnotesize\setlength{\baselineskip}{10.5pt}
\begin{verbatim}
from sympy import Poly, QQ, Rational as Q, cancel, hessian, symbols

t, z = symbols("t z")
c, ell, gamma = Q(3, 4), Q(9, 16), Q(25, 28)
p, F, j = (5 - 7*t)/28, t*(13 - 3*t)/28, -t*(2 + 4*t)/28
h = (1 - t)/(c*t)

am, ap = ell - 4*F/3, ell + 2*F/3
Y = 5*ell/8 - j/2 - F/8
X = 3*gamma/4 - 3*p/2 + 3*j/2 + p**2/gamma
C = gamma - p - 3*ell/4
E13 = C/3 - X**2/(6*Y)
E1 = C - (2*gamma - h*F)**2/6
A13 = E13 - 3*(h*j)**2/(8*ell)
A1 = E1 - h**2*((j - 2*F/3)**2/am + 2*(j + F/3)**2/ap)/8

Z, P, m, J = symbols("Z P m J")
D = (1 - t + c*t/2)*m - c*t*Z - (1 - t)*J/2
R = t*(p.diff(t)*m + h*j.diff(t)*J - F.diff(t)*P)
H = 2*p*m + 3*F*P/2 + 2*(1 - t)*R
N0 = (ell*Z**2/3 + (3*ell/2 - F)*P**2 - 4*F*P*Z/3
      + h*((p - 3*j)*m**2/2 + (j*Z - F*P)*J + 3*F*P*m/2
           + D*R - H**2/(6*gamma)))

M = (hessian(t*N0, (Z, P, m, J))/2).applyfunc(cancel)
d3, d4 = M[:3, :3].det(), M.det(method="domain-ge")

def B(E):
    return (d4 + t*E*d3)/(t**2*(1 - t))

rows = (6*Y*A13, am*ap*A1, 6*Y*B(E13), B(E1))

def coefficients(poly):
    n = poly.degree()
    b = Poly(3*(1 + z), z)
    values = {}
    for r in range(3):
        a = Poly(r + (r + 1)*z, z)
        T = Poly(poly.nth(n), z)
        for k in range(n, 0, -1):
            T = a*T + poly.nth(k - 1)*b**(n - k + 1)
        for m in range(n + 1):
            values[r, m] = T.nth(m)
    return values

for i, f in enumerate(rows, 1):
    u, poly = Poly(cancel(f), t, domain=QQ).primitive()
    values = coefficients(poly)
    low = min(values.values())
    where = [key for key in values if values[key] == low]
    if low <= 0:
        raise ArithmeticError(i, low, where)
    print(i, 1/u, poly.degree(), len(values), low, where)
\end{verbatim}
}
\newpage
\emph{Output.}
Each line gives the row number, the multiplier, the degree, the number of coefficients checked, the least coefficient and all pairs $(\iota,m)$ attaining it.
{\small
\begin{verbatim}
1 7902720000 6 21 8295564375 [(0, 0)]
2 9559130112 8 27 47446048647 [(2, 8)]
3 3211867717632000000 15 48 973298510701360863075 [(0, 15), (1, 0)]
4 240890078822400 13 42 13990410403579008 [(1, 13), (2, 0)]
\end{verbatim}
}
The minimum in each row is taken over a finite list of integers. In particular, the program checks the sign of all $21+27+48+42=138$ coefficients without minimizing a function of $\theta$.

The last two rows each have two minimizing pairs. Indeed, for $\iota=0,1$, the leading coefficient of $\mathcal Q_{i,\iota}$ and the constant term of $\mathcal Q_{i,\iota+1}$ are both
\[
 3^{n_i}\mathcal P_i\big((\iota+1)/3\big).
\]
Thus the pairs $(0,15)$ and $(1,0)$ in the third row correspond to the common endpoint $1/3$, and the pairs $(1,13)$ and $(2,0)$ in the fourth row to $2/3$.


\begin{thebibliography}{Kro89b}\raggedright

\bibitem[ADN26]{ADN26}
Lars Andersson, Mattias Dahl, and Gustav Nilsson,
\emph{On the toric Bando--Kasue--Nakajima conjecture},
\href{https://arxiv.org/abs/2611.21430v1}{arXiv:2611.21430v1} (2026).

\bibitem[BKN89]{BKN}
Shigetoshi Bando, Atsushi Kasue, and Hiraku Nakajima,
\emph{\href{https://doi.org/10.1007/BF01389045}{On a construction of coordinates
at infinity on manifolds with fast curvature decay and maximal volume growth}},
Invent. Math. \textbf{97} (1989), no.~2, 313--349.

\bibitem[Far01]{Farsi}
Carla Farsi,
\emph{\href{https://doi.org/10.1216/rmjm/1008959678}{Orbifold spectral theory}},
Rocky Mountain J. Math. \textbf{31} (2001), no.~1, 215--235.

\bibitem[Fau19]{Faulk}
Mitchell Faulk,
\emph{\href{https://doi.org/10.1016/j.exmath.2018.07.003}{On Yau's theorem
for effective orbifolds}},
Expo. Math. \textbf{37} (2019), no.~4, 382--409.

\bibitem[FL14]{FL}
Ailana Fraser and Martin Man-chun Li,
\emph{\href{https://doi.org/10.4310/jdg/1393424916}{Compactness of the space of
embedded minimal surfaces with free boundary in three-manifolds with
nonnegative Ricci curvature and convex boundary}},
J. Differential Geom. \textbf{96} (2014), no.~2, 183--200.

\bibitem[GT01]{GT}
David Gilbarg and Neil S. Trudinger,
\emph{\href{https://doi.org/10.1007/978-3-642-61798-0}{Elliptic Partial
Differential Equations of Second Order}}, Classics in Mathematics,
Springer-Verlag, Berlin, 2001. Reprint of the 1998 edition.

\bibitem[Kro89a]{Kro89a}
P.~B. Kronheimer,
\emph{\href{https://doi.org/10.4310/jdg/1214443066}{The construction of ALE spaces as hyper-K\"ahler quotients}},
J. Differential Geom. \textbf{29} (1989), no.~3, 665--683.

\bibitem[Kro89b]{Kro89b}
\bysame,
\emph{\href{https://doi.org/10.4310/jdg/1214443067}{A Torelli-type theorem for gravitational instantons}},
J. Differential Geom. \textbf{29} (1989), no.~3, 685--697.

\bibitem[Law26]{Law26}
Michael B. Law,
\emph{An analytical characterization of Eguchi--Hanson space and its
higher-dimensional analogs},
\href{https://arxiv.org/abs/2604.23410v1}{arXiv:2604.23410v1} (2026).

\bibitem[Li23]{Li}
Mingyang Li,
\emph{On $4$-dimensional Ricci-flat ALE manifolds},
\href{https://arxiv.org/abs/2304.01609v4}{arXiv:2304.01609v4} (2023, revised 2024).

\bibitem[LS26]{LS26}
Mingyang Li and Song Sun,
\emph{Compact toric Einstein four-manifolds},
\href{https://arxiv.org/abs/2610.10425v2}{arXiv:2610.10425v2} (2026).

\bibitem[LV16]{LV}
Michael T. Lock and Jeff A. Viaclovsky,
\emph{\href{https://doi.org/10.2140/gt.2016.20.1773}{Quotient singularities,
eta invariants, and self-dual metrics}},
Geom. Topol. \textbf{20} (2016), no.~3, 1773--1806.

\bibitem[Nak90]{N}
Hiraku Nakajima,
\emph{\href{https://doi.org/10.2969/aspm/01810385}{Self-duality of ALE
Ricci-flat $4$-manifolds and positive mass theorem}},
Adv. Stud. Pure Math. \textbf{18-I} (1990), 385--396.

\end{thebibliography}
\end{document}